\documentclass[11pt]{amsart}
\usepackage[left=1.1in,right=1.1in,top=1.1in,bottom=1in]{geometry}
\usepackage{amsmath,amssymb,amsthm,mathtools,booktabs,enumitem}
\usepackage{tikz}
\usetikzlibrary{arrows.meta,cd,decorations.markings}

\definecolor{chainA}{RGB}{139,60,53}
\definecolor{chainB}{RGB}{48,83,128}
\definecolor{chainC}{RGB}{40,112,100}
\definecolor{chainD}{RGB}{145,100,40}
\tikzset{graph/.style={>=Stealth,semithick,font=\small},dot/.style={circle,draw,fill=white,inner sep=2pt},
  midarrow/.style={postaction={decorate},decoration={markings,mark=at position .55 with {\arrow{Stealth}}}}}
\usepackage{fancyhdr}
\usepackage[hidelinks,bookmarksopen,bookmarksnumbered]{hyperref}

\makeatletter
\def\part{\par\ifdim\pagetotal>.35\textheight\clearpage\else\vspace{18pt}\fi\@startsection{part}{0}{\z@}{0pt}{18pt}%
  {\normalfont\LARGE\bfseries\raggedright}}
\def\section{\@startsection{section}{1}{\z@}{-16pt plus -4pt minus -2pt}{7pt}%
  {\normalfont\large\bfseries\raggedright}}
\def\subsection{\@startsection{subsection}{2}{\z@}{-10pt plus -3pt minus -2pt}{5pt}%
  {\normalfont\normalsize\bfseries\raggedright}}
\def\@secnumfont{\bfseries}
\def\@settitle{\begin{center}\Large\bfseries\@title\par\end{center}}
\def\@setauthors{\begin{center}\normalsize\authors\par\smallskip
  \small Department of Mathematics, University of Iowa\par\end{center}}
\makeatother
\fancypagestyle{partopening}{\fancyhf{}\fancyhead[R]{\small\thepage}}

\newcommand{\Graph}{\mathbf{Quiv}}
\newcommand{\Set}{\mathbf{Set}}
\newcommand{\ee}{\mathsf e}
\newcommand{\oo}{\mathsf o}
\newcommand{\Z}{\mathbb Z}
\newcommand{\Rel}{\mathrm{Rel}}
\newcommand{\Kr}{\mathrm{Kr}}
\newcommand{\one}{\mathbf 1}
\newcommand{\gdim}{\operatorname{gdim}}
\DeclareMathOperator{\Hom}{Hom}
\DeclareMathOperator{\End}{End}
\DeclareMathOperator{\indeg}{indeg}
\DeclareMathOperator{\outdeg}{outdeg}
\DeclareMathOperator{\Iso}{Iso}
\DeclareMathOperator{\Rep}{Rep}
\DeclareMathOperator{\pair}{pair}
\DeclareMathOperator{\Star}{Star}
\DeclareMathOperator{\Loop}{Loop}
\DeclareMathOperator{\const}{const}
\DeclareMathOperator{\defect}{def}

\DeclareMathOperator{\ord}{ord}
\DeclareMathOperator{\lcm}{lcm}
\DeclareMathOperator{\wt}{wt}

\newtheorem{theorem}{Theorem}[section]
\newtheorem{proposition}[theorem]{Proposition}
\newtheorem{lemma}[theorem]{Lemma}
\newtheorem{corollary}[theorem]{Corollary}
\theoremstyle{definition}
\newtheorem{definition}[theorem]{Definition}
\newtheorem{example}[theorem]{Example}
\theoremstyle{remark}
\newtheorem{remark}[theorem]{Remark}

\title[Stencil products and actions of complexes]{Stencil products of quivers and actions of $\ell$-complexes}
\author{Shashank Pratap Singh}
\address{Department of Mathematics, University of Iowa, Iowa City, Iowa, USA}
\email{shashank-singh@uiowa.edu}
\date{}

\begin{document}

\begin{abstract}
Given a quiver $U$ (a stencil), we define a product $G\otimes_U H$: a copy of $G$ for each map $U\to H$ and a copy of $H$ for each map $U\to G$, glued along the images of $U$. Exactly four stencils give a unital, associative product: the empty quiver, a vertex, an arrow, and a loop. Two give closed products: the vertex gives the box product, and the arrow gives what we call the incidence product.

In the box product, vertex counts multiply and arrow counts obey the Leibniz rule; in the incidence product, arrow counts multiply and vertex counts obey it up to an error term from the glued endpoints.

We then ask which path-algebra operators obey such a rule: a twisted derivation shortening paths by one arrow and sending a generator of the arrows to $1$ (as $d/dt$ sends $t$ to $1$) exists only on unions of directed cycles. Transposing its Leibniz rule gives a tensor product of representations of directed cycles, yielding a representation of the box product of the cycles with arrows weighted by powers of the twist scalar $q$. When $q$ is a root of unity of order $\ell$, this product preserves $\partial^\ell=0$ on the arrow operator $\partial$, so $\ell$-complexes form a tensor category.

This tensor category acts on representations of shorter directed cycles, preserving exactly the relations $p(\partial^\ell)=0$ for polynomials $p$. When the shorter length divides $\ell$ and $p$ splits, the module category is exact if and only if $p$ has distinct roots. The truncated exponential of $\partial$ is multiplicative on tensor products up to one factor, which recovers known twists of Taft algebras. From an autoequivalence $T$ of an abelian category with enough projectives, an extension of the identity by $T$, and maps $P\to T^\ell P$ on projectives, we construct actions of $\ell$-complexes whose associativity is corrected by this factor.
\end{abstract}
\maketitle
\pagestyle{fancy}
\markboth{Introduction}{Introduction}
\section*{Introduction}

\subsection*{A product glued along arrows}
The box product of two quivers $G$ and $H$ has a vertex for each pair of vertices and an arrow for each arrow of one factor paired with a vertex of the other. It contains a copy of $G$ for every vertex of $H$ and a copy of $H$ for every vertex of $G$, glued at shared vertices. Gluing along arrows instead gives a second product: a copy of $G$ for every arrow of $H$, a copy of $H$ for every arrow of $G$, glued along shared arrows and their endpoints. We call it the \emph{incidence product} and write $G\otimes_\ee H$, with $G\otimes_\bullet H$ for the box product.

\begin{figure}[htbp]\centering
\begin{tikzpicture}[graph,x=1.6cm,y=1.6cm,
  vertex/.style={circle,fill,inner sep=1.2pt},
  midpoint/.style={circle,fill,inner sep=1.8pt}]
\foreach \i in {0,1,2}{\foreach \j in {0,1,2}{
  \node[vertex,gray] at (\i,\j) {};}}
\foreach \i in {0,1}{\foreach \j in {0,1,2}{
  \draw[->,gray,shorten <=3pt,shorten >=3pt] (\i,\j)--({\i+1},\j);}}
\foreach \i in {0,1,2}{\foreach \j in {0,1}{
  \draw[->,gray,shorten <=3pt,shorten >=3pt] (\i,\j)--(\i,{\j+1});}}
\foreach \r/\col in {0/chainA,1/chainB,2/chainC,3/chainD}{
  \pgfmathsetmacro{\lo}{max(0,\r+.5-2)}
  \pgfmathsetmacro{\hi}{min(2,\r+.5)}
  \draw[\col,dashed,semithick] (\lo,\hi)--(\hi,\lo);}
\foreach \i/\j/\col in {0/0/chainA,1/0/chainB,0/1/chainB,1/1/chainC,0/2/chainC,1/2/chainD}{
  \node[midpoint,\col] at ({\i+.5},\j) {};}
\foreach \i/\j/\col in {0/0/chainA,0/1/chainB,1/0/chainB,1/1/chainC,2/0/chainC,2/1/chainD}{
  \node[midpoint,\col] at (\i,{\j+.5}) {};}
\foreach \i in {0,1}{\foreach \j in {0,1}{
  \node[font=\scriptsize,fill=white,inner sep=1pt] at ({\i+.5},{\j+.5}) {$(a_{\i},b_{\j})$};}}
\node at (1,-.45) {$P_2\otimes_\bullet P_2$};
\draw[->] (2.3,1)--node[above,align=center,font=\scriptsize]{group\\midpoints}(3.4,1);
\foreach \r/\col in {0/chainA,1/chainB,2/chainC,3/chainD}{
  \node[midpoint,\col] (r\r) at ({3.75+1.1*\r},1) {};
  \node[below,font=\scriptsize] at ({3.75+1.1*\r},.94) {$\r$};}
\draw[->] (r0)--node[above,font=\scriptsize] {$(a_0,b_0)$}(r1);
\draw[->] (r1) to[bend left=27] node[above,font=\scriptsize] {$(a_0,b_1)$}(r2);
\draw[->] (r1) to[bend right=27] node[below,font=\scriptsize] {$(a_1,b_0)$}(r2);
\draw[->] (r2)--node[above,font=\scriptsize] {$(a_1,b_1)$}(r3);
\node at (5.4,-.45) {$P_2\otimes_\ee P_2$};
\end{tikzpicture}
\caption{The box product $P_2\otimes_\bullet P_2$ and the incidence product $P_2\otimes_\ee P_2$. Each designated square $(a_i,b_j)$ gives an arrow of the incidence product. Its bottom and left edge midpoints are identified at its source, and its top and right edge midpoints at its target. Each chain of midpoints joined by dashed segments represents a single vertex. In grid coordinates $(x,y)$, these chains lie on the lines $x+y=r+\tfrac12$, $r=0,1,2,3$.}\label{fig:squares}
\end{figure}
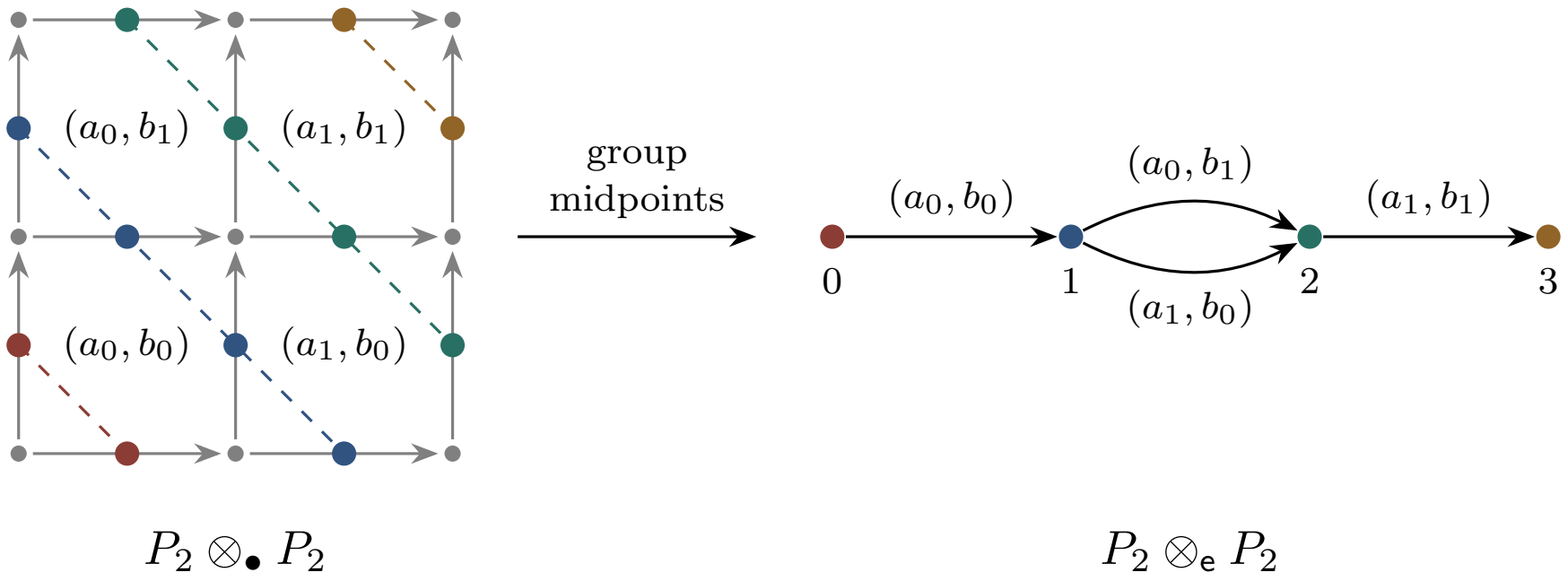

For the directed path $P_2=(0\to1\to2)$, with arrows $a_0,a_1$ in the first factor and $b_0,b_1$ in the second, the box product is a $3\times3$ grid. Each pair $(a_i,b_j)$ spans a square of the grid, and we call these the \emph{designated squares}. The incidence product has one arrow for each designated square. Its vertices come from the edges of the grid: at the corner where a square starts, its bottom and left edges are identified, and at the corner where it ends, its top and right edges are identified. The result has four vertices in a row, with $1$, $2$ and $1$ arrows between consecutive vertices (Figure~\ref{fig:squares}). Brandenburg described the incidence product by its arrows, the pairs of arrows, and by a pushout for its vertices, and asked for a picture \cite{Br}; Figure~\ref{fig:squares} gives one.

\subsection*{Stencil products}
Both products are instances of one construction. Fix a quiver $U$, the \emph{stencil}. The product $G\otimes_UH$ takes one copy of $G$ for every map $U\to H$ and one copy of $H$ for every map $U\to G$, and glues the copy of $G$ indexed by $\psi\colon U\to H$ to the copy of $H$ indexed by $\varphi\colon U\to G$ along a copy of $U$, which maps into the first by $\varphi$ and into the second by $\psi$. With $\bullet$ a single vertex and $\ee$ a single arrow, $\otimes_\bullet$ is the box product and $\otimes_\ee$ is the incidence product.

Part~I asks which stencils give good products. The product $\otimes_U$ is unital and associative exactly when $U$ is the empty quiver, a vertex, an arrow, or a loop, and each of these gives a symmetric monoidal structure with unit $U$ (Theorem~\ref{thm:stencils}). Quivers are presheaves on the category $0\rightrightarrows1$, and the vertex and the arrow are its two representable presheaves, from which every quiver is glued. For exactly these two stencils the product is closed (Section~\ref{sec:incidence}). The incidence product can then be read off the box product square by square, as in Figure~\ref{fig:squares}.

\subsection*{Counting and Leibniz rules}
Part~II compares the two closed products by counting. Write $|G_0|$ and $|G_1|$ for the numbers of vertices and arrows. A vertex of the box product is a pair of vertices, and an arrow is an arrow of one factor at a vertex of the other, so
\[
|(G\otimes_\bullet H)_0|=|G_0|\,|H_0|,\qquad |(G\otimes_\bullet H)_1|=|G_1|\,|H_0|+|G_0|\,|H_1| .
\]
The second identity has the form of a Leibniz rule, with the vertex count in the role of the multiplicative quantity. For the incidence product the roles are exchanged. Its arrows are pairs of arrows, so $|(G\otimes_\ee H)_1|=|G_1|\,|H_1|$, and its vertices are glued. Gluing endpoints is measured by $\defect(G)=|G_0|-2|G_1|$, and this obeys a Leibniz rule up to a correction:
\[
\defect(G\otimes_\ee H)=\defect(G)\,|H_1|+|G_1|\,\defect(H)+\beta(G,H),
\]
where $\beta(G,H)$ is the number of independent cycles of the undirected graph whose vertices are the vertex--arrow pairs and whose edges are the endpoint identifications (Theorem~\ref{thm:leibniz}). These cycles need not come from cycles of the factors or of the product: for two quivers each with two arrows leaving one vertex, the factors and their incidence product have no cycles, and $\beta=1$. All of these identities refine to polynomials when vertices and arrows are counted by \emph{height}, a map to a directed cycle or to the line that raises by one along every arrow (Section~\ref{sec:heights}).

We then classify the invariants that obey the Leibniz rule exactly, among those that add up a weight depending on the in- and out-degree of each vertex. For the incidence product they are the multiples of the number of isolated vertices (Theorem~\ref{thm:local}). For the box product, with heights in $\Z$ or in $\Z/d$ for $d\ge3$, they are the arrow count times a polynomial of degree at most one in the height variable (Theorem~\ref{thm:box-local}). In each case the invariant counts what the other product multiplies. Without heights there are more, including an arithmetic derivative of the arrow count for the incidence product (Theorem~\ref{thm:ungraded}).

Replacing counts by vector spaces keeps more. A quiver with a height has a graded space with a basis of vertices, and its arrows act on that space by a degree-one operator. Under this replacement the box product becomes the tensor product of graded spaces, with operator $\partial\otimes1+1\otimes\partial$, and the incidence product becomes the tensor product of the graded spaces of arrows (Proposition~\ref{prop:linearization}). The Leibniz rule for arrow counts is the shadow of the operator rule $\partial\otimes1+1\otimes\partial$, and for representations we use the box product.

\subsection*{Derivations on path algebras}
Part~III asks where an operator rule of this kind comes from. On $\Bbbk[t]$ in characteristic zero, the pairing $\langle t^r,t^s\rangle=\delta_{rs}\,r!$ makes $d/dt$ adjoint to multiplication by $t$, and transposes its Leibniz rule into the rule $\partial\otimes1+1\otimes\partial$. We look for the same structure on the path algebra of a quiver: a linear map that lowers path length by one, obeys a Leibniz rule for the multiplication of paths, and sends a generator of the arrow ideal to $1$. Each requirement has a consequence. An untwisted Leibniz rule kills every arrow that is not a loop, so the rule must be twisted (Lemma~\ref{lem:untwisted}). We take the twist to be an automorphism of the quiver, rescaled by a scalar $z$ to the power of path length. The generator forces the quiver to be a union of directed cycles (Theorem~\ref{thm:cycle-criterion}). The derivation preserves the truncation by paths of length $L$ exactly when $1+z+\dots+z^{L-1}=0$. For $z\ne1$ this forces $z$ to be a root of unity $q$, and the shortest such truncation has length its order $\ell$ (Proposition~\ref{prop:stable-ideals}). On a single loop, replacing $r!$ by $[r]_q!=\prod_{i\le r}(1+q+\dots+q^{i-1})$ in the pairing transposes the twisted Leibniz rule into the operator $\partial\otimes1+K\otimes\partial$, where $K$ multiplies paths of length $r$ by $q^r$ (Proposition~\ref{prop:transpose}).

That operator is the adjacency operator of a box product whose vertical arrows are weighted by powers of $q$. On representations of the directed cycle $C_n$, which are $\Z/n$-graded spaces with a degree-one operator, weighting the box product of cycles in the same way gives the tensor rule $\partial_{V\otimes W}=\partial_V\otimes1+K_V\otimes\partial_W$, with $K_V=q^i$ in degree $i$. Associativity forces the weights to be powers of one scalar (Section~\ref{sec:twist}). Across each designated square the two directed paths differ by the factor $q$, and when a power of the operator is expanded as a sum over lattice paths through these squares, the paths of length $\ell$ that use both directions cancel. So the representations with $\partial^\ell=0$, the $\ell$-complexes, form a tensor category $\mathcal C$ \cite{Kap}; in characteristic zero, $\ell$ is the only exponent $N\ge2$ for which $\partial^N=0$ is preserved (Proposition~\ref{prop:sharp}).

\subsection*{Module categories and actions}
For $d\mid n$, $\mathcal C$ acts on representations of $C_d$ by the same rule, with $\delta_M$ the operator of a representation $M$. Acting by an $\ell$-complex leaves $\delta_M^\ell$ unchanged, and the relations on $\delta_M$ that survive the action are exactly the polynomial relations $p(\delta_M^\ell)=0$ (Proposition~\ref{prop:preserved}). In the path algebra these define the quotients $\Lambda_p$ by $p(\alpha^\ell)$, with $\alpha$ the sum of the arrows, and the derivation preserves each of them. For $d\mid\ell$ and $p$ a product of linear factors, the module category of $\Lambda_p$ is exact in the sense of Etingof and Ostrik if and only if $p$ has distinct roots, and semisimple if and only if, in addition, $p(0)\ne0$ (Theorem~\ref{thm:exact}). The reason is that acting by the interval of length $\ell$ remembers exactly $\delta_M^\ell$ (Lemma~\ref{lem:induction}). Under the reading of their relations explained after Theorem~\ref{thm:exact}, the semisimple case answers a question of Kinser and Oswald.

At the root of unity, powers of $\partial$ can be divided by $[N]_q!$ only for $N<\ell$, so the exponential is truncated. For the two terms $\xi=\partial_V\otimes1$ and $\eta=K_V\otimes\partial_W$ of the tensor rule, the truncated exponential of the sum differs from the product of the truncated exponentials by one factor,
\[
\operatorname{Exp}_\ell(\xi)\operatorname{Exp}_\ell(\eta)=\bigl(1+S_\ell(q)\bigr)\operatorname{Exp}_\ell(\xi+\eta),
\qquad S_\ell(q)=\sum_{r=1}^{\ell-1}\frac{\xi^r\eta^{\ell-r}}{[r]_q!\,[\ell-r]_q!}
\]
(Theorem~\ref{thm:exp-defect}). The mixed terms that cancel in $(\xi+\eta)^\ell$ survive in $S_\ell(q)$. For $n=\ell$, the maps $1-\lambda S_\ell(q)$ are pairwise non-isomorphic monoidal structures on the identity functor of $\mathcal C$ (Corollary~\ref{cor:twist}); they are Mombelli's rank-one twists and represent the Davydov--Yetter class of the Taft algebra \cite{Mom13,FGS}.

Finally we construct actions of $\mathcal C$ on an abelian category $\mathcal A$. Any action sends the one-dimensional $\ell$-complex in degree one to an autoequivalence $T$ of $\mathcal A$, and the two-dimensional $\ell$-complex $0\to\Bbbk_1\to I_2\to\Bbbk_0\to0$ to an extension $0\to T\to E\to\mathrm{Id}\to0$ of functors. We reverse this, starting from $T$ and $E$. Sections of $E$ on projective objects need not be natural, and their failure to be natural is a twisted derivation $D$ on morphisms, of the kind found in Part~III. Adjoining an arrow $X_P\colon P\to TP$ that makes $D$ a commutator, $X_Qf-T(f)X_P=D(f)$, recovers the operator. The action of $V\in\mathcal C$ is then the conjugate of a shift by the truncated exponential of $\partial_V\otimes X$. Comparing two such actions with the action of their tensor product involves $X^\ell$, which is not a morphism of $\mathcal A$; a \emph{power relation} $\lambda_P\colon P\to T^\ell P$ is a morphism of $\mathcal A$ that stands in for it (Theorem~\ref{thm:ore-relation}). The result is an action with associativity correction
\[
J_{V,W}=1-S_\ell(q)_{V,W}\otimes\lambda
\]
(Theorem~\ref{thm:associator}). Changing the sections gives an equivalent action and changes $\lambda$ by an explicit amount (Proposition~\ref{prop:sections}). On the truncated cycle algebras $\Bbbk C_d/(\alpha^{m\ell})$, $d\mid\ell$, the power relations modulo the changes of sections that preserve $D$ form an affine space of dimension $m-1$ (Proposition~\ref{prop:parameters}).

\subsection*{Organization}
Part~I constructs the stencil products and classifies the monoidal and closed ones. Part~II counts the two closed products by height, measures the Leibniz defect of the incidence product, classifies the exact invariants for both products, and linearizes the counts. Part~III derives the tensor rule of $\ell$-complexes from twisted derivations on path algebras, studies the module categories of quotients of cycle path algebras, and constructs the actions from extensions of the identity. Part~III uses from Part~II only heights (Section~\ref{sec:heights}) and linearization (Section~\ref{sec:linearization}).

\subsection*{Relation to prior work}
Kapulkin and Kershaw \cite{KK} and Grenier and Kapulkin \cite{GK} classify closed and biclosed monoidal structures on categories of reflexive graphs, finding exactly two in each case. Reflexive graphs have a distinguished loop at every vertex, and their maps may collapse arrows onto these loops; the quivers here have no such loops, and the classification here is of the stencil construction. Closed products on quivers are Day convolutions of promonoidal structures on $0\rightrightarrows1$ \cite{Day}, and Section~\ref{sec:incidence} describes the two closed stencil products in this form.

The twisted tensor rule for $N$-complexes is due to Kapranov \cite{Kap}. Their homological algebra was developed by Kassel and Wambst \cite{KaW} and Dubois-Violette \cite{DV}, and Bichon \cite{Bi} showed that $N$-complexes form a category of comodules over a Hopf algebra. The Hopf structure on cyclic path algebras is treated in \cite{Cib}, and Hopf actions on path algebras in \cite{KW,KO}. What Section~\ref{sec:skew} adds is a reason for the tensor rule: it is the transpose of the twisted Leibniz rule that a normalized generator forces among twists of this form.

Etingof and Ostrik classify the indecomposable exact module categories over the Taft algebra \cite[Thm.~4.10]{EO}. Their proof constructs algebras from a generator $y$ with $y^\ell$ a scalar (see also \cite[\S8.1]{Mom}). Theorem~\ref{thm:exact} contains these as the case $p=y-c$, exact for every $c$ and semisimple exactly when $c\ne0$. The new content is the case of an arbitrary polynomial $p$, where exactness fails exactly at repeated roots, together with the case $\ell\mid n$.

Up to exchanging the tensor factors and a sign, $S_\ell(q)$ is the Davydov--Yetter $2$-cocycle of the Taft algebra of Faitg, Gainutdinov and Schweigert, whose class spans $H^2_{\mathrm{DY}}$ \cite[Prop.~6.5]{FGS}. The same coefficients occur in Mombelli's rank-one twists \cite{Mom13}, and for $\ell=2$ in Davydov's twists of Sweedler's algebra \cite{Dav}. Here $S_\ell(q)$ arises as the failure of the truncated exponential to be multiplicative, and it becomes the associativity correction of the actions. Faitg, Gainutdinov, Schweigert and Willprecht \cite{FGSW} set up the cohomology that controls deformations of mixed associators. For comodule algebras over Sweedler's algebra they compute it and obtain continuous families of non-exact module categories. For $n=\ell=d=2$, the parameter space of Proposition~\ref{prop:parameters} has the same dimension, $m-1$ on each truncated two-cycle, as their degree-two cohomology \cite[Prop.~5.9]{FGSW}. Proposition~\ref{prop:parameters} holds for every $\ell$ and every $d\mid\ell$. The precise relation between the two constructions is left open (Section~\ref{sec:parameters}).

\section*{Acknowledgments}
This material is based upon work supported by the National Science Foundation under Award
No.~DMS-2303334. The author would like to thank the Erwin and Peggy Kleinfeld Scholarship.

\section*{Use of computational tools}
Claude (Anthropic) and ChatGPT (OpenAI) were used to revise parts of the exposition, check
calculations and citations, and locate literature. The author reviewed and revised all such output
and takes full responsibility for the mathematical statements, proofs, and attributions.

\part{Stencil products}
\thispagestyle{partopening}
\markboth{Part I. Stencil products}{Part I. Stencil products}

The box product and the incidence product are built the same way: each contains copies of one factor indexed by pieces of the other, glued where they meet. In the box product the copies are indexed by vertices and meet at vertices; in the incidence product they are indexed by arrows and meet along arrows. Part~I makes this one construction, with the indexing piece $U$ as a parameter, and asks which choices of $U$ give a well-behaved product. Section~\ref{sec:stencil} shows that exactly four stencils give monoidal products. Section~\ref{sec:incidence} shows that exactly two of them, the vertex and the arrow, give closed products, and reads the incidence product off the box product square by square.

\section*{Conventions}

A \emph{quiver} (or directed graph) $G$ is a pair of sets with two functions
\[
G=\bigl(G_1\overset{s_G}{\underset{t_G}{\rightrightarrows}}G_0\bigr),
\]
vertices $G_0$ and arrows $a\in G_1$ running from $s_G(a)$ to $t_G(a)$; loops and parallel arrows are allowed. A map $f\colon G\to H$ is a pair $(f_0,f_1)$ with $f_0s_G=s_Hf_1$ and $f_0t_G=t_Hf_1$. The category $\Graph$ is the category of presheaves on the category with two objects $0,1$ and two morphisms $0\rightrightarrows 1$, and $G(0)=G_0$, $G(1)=G_1$. Limits and colimits in $\Graph$ are computed separately on vertices and on arrows.

The elementary stencils are
\[
\varnothing\ (\text{empty}),\qquad
\bullet\ (\text{one vertex}),\qquad
\ee=(\,\bullet\to\bullet\,)\ (\text{one arrow}),\qquad
\oo\ (\text{one vertex, one loop}).
\]
$\varnothing$ is initial, $\oo$ is terminal, and $\bullet$, $\ee$ are the two representables: $\Hom(\bullet,G)=G_0$ and $\Hom(\ee,G)=G_1$. Write $\oo_m$ for the bouquet with one vertex and $m$ loops, including $\oo_0=\bullet$; the same notation applies to infinite cardinalities. For a set $A$, $\mathrm{disc}(A)$ is the discrete quiver with vertex set $A$ and no arrows, and for a quiver $G$, $A\cdot G=\coprod_{A}G$ is the disjoint union of copies of $G$ indexed by $A$.

We allow arbitrary quivers in the stencil and closedness theorems. All quivers being counted are finite. Connectedness refers to the underlying undirected graph. The directed path $P_m$ has vertices $0,\ldots,m$ and arrows $i\to i+1$; the directed cycle $C_n$ has vertices $\Z/n$ and arrows $i\to i+1$. Lengths in the finite path and cycle product formulas are positive. We write $P_\infty$ for the ray on $\mathbb N$ and $C_0$ for the line on $\Z$. Write $[n]_x=1+x+\cdots+x^{n-1}$ and $\Z/0=\Z$.

\section{The stencil construction and unit classification}\label{sec:stencil}

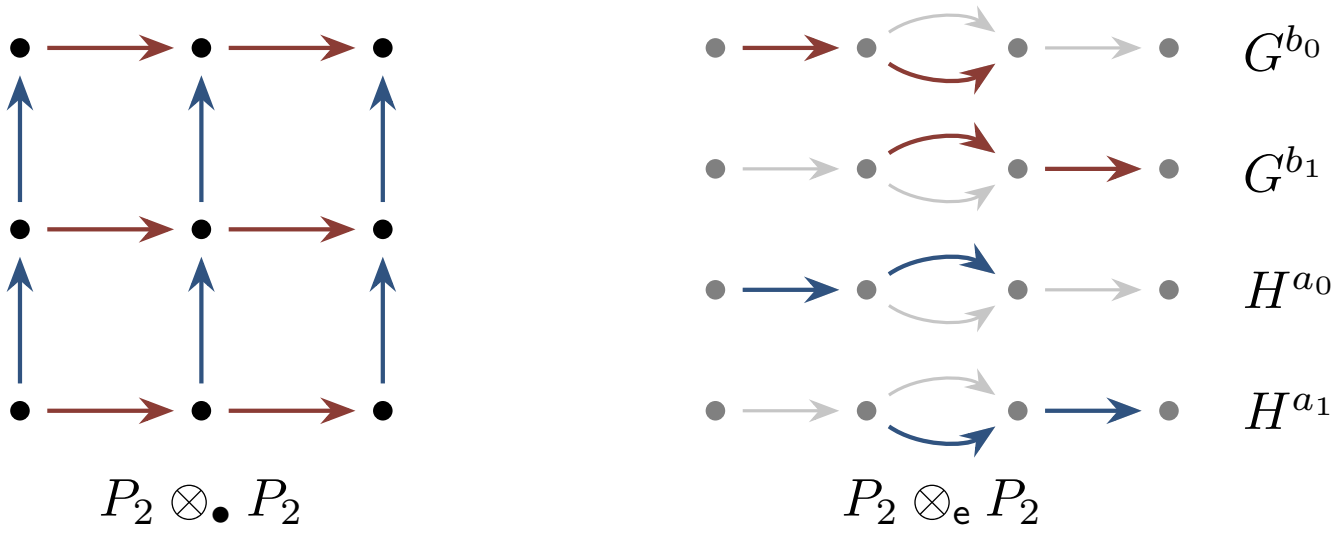
\begin{figure}[htbp]\centering
\begin{tikzpicture}[graph,vertex/.style={circle,fill,inner sep=1.3pt},
  hl/.style={->,thick,shorten <=3pt,shorten >=3pt},
  base/.style={->,gray!45,shorten <=3pt,shorten >=3pt}]
\begin{scope}[x=1.2cm,y=1.2cm]
\foreach \i in {0,1,2}{\foreach \j in {0,1,2}{\node[vertex] (b\i\j) at (\i,\j) {};}}
\foreach \j in {0,1,2}{\draw[hl,chainA] (b0\j)--(b1\j); \draw[hl,chainA] (b1\j)--(b2\j);}
\foreach \i in {0,1,2}{\draw[hl,chainB] (b\i0)--(b\i1); \draw[hl,chainB] (b\i1)--(b\i2);}
\node at (1,-.5) {$P_2\otimes_\bullet P_2$};
\end{scope}
\begin{scope}[xshift=4.6cm,x=1cm,y=.8cm]
\foreach \k/\lab in {0/{G^{b_0}},1/{G^{b_1}},2/{H^{a_0}},3/{H^{a_1}}}{
 \begin{scope}[yshift=-\k*.8cm+2.4cm]
 \foreach \r in {0,1,2,3}{\node[vertex,gray] (v\k\r) at (\r,0) {};}
 \draw[base] (v\k0)--(v\k1);
 \draw[base] (v\k1) to[bend left=35] (v\k2);
 \draw[base] (v\k1) to[bend right=35] (v\k2);
 \draw[base] (v\k2)--(v\k3);
 \node[anchor=west,font=\small] at (3.35,0) {$\lab$};
 \end{scope}}
\draw[hl,chainA] (v00)--(v01); \draw[hl,chainA] (v01) to[bend right=35] (v02);
\draw[hl,chainA] (v11) to[bend left=35] (v12); \draw[hl,chainA] (v12)--(v13);
\draw[hl,chainB] (v20)--(v21); \draw[hl,chainB] (v21) to[bend left=35] (v22);
\draw[hl,chainB] (v31) to[bend right=35] (v32); \draw[hl,chainB] (v32)--(v33);
\node at (1.5,-.75) {$P_2\otimes_\ee P_2$};
\end{scope}
\end{tikzpicture}
\caption{The images of the indexed copies after gluing, for $G=H=P_2$. Left: the box product has three copies of $G$ (red), one for each vertex of $H$, and three copies of $H$ (blue), one for each vertex of $G$; they meet at vertices. Right: the incidence product of Figure~\ref{fig:squares}, drawn four times, each time highlighting one copy: $G^{b_j}$ for each arrow $b_j$ of $H$ (red) and $H^{a_i}$ for each arrow $a_i$ of $G$ (blue). The images of $G^{b_j}$ and $H^{a_i}$ share exactly the arrow $(a_i,b_j)$. In general the maps from the copies into the product need not be injective.}\label{fig:copies}
\end{figure}

A product of quivers should contain each factor many times. The box product $G\otimes_\bullet H$ contains a copy of $G$ for each vertex of $H$ and a copy of $H$ for each vertex of $G$. A vertex of $H$ is a map $\bullet\to H$, and two copies meet at the vertex picked out by a pair of such maps. The incidence product does the same with $\ee$ in place of $\bullet$: a copy of $G$ for each arrow $\ee\to H$, a copy of $H$ for each arrow of $G$, and two copies meet along a shared arrow (Figure~\ref{fig:copies}). Replacing $\bullet$ or $\ee$ by an arbitrary quiver $U$ gives the general construction.

\begin{definition}
Fix a quiver $U$, the \emph{stencil}. For quivers $G,H$ let
\begin{equation}\label{eq:interface}
G\otimes_U H=
\Bigl(\coprod_{\psi:U\to H}G\Bigr)
\ \sqcup_{\displaystyle\coprod_{(\varphi,\psi)}U}\
\Bigl(\coprod_{\varphi:U\to G}H\Bigr),
\end{equation}
where $\varphi$ ranges over $\Hom(U,G)$, $\psi$ over $\Hom(U,H)$, and the copy of $U$ indexed by $(\varphi,\psi)$ maps by $\varphi$ into the $\psi$-indexed copy of $G$ and by $\psi$ into the $\varphi$-indexed copy of $H$.
\end{definition}

Figure~\ref{fig:pushout} shows the construction as a pushout. Write $G^\psi$ for the $\psi$-indexed copy of $G$ and $H^\varphi$ for the $\varphi$-indexed copy of $H$.

\begin{figure}[htbp]\centering
\begin{tikzcd}[column sep=4.5em,row sep=2.6em]
\displaystyle\coprod_{(\varphi,\psi)}U\arrow[r,"\coprod\varphi"]\arrow[d,"\coprod\psi"']&\displaystyle\coprod_{\psi}G\arrow[d]\\
\displaystyle\coprod_{\varphi}H\arrow[r]&G\otimes_UH
\end{tikzcd}
\caption{The stencil product as a pushout. The copy of $U$ indexed by $(\varphi,\psi)$ maps by $\varphi$ into the copy $G^\psi$ and by $\psi$ into the copy $H^\varphi$.}\label{fig:pushout}
\end{figure}
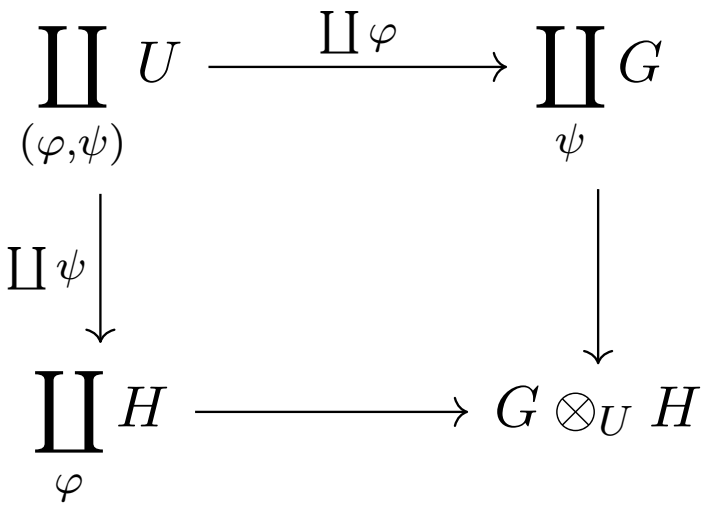 Since pushouts are computed componentwise, for $\ast\in\{0,1\}$ (vertices or arrows)
\begin{equation}\label{eq:component}
(G\otimes_U H)(\ast)\cong
\bigl(G(\ast)\times\Hom(U,H)\bigr)
\sqcup_{U(\ast)\times\Hom(U,G)\times\Hom(U,H)}
\bigl(\Hom(U,G)\times H(\ast)\bigr),
\end{equation}
that is, the disjoint union of the two products modulo the equivalence relation generated by
\begin{equation}\label{eq:relation}
(\varphi(u),\psi)\sim(\varphi,\psi(u))\qquad(u\in U(\ast),\ \varphi\in\Hom(U,G),\ \psi\in\Hom(U,H)).
\end{equation}
The source of the class of $(a,\psi)$, $a\in G_1$, is the class of $(s_G(a),\psi)$, and the source of the class of $(\varphi,b)$, $b\in H_1$, is the class of $(\varphi,s_H(b))$; targets likewise. These are well defined because $\varphi,\psi$ are maps of quivers.

For $f\colon G\to G'$ and $f'\colon H\to H'$, the map $f\otimes_U f'$ sends the copy $G^\psi$ to $G'^{\,f'\psi}$ by $f$, and the copy $H^\varphi$ to $H'^{\,f\varphi}$ by $f'$; it respects \eqref{eq:relation}, so $\otimes_U$ is a bifunctor. Exchanging the two summands of \eqref{eq:interface} gives a natural isomorphism $G\otimes_UH\cong H\otimes_UG$ which squares to the identity.

There is always a canonical map
\begin{equation}\label{eq:pair}
\pair_{G,H}\colon \Hom(U,G)\times\Hom(U,H)\longrightarrow\Hom(U,G\otimes_UH),
\end{equation}
sending $(\varphi,\psi)$ to the structure map of the $(\varphi,\psi)$-indexed copy of $U$; it is the common image of $\varphi$ in $G^\psi$ and of $\psi$ in $H^\varphi$.

\begin{example}[the four basic stencils]\label{ex:four}
Each line is read off from \eqref{eq:component}.
\begin{enumerate}[label=(\alph*)]
\item $U=\varnothing$. Then $\Hom(\varnothing,-)$ is a singleton and nothing is glued: $G\otimes_\varnothing H=G\sqcup H$.
\item $U=\bullet$. Then $\Hom(\bullet,-)=(-)_0$. On vertices both products are $G_0\times H_0$ and they are identified; on arrows there is nothing to glue:
\[
(G\otimes_\bullet H)_0=G_0\times H_0,\qquad (G\otimes_\bullet H)_1=(G_1\times H_0)\sqcup(G_0\times H_1).
\]
This is the box product of quivers.
\item $U=\ee$. Then $\Hom(\ee,-)=(-)_1$. On arrows the two copies of $G_1\times H_1$ are identified; on vertices the two vertices $0\to1$ of $\ee$ give the relations
\[
(G\otimes_\ee H)_1=G_1\times H_1,\qquad
(G\otimes_\ee H)_0=\frac{(G_0\times H_1)\sqcup(G_1\times H_0)}{\sim},\qquad
\begin{aligned}
(s_G(a),b)&\sim(a,s_H(b)),\\
(t_G(a),b)&\sim(a,t_H(b)),
\end{aligned}
\]
for $a\in G_1$, $b\in H_1$. The arrow $(a,b)$ runs from the class of $(s_G(a),b)$ to the class of $(t_G(a),b)$. This is the \emph{incidence product}.
\item $U=\oo$. Then $\Hom(\oo,G)$ is the set of loops of $G$. For a loop $\varphi$ write $v_\varphi$ for its vertex. The product is $G\times\{\text{loops of }H\}$ and $\{\text{loops of }G\}\times H$ glued along $\{\text{loops of }G\}\times\{\text{loops of }H\}$:
\[
(v_\varphi,\psi)\sim(\varphi,v_\psi),\qquad (\varphi,\psi)_{\text{arrow in }G^\psi}=(\varphi,\psi)_{\text{arrow in }H^\varphi}.
\]
\end{enumerate}
\end{example}

Every quiver $U$ gives a symmetric bifunctor. The question is which ones are monoidal products. The two conditions that can fail are a unit and associativity; once both hold, the coherence diagrams commute automatically for the stencils that survive (Proposition~\ref{prop:wide}).

\begin{definition}
A quiver $U$ is a \emph{unit stencil} if $\otimes_U$ has a unit object with natural unit isomorphisms and is associative up to isomorphism: $(G\otimes_UG')\otimes_UG''\cong G\otimes_U(G'\otimes_UG'')$ for all $G,G',G''$.
\end{definition}

\begin{theorem}\label{thm:stencils}
Up to isomorphism, the unit stencils are exactly
\[
\varnothing,\qquad \bullet,\qquad \ee,\qquad \oo,
\]
the initial quiver, the two representables, and the terminal quiver. For each of them $(\Graph,\otimes_U,U)$ is a symmetric monoidal category.
\end{theorem}

Unitality forces $\End(U)=\{\mathrm{id}_U\}$ (Proposition~\ref{prop:unit}); associativity forces $U$ to have at most one arrow (Proposition~\ref{prop:assoc}); and the four resulting products are associative (Proposition~\ref{prop:wide}).

\subsection{Unitality}

The candidate unit is $U$ itself: $G\otimes_UU$ glues a copy of $U$ to $G$ along each map $U\to G$, indexed by the maps $U\to U$. If $\mathrm{id}_U$ is the only such map, each copy of $U$ is glued onto its own image and nothing is added. The proposition below shows that this is also necessary. Its proof uses that a natural transformation of the identity functor of $\Graph$ is determined on the representables.

\begin{lemma}\label{lem:noendo}
The identity functor of $\Graph$ has no natural endomorphism other than the identity.
\end{lemma}

\begin{proof}
Let $\vartheta\colon\mathrm{Id}\Rightarrow\mathrm{Id}$ be natural. The only endomorphism of $\bullet$ is the identity, and the only endomorphism of $\ee$ is the identity (the arrow must go to the arrow, hence its endpoints are fixed). For a vertex $v\colon\bullet\to G$, naturality gives $\vartheta_G\circ v=v\circ\vartheta_\bullet=v$; for an arrow $a\colon\ee\to G$, $\vartheta_G\circ a=a$. So $\vartheta_G$ fixes every vertex and arrow.
\end{proof}

\begin{proposition}\label{prop:unit}
$\otimes_U$ has a unit object if and only if $\End(U)=\{\mathrm{id}_U\}$, and then the unit is $U$.
\end{proposition}

\begin{proof}
\emph{If.} With $\Hom(U,U)=\{\mathrm{id}_U\}$, formula \eqref{eq:component} for $G\otimes_UU$ reads
$G(\ast)\sqcup_{U(\ast)\times\Hom(U,G)}\bigl(\Hom(U,G)\times U(\ast)\bigr)$, where the right-hand leg $(u,\varphi)\mapsto(\varphi,u)$ is a bijection. A pushout along a bijection returns the other corner, so $G\otimes_UU\cong G$, naturally in $G$. The left unit follows by symmetry.

\emph{Only if.} Let $\one$ be a unit, with natural isomorphism $\upsilon_G\colon G\otimes_U\one\to G$.

\smallskip\noindent\emph{Case 1: $U=\varnothing$ or $U=\bullet$.} Then $\End(U)$ is trivial.

\smallskip\noindent\emph{Case 2: $U$ is discrete with at least two vertices.} If either factor is empty, the product is empty. For nonempty $G,H$, fix distinct $u_1,u_2\in U_0$ and write $\const_v$ and $\const_w$ for the constant maps into the two factors. Every vertex representative is equivalent to one of the form $(v,\const_w)$, since
\[
(v,\psi)\sim(\const_v,\psi(u_1))\sim(v,\const_{\psi(u_1)}),\qquad
(\varphi,w)\sim(\varphi(u_1),\const_w).
\]
For fixed $w$, choosing $\varphi$ with $\varphi(u_1)=v$ and $\varphi(u_2)=v'$ identifies $(v,\const_w)$ and $(v',\const_w)$. For fixed $v$, choosing $\psi$ with $\psi(u_1)=w$ and $\psi(u_2)=w'$ likewise identifies $(v,\const_w)$ and $(v,\const_{w'})$. Thus the product has exactly one vertex. Taking $G=\bullet\sqcup\bullet$ rules out a unit.

\smallskip\noindent\emph{Case 3: $U$ has an arrow.} Then $\Hom(U,\bullet)=\varnothing$, so $\bullet\otimes_U\one=\Hom(U,\one)\cdot\bullet$. This must be $\bullet$, so $\Hom(U,\one)=\{\varphi_\one\}$ is a single map. Now \eqref{eq:interface} becomes
\[
G\otimes_U\one=G\ \sqcup_{\Hom(U,G)\cdot U}\ \Hom(U,G)\cdot \one,
\]
a copy of $\one$ glued along $\varphi_\one$ to each $\varphi(U)$. Let $\mathrm{in}_G\colon G\to G\otimes_U\one$ be the coprojection from $G=G^{\varphi_\one}$; it is natural in $G$. By Lemma~\ref{lem:noendo}, $\upsilon_G\circ \mathrm{in}_G=\mathrm{id}_G$, so $\mathrm{in}_G=\upsilon_G^{-1}$ is an isomorphism for every $G$.

Take $G=U$ and let $\mathrm{in}^\one\colon \one\to U\otimes_U\one$ be the coprojection from the copy of $\one$ indexed by $\mathrm{id}_U$. The pushout square gives $\mathrm{in}^\one\circ\varphi_\one=\mathrm{in}_U$, so $\mathrm{in}_U^{-1}\circ\mathrm{in}^\one\colon \one\to U$ is a left inverse of $\varphi_\one$, and $\varphi_\one$ is injective on vertices and on arrows.

Take $G=\one$. Since $\Hom(U,\one)=\{\varphi_\one\}$, $\one\otimes_U\one=\one\sqcup_U\one$ is the pushout of $\varphi_\one$ along itself. As $\varphi_\one$ is injective, an element of the second copy of $\one(\ast)$ outside $\varphi_\one(U(\ast))$ is not identified with anything in the first copy. Surjectivity of $\mathrm{in}_\one$ (the first coprojection) therefore forces $\one(\ast)=\varphi_\one(U(\ast))$ for $\ast=0,1$. So $\varphi_\one\colon U\to \one$ is an isomorphism, and $\End(U)\cong\Hom(U,\one)$ is a point.
\end{proof}

\begin{remark}
For example, the directed path $P_n$ ($n+1$ vertices $0,\dots,n$, arrows $i\to i+1$) has $\End(P_n)=\{\mathrm{id}\}$ for $n\ge1$, because an endomorphism must send the first arrow to an arrow followed by $n-1$ further composable arrows. So unitality alone leaves infinitely many stencils, and associativity is what cuts the list down.
\end{remark}

\subsection{Associativity}

Unitality leaves infinitely many stencils, such as all the paths $P_n$. Associativity is tested by multiplying with a single vertex. If $U$ has an arrow, there are no maps from $U$ to a discrete quiver, so $G\otimes_U\bullet$ is the discrete quiver on the set of maps $U\to G$. Comparing the two bracketings with $\bullet$ therefore compares numbers of maps out of $U$.

\begin{lemma}\label{lem:points}
Suppose $U$ has an arrow and $(G\otimes_UH)\otimes_U\bullet\cong G\otimes_U(H\otimes_U\bullet)$. Then
\[
\bigl|\Hom(U,G\otimes_UH)\bigr|=\bigl|\Hom(U,G)\bigr|\cdot\bigl|\Hom(U,H)\bigr|.
\]
\end{lemma}

\begin{proof}
As $U$ has an arrow, $\Hom(U,\bullet)=\varnothing$ and $\Hom(U,\mathrm{disc}(A))=\varnothing$. By \eqref{eq:interface}, $G'\otimes_U\bullet=\mathrm{disc}(\Hom(U,G'))$ and $G'\otimes_U\mathrm{disc}(A)=\mathrm{disc}(\Hom(U,G')\times A)$ for every quiver $G'$ and set $A$. Hence the left side is $\mathrm{disc}(\Hom(U,G\otimes_UH))$ and the right side is $\mathrm{disc}(\Hom(U,G)\times\Hom(U,H))$.
\end{proof}

\begin{proposition}\label{prop:assoc}
If $U$ has an arrow and is a unit stencil, then $U\cong\ee$ or $U\cong\oo$.
\end{proposition}

\begin{proof}
Apply Lemma~\ref{lem:points} with $G=\oo$ and $H=\oo_2$. Every map $U\to\oo$ is the unique one, and a map $U\to\oo_2$ is a free choice of loop for each arrow, so the right side is $1\cdot 2^{|U_1|}$.

Compute $\oo\otimes_U\oo_2$ from \eqref{eq:component}. On vertices, every $(*,\psi)$ is identified with $(!,\text{the vertex})$ through any vertex of $U$, giving one vertex. On arrows, the elements are the pairs $(*,\psi)$ together with the two loops $a_1,a_2$ of $\oo_2$, and \eqref{eq:relation} identifies $(*,\psi)$ with $\psi(u)$ for every arrow $u$ of $U$. If $|U_1|\ge2$, some $\psi$ uses both $a_1$ and $a_2$, so $a_1\sim a_2$ and everything collapses: $\oo\otimes_U\oo_2\cong\oo$, whose $U$-points form a single element. Then $1=2^{|U_1|}$ with $|U_1|\ge 2$, a contradiction. Hence $U$ has exactly one arrow.

By Proposition~\ref{prop:unit}, $\End(U)$ is trivial. An isolated vertex of $U$ could be sent to an endpoint of the arrow while everything else is fixed, giving a non-identity endomorphism; so $U$ has no isolated vertex. A single arrow with no other vertices is $\ee$ (distinct endpoints) or $\oo$ (a loop).
\end{proof}

\begin{example}\label{ex:P2}
For the stencil $U=P_2$, which has $\End(P_2)=\{\mathrm{id}\}$, the computation of Proposition~\ref{prop:assoc} gives $|\Hom(P_2,\oo\otimes_{P_2}\oo_2)|=1\neq4$. $P_3\otimes_{P_2}P_3\cong P_4$ (the four copies of $P_2$ glue two copies of $P_3$ on each side into one path), so $|\Hom(P_2,P_3\otimes_{P_2}P_3)|=3$, while $|\Hom(P_2,P_3)|^2=4$. Here $\pair_{G,H}$ fails to be injective: the copies indexed by (first, second) and (second, first) embeddings coincide.
\end{example}

\subsection{Coherent monoidal structures}

\begin{figure}[htbp]\centering
\begin{tikzcd}[column sep=1.2em,row sep=2.2em]
&\displaystyle\coprod_{(\varphi',\varphi'')}G&\\
&\displaystyle\coprod_{(\varphi,\varphi',\varphi'')}U\arrow[u]\arrow[dl]\arrow[dr]&\\
\displaystyle\coprod_{(\varphi,\varphi'')}G'&&\displaystyle\coprod_{(\varphi,\varphi')}G''
\end{tikzcd}
\caption{The three-armed star whose colimit is $\Star(G,G',G'')$. The copy of $U$ indexed by $(\varphi,\varphi',\varphi'')$ maps by $\varphi$, $\varphi'$ and $\varphi''$ into the copies of $G$, $G'$ and $G''$ indexed by the other two maps. Both bracketings of the triple product are colimits of this diagram.}\label{fig:star}
\end{figure}
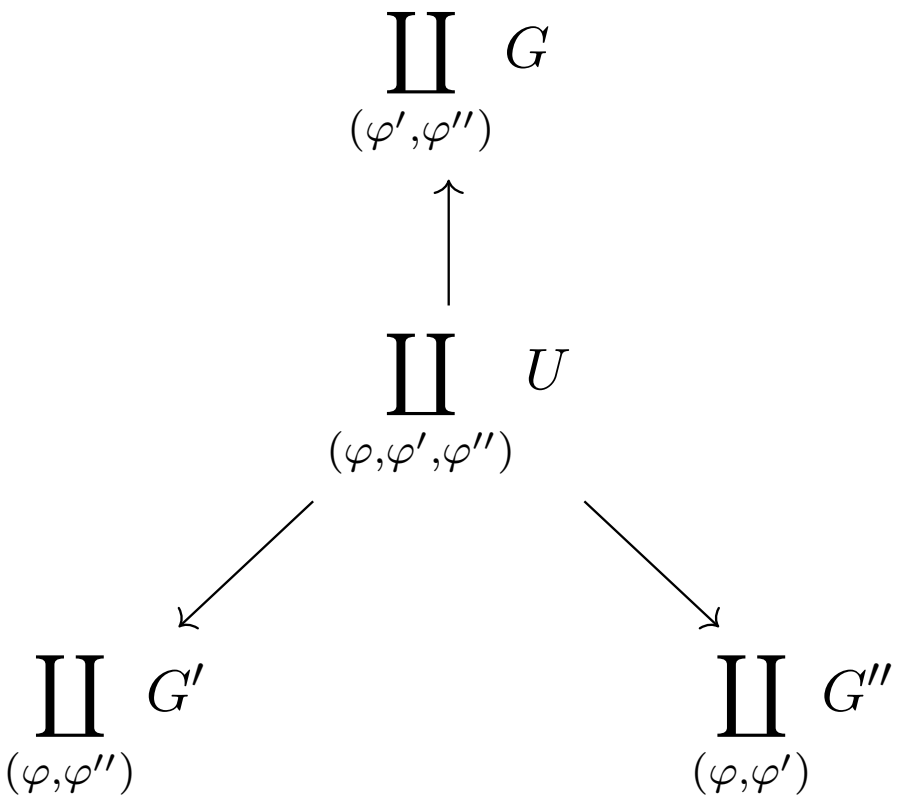

For the four surviving stencils the maps from $U$ into a product are exactly the pairs of maps into the factors. So a triple product is glued from copies of each factor indexed by pairs of maps into the other two, and both bracketings describe the same gluing (Figure~\ref{fig:star}).

\begin{lemma}\label{lem:pair}
For $U\in\{\varnothing,\bullet,\ee,\oo\}$ the map $\pair_{G,H}$ of \eqref{eq:pair} is a bijection for all $G,H$.
\end{lemma}

\begin{proof}
For $\varnothing$ both sides are singletons. For $\bullet$ and $\ee$, $\Hom(U,G\otimes_UH)$ is $(G\otimes_\bullet H)_0=G_0\times H_0$, resp.\ $(G\otimes_\ee H)_1=G_1\times H_1$, by Example~\ref{ex:four}. For $\oo$, call a vertex \emph{looped} if it carries a loop, and write $\Loop_G(v)$ for the loops at $v$. The relation $(v_\varphi,\psi)\sim(\varphi,v_\psi)$ relates every element of $\{v\}\times\Loop_H(w)$ to every element of $\Loop_G(v)\times\{w\}$, for each pair $(v,w)$. So the vertex classes are the blocks $\{v\}\times\Loop_H(w)\ \sqcup\ \Loop_G(v)\times\{w\}$ for $v,w$ both looped, and singletons otherwise. In particular the class of $(v,\psi)$ determines $v$. An arrow $(a,\psi)$ with $a\colon v\to v'$ in $G$ is therefore a loop only if $v=v'$, i.e.\ $a$ is a loop; symmetrically for $(\varphi,b)$. So the loops of $G\otimes_\oo H$ are the pairs $(\varphi,\psi)$ of loops, which is the image of $\pair_{G,H}$, and distinct pairs remain distinct arrows.
\end{proof}

\begin{proposition}\label{prop:wide}
Let $U\in\{\varnothing,\bullet,\ee,\oo\}$. For quivers $G,G',G''$, both $(G\otimes_UG')\otimes_UG''$ and $G\otimes_U(G'\otimes_UG'')$ are canonically isomorphic to the colimit $\Star(G,G',G'')$ of the star-shaped diagram with centre $\coprod_{(\varphi,\varphi',\varphi'')}U$ and three arms
\[
\coprod_{(\varphi',\varphi'')}G,\qquad\coprod_{(\varphi,\varphi'')}G',\qquad\coprod_{(\varphi,\varphi')}G'',
\]
where $\varphi,\varphi',\varphi''$ range over $\Hom(U,G),\Hom(U,G'),\Hom(U,G'')$, and the copy of $U$ indexed by $(\varphi,\varphi',\varphi'')$ maps by $\varphi$ into the copy of $G$ indexed by $(\varphi',\varphi'')$, and likewise into the copies of $G'$ and $G''$. Consequently $(\Graph,\otimes_U,U)$ is symmetric monoidal.
\end{proposition}

\begin{proof}
By Lemma~\ref{lem:pair}, $\Hom(U,G\otimes_UG')=\Hom(U,G)\times\Hom(U,G')$, the pair $(\varphi,\varphi')$ corresponding to the copy of $U$ it indexes. So
\[
(G\otimes_UG')\otimes_UG''=\Bigl(\coprod_{\varphi''}G\otimes_UG'\Bigr)\sqcup_{\coprod_{(\varphi,\varphi',\varphi'')}U}\Bigl(\coprod_{(\varphi,\varphi')}G''\Bigr).
\]
Coproducts commute with pushouts, so $\coprod_{\varphi''}G\otimes_UG'$ is the pushout of the first two arms of the star over the centre. Gluing the third arm along the same centre is the colimit of the full star (colimits computed in stages). Both bracketings give the colimit of this indexed star. The same argument with $n$ factors identifies every bracketing of an $n$-fold product with the colimit of the corresponding $n$-armed star, and all associators are the canonical comparison maps between colimit presentations. The pentagon, triangle and hexagon commute because two maps out of a colimit agreeing on the arms agree.
\end{proof}

\begin{proof}[Proof of Theorem~\ref{thm:stencils}]
If $U$ has no arrows, Proposition~\ref{prop:unit} (Case 2) leaves $U=\varnothing$ or $\bullet$. If $U$ has an arrow, Proposition~\ref{prop:assoc} leaves $\ee$ and $\oo$. All four have only the identity endomorphism, hence are unital, and Proposition~\ref{prop:wide} gives the symmetric monoidal structure.
\end{proof}

\section{The two closed products}\label{sec:incidence}

A product is closed when tensoring with a fixed quiver has a right adjoint, that is, when maps out of $G'\otimes_UG$ correspond to maps from $G'$ into an internal Hom $[G,H]$. Then $G'\otimes_U-$ preserves colimits, so the product of any two quivers is determined by the products of the two building blocks $\bullet$ and $\ee$, from which every quiver is glued. The vertex and arrow stencils are exactly these building blocks: they represent evaluation at vertices and at arrows. Their products admit right adjoints in each variable, and the internal Hom has an explicit description. For $b\in H_1$, the copy $G^b$ maps into $G\otimes_\ee H$ by $v\mapsto[(v,b)]$, $a\mapsto(a,b)$; for $a\in G_1$, the copy $H^a$ maps in by $w\mapsto[(a,w)]$, $b\mapsto(a,b)$. The two images of $G^b$ and $H^a$ share the arrow $(a,b)$.

\begin{theorem}\label{thm:ihom}
The symmetric monoidal category $(\Graph,\otimes_\ee,\ee)$ is closed, with internal Hom
\[
[G,H]=\Bigl(\Hom(G,H)\overset{s}{\underset{t}{\rightrightarrows}}\Set(G_1,H_0)\Bigr),\qquad s(f)=f_0s_G,\quad t(f)=f_0t_G.
\]
\end{theorem}

\begin{proof}
A map $\Phi\colon G'\otimes_\ee G\to H$ restricts along the copies to maps $\Phi^{a'}\colon G\to H$ ($a'\in G'_1$) and $\Phi_b\colon G'\to H$ ($b\in G_1$), and by the pushout property $\Phi$ is exactly such a family agreeing on the shared arrows: $\Phi^{a'}_1(b)=(\Phi_b)_1(a')$, with endpoints included. Given the $\Phi^{a'}$, the arrow part of each $\Phi_b$ is determined, and its vertex part must satisfy $(\Phi_b)_0(s_{G'}a')=s_H\Phi^{a'}_1(b)=\Phi^{a'}_0(s_Gb)$ and similarly for targets; it is free on isolated vertices of $G'$.

Define a map $\widetilde \Phi\colon G'\to[G,H]$: an arrow $a'$ goes to $\Phi^{a'}\in\Hom(G,H)$, and a vertex $v'$ goes to the function $b\mapsto(\Phi_b)_0(v')$ in $\Set(G_1,H_0)$. The compatibility just derived says precisely that the source of $\widetilde \Phi(a')$, namely $\Phi^{a'}_0s_G$, is the image of $s_{G'}(a')$, and likewise for targets. This is a bijection $\Hom(G'\otimes_\ee G,H)\cong\Hom(G',[G,H])$, natural in $G',G,H$.
\end{proof}

The formula can also be derived from the adjunction on the representables: $\bullet\otimes_\ee G\cong\mathrm{disc}(G_1)$ and $\ee\otimes_\ee G\cong G$. The two maps $\bullet\rightrightarrows\ee$ induce the source and target maps of the internal Hom. It would be interesting to compare this construction with Pultr adjunctions \cite{FT}.

\begin{corollary}
Among the unit stencils, exactly the two representables give closed monoidal products.
\end{corollary}
\begin{proof}
For the box product the vertices of the internal Hom are maps of quivers $G\to H$. An arrow from $f$ to $g$ chooses, at each vertex $v$ of $G$, an arrow $f(v)\to g(v)$ of $H$. Restriction to the indexed copies in the box product gives the adjunction (cf.\ \cite{GR}). For the incidence product use Theorem~\ref{thm:ihom}. For nonempty $G$, $G\sqcup-$ fails to preserve the initial object. For the loop stencil, $\bullet\otimes_\oo H=\mathrm{disc}(\Loop(H))$ fails to preserve the coequalizer $\bullet\rightrightarrows\ee\to\oo$ that identifies the two endpoints: its image is $\varnothing\rightrightarrows\varnothing\to\bullet$. Thus neither functor has a right adjoint.
\end{proof}
The cartesian product $G\times H$, with vertices $G_0\times H_0$ and arrows $G_1\times H_1$, is also closed, since $\Graph$ is a presheaf category; its unit is the terminal quiver $\oo$. It is not a stencil product: by Proposition~\ref{prop:unit} the unit of $\otimes_U$ is $U$, so the stencil would be $\oo$, but $\bullet\otimes_\oo\bullet=\varnothing$ while $\bullet\times\bullet=\bullet$.

Both closed products preserve colimits separately. Let $\mathcal I$ be the indexing category with shape $0\rightrightarrows1$, and $y$ its Yoneda embedding. For $U\in\{\bullet,\ee\}$, the density formula $G\cong\int^{c\in\mathcal I}G(c)\cdot y(c)$ gives
\[
(G\otimes_UH)(c'')\cong\int^{c,c'\in\mathcal I}G(c)\times H(c')\times\Hom(y(c''),y(c)\otimes_Uy(c')).
\]
The associativity and unit constraints of $\otimes_U$ induce the corresponding promonoidal constraints on the kernel $\Hom(y(c''),y(c)\otimes_Uy(c'))$. This is a promonoidal Day convolution \cite{Day}.

\begin{example}\label{ex:ihom}
(a) $[\ee,H]\cong H$: its arrows are $\Hom(\ee,H)=H_1$, its vertices are $\Set(\ee_1,H_0)=H_0$, and an arrow goes from its source to its target.
(b) $[\bullet,H]\cong\oo_{|H_0|}$: its arrows are the vertices of $H$, and it has a single vertex, the empty function.
(c) $[C_n,C_m]$: a map of quivers $C_n\to C_m$ exists only if $m\mid n$, and then there are $m$ of them, the rotations. The vertices are all $m^n$ functions from the arrows of $C_n$ to the vertices of $C_m$, and the rotation by $k$ runs from the function $i\mapsto i+k$ to the function $i\mapsto i+k+1$. Thus $[C_n,C_m]$ is the disjoint union of $C_m$ and $m^n-m$ isolated vertices when $m\mid n$, and is discrete on $m^n$ vertices otherwise.
\end{example}

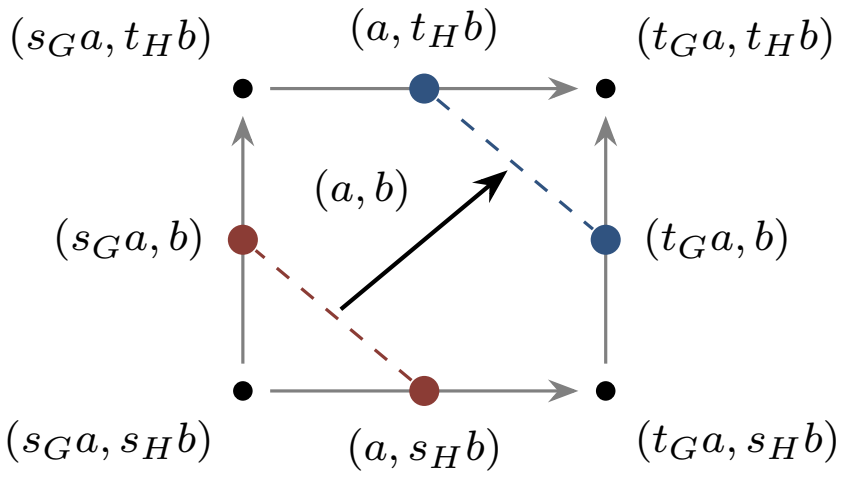
\begin{figure}[htbp]\centering
\begin{tikzpicture}[graph,x=2.4cm,y=2cm,vertex/.style={circle,fill,inner sep=1.3pt},mid/.style={circle,fill,inner sep=2pt}]
\node[vertex,label=below left:{\scriptsize$(s_Ga,s_Hb)$}] (ss) at (0,0) {};
\node[vertex,label=below right:{\scriptsize$(t_Ga,s_Hb)$}] (ts) at (1,0) {};
\node[vertex,label=above left:{\scriptsize$(s_Ga,t_Hb)$}] (st) at (0,1) {};
\node[vertex,label=above right:{\scriptsize$(t_Ga,t_Hb)$}] (tt) at (1,1) {};
\draw[->,gray,shorten <=3pt,shorten >=3pt] (ss)--(ts); \draw[->,gray,shorten <=3pt,shorten >=3pt] (st)--(tt);
\draw[->,gray,shorten <=3pt,shorten >=3pt] (ss)--(st); \draw[->,gray,shorten <=3pt,shorten >=3pt] (ts)--(tt);
\node[mid,chainA,label=below:{\scriptsize$(a,s_Hb)$}] (bot) at (.5,0) {};
\node[mid,chainA,label=left:{\scriptsize$(s_Ga,b)$}] (lef) at (0,.5) {};
\node[mid,chainB,label=above:{\scriptsize$(a,t_Hb)$}] (top) at (.5,1) {};
\node[mid,chainB,label=right:{\scriptsize$(t_Ga,b)$}] (rig) at (1,.5) {};
\draw[chainA,dashed] (bot)--(lef); \draw[chainB,dashed] (top)--(rig);
\draw[->,thick] (.27,.27)--node[above left,pos=.55,font=\scriptsize]{$(a,b)$}(.73,.73);
\end{tikzpicture}
\caption{A designated square of $G\otimes_\bullet H$. Its edges, marked at their midpoints, are vertex--arrow pairs. The two edges at the source corner are identified (red), and so are the two edges at the target corner (blue). The square becomes the arrow $(a,b)$ of $G\otimes_\ee H$, from the red class to the blue class.}\label{fig:onesquare}
\end{figure}

Each pair $(a,b)\in G_1\times H_1$ designates a square of $G\otimes_\bullet H$, with edges $(s_Ga,b)$, $(a,s_Hb)$, $(t_Ga,b)$ and $(a,t_Hb)$. These are designated product squares, indexed by arrow pairs; their boundary edges or vertices need not be distinct. The incidence product collapses each designated square to a single arrow (Figure~\ref{fig:onesquare}).

\begin{proposition}\label{prop:read-off}
The arrows of $G\otimes_\ee H$ are the designated squares of $G\otimes_\bullet H$. Its vertices are the edges of the box product modulo the identification of the two edges at the source corner and the two edges at the target corner of each designated square. The arrow corresponding to the square runs from the source class to the target class.
\end{proposition}
\begin{proof}
The edge set of the box product is $(G_1\times H_0)\sqcup(G_0\times H_1)$; the two corner identifications are the defining incidence relations of Example~\ref{ex:four}(c).
\end{proof}

So the two closed products are built on the same squares. The box product contains the boundaries of the designated squares. The incidence product takes the squares themselves as arrows, and identifies their boundary edges according to the endpoint relations. Part~II compares what the two products do to sizes: how vertices and arrows of a product are counted from those of the factors.

\part{Heights and counting}
\thispagestyle{partopening}
\markboth{Part II. Heights and counting}{Part II. Heights and counting}

Part~I ended with the two closed products built on the same squares. Part~II compares them by size. Counting vertices and arrows alone loses too much, so we count them by height, where a height is a map of quivers to a cycle or a line. The cycle $C_d$ is a monoid for both products, so heights on the factors give heights on each product. The resulting counts make the two products mirror images. In the box product, vertex counts multiply and arrow counts obey an exact Leibniz rule. In the incidence product, arrow counts multiply and vertex counts obey a Leibniz rule only up to a correction: the cycles of endpoint relations.

Section~\ref{sec:examples} computes incidence products of paths and cycles, where the gluing can be seen directly. Section~\ref{sec:monoids} introduces heights through the monoid structures on cycles and compares the counts. Section~\ref{sec:defect} measures the correction for the incidence product, and Section~\ref{sec:derivations} finds, for both products, the invariants that obey the rule exactly. Section~\ref{sec:linearization} replaces counts by graded vector spaces: the box product then carries an operator, and the incidence product carries only a grading. This is why Part~III works with the box product.

\section{The geometry of endpoint identifications}\label{sec:examples}

The vertices of a box product are pairs of vertices, so the box product is drawn at once. The vertices of an incidence product are classes of edges of the box product, under the two corner identifications of each designated square (Proposition~\ref{prop:read-off}). To draw it, we must find the classes, and the natural way is to record each identification as an edge of a quiver.

\begin{definition}
The \emph{relation graph} $\Rel(G,H)$ is the undirected multigraph with vertex set $(G_0\times H_1)\sqcup(G_1\times H_0)$, with one \emph{source edge} $[a,b]_s$ joining $(s_Ga,b)$ to $(a,s_Hb)$ and one \emph{target edge} $[a,b]_t$ joining $(t_Ga,b)$ to $(a,t_Hb)$ for each $(a,b)\in G_1\times H_1$. The vertices of $G\otimes_\ee H$ are the connected components of $\Rel(G,H)$.
\end{definition}
Edges corresponding to different relations remain distinct even when they have the same endpoints.

\begin{lemma}\label{lem:connected}
If $G$ and $H$ are connected and each has an arrow, then $G\otimes_\ee H$ is connected.
\end{lemma}

\begin{proof}
Each image of $G^b$ and of $H^a$ is connected, any $G^b$ and $H^a$ share the arrow $(a,b)$, and every vertex lies in some $G^b$ or $H^a$.
\end{proof}

\subsection{Identification chains}

A vertex $(v,b)$ of the relation graph takes part in one source rule for each arrow $a$ leaving $v$, and in one target rule for each arrow $a$ entering $v$; similarly for $(a,w)$. If all in- and out-degrees in $G$ and $H$ are at most $1$, each vertex of the relation graph has degree at most two. For finite quivers satisfying this degree condition, the components are paths (including isolated vertices) or cycles, which we call open and closed identification chains, respectively.

Write $a_i:i\to i+1$ and $b_j:j\to j+1$ for the arrows of the factors, reading indices cyclically on a cycle. For paths and cycles the chains are explicit. A source rule followed by a target rule gives
\[
(i,b_j)\ \sim\ (a_i,j)\ \sim\ (i+1,b_{j-1})\ \sim\ (a_{i+1},j-1)\ \sim\ \cdots
\]
Each successive source--target pair of identifications moves the index pair by $(1,-1)$. Thus the sum $i+j$ is constant along each chain, interpreted modulo $n$ for a path and $C_n$, and modulo $\gcd(m,n)$ for $C_m$ and $C_n$. The chain continues as long as the indices stay in range. It ends when it reaches the boundary of the index set, and it closes up when both indices are periodic.

\subsection{Products of paths and cycles}

For positive integers $m,n$, write $d=\gcd(m,n)$, so $d\lcm(m,n)=mn$.

\begin{theorem}\label{thm:paths-cycles}
\begin{enumerate}[label=(\alph*)]
\item $P_m\otimes_\ee P_n$ has one vertex for each sum $r=0,1,\dots,m+n-1$, in a row. The arrows from $r$ to $r+1$ are the $(a_i,b_j)$ with $i+j=r$; there are $\min\{r+1,\,m,\,n,\,m+n-1-r\}$ of them.
\item $P_m\otimes_\ee C_n$ is $C_n$ with every arrow repeated $m$ times.
\item $C_m\otimes_\ee C_n$ is $C_d$ with every arrow repeated $\lcm(m,n)$ times.
\end{enumerate}
\end{theorem}

\begin{proof}
In every case the arrow $(a_i,b_j)$ runs from the class of $(i,b_j)$ to the class of $(i+1,b_j)$. The sums of the indices are $i+j$ and $i+j+1$, respectively, interpreted in $\Z$, $\Z/n$, or $\Z/d$ in cases (a), (b), and (c). It remains to identify the relation-graph components.

(a) List the pairs with sum $r$ by their first index: $(i,b_{r-i})$ and $(a_i,r-i)$, alternately. The first kind occurs for $\max(0,r-n+1)\le i\le\min(m,r)$, the second for $\max(0,r-n)\le i\le\min(m-1,r)$. At each end, the second range overhangs the first by at most one place, so the list has no gaps. Consecutive entries are linked by a source or target rule, because the arrows that rule needs are exactly the ones whose presence the two entries already guarantee. So each sum is one chain.

(b) The same listing works with $j$ read mod $n$. The first index runs over all of $0,\dots,m$ (or $0,\dots,m-1$), so there are no gaps. Because $i$ is bounded, the chain cannot close up. There are $n$ sums mod $n$, and $m$ arrows $(a_i,b_{r-i})$ leave each.

(c) Now both indices are periodic. The step $(1,-1)$ in $\Z/m\times\Z/n$ has order $\lcm(m,n)$, so each chain closes after visiting $\lcm(m,n)$ index pairs of each kind. The $mn$ index pairs fall into $mn/\lcm(m,n)=d$ chains. The sum $i+j$ is well defined mod $d$, constant on chains, and takes all $d$ values, so the chains are the $d$ sums mod $d$. There are $mn/d=\lcm(m,n)$ arrows from each sum.
\end{proof}

The cycle computation is summarized by the exact sequence
\[
0\longrightarrow\Z/\lcm(m,n)\xrightarrow{r\mapsto(r,-r)}\Z/m\times\Z/n\xrightarrow{(i,j)\mapsto i+j}\Z/d\longrightarrow0.
\]
\begin{center}
\begin{tabular}{@{}lll@{}}
\toprule Factors & Box product with squares & Incidence product\\
\midrule
$P_m,P_n$ & Grid & $m+n$ vertices in a row\\
$P_m,C_n$ & Cylinder & $C_n$, $m$ arrows per step\\
$C_m,C_n$ & Toroidal grid & $C_d$, $\lcm(m,n)$ arrows per step\\
\bottomrule
\end{tabular}
\end{center}

\begin{figure}[htbp]\centering
\begin{tikzpicture}[graph,x=1.1cm,y=1.1cm,vertex/.style={circle,fill,inner sep=1.3pt}]
\begin{scope}
\foreach \i in {0,1,2,3}{\foreach \j in {0,1}{\node[vertex] (t\i\j) at (\i,\j) {};}}
\foreach \j in {0,1}{\foreach \i/\ii in {0/1,1/2,2/3}{\draw[->,shorten <=3pt,shorten >=3pt] (t\i\j)--(t\ii\j);}
  \draw[->,shorten <=3pt] (t3\j)--(3.5,\j) node[right,font=\scriptsize]{to $(0,\j)$};}
\foreach \i in {0,1,2,3}{\draw[->,chainB,shorten <=3pt,shorten >=3pt] (t\i0)--(t\i1);
  \draw[->,chainB,shorten <=3pt] (t\i1)--(\i,1.5);}
\node at (1.5,-.6) {$C_4\otimes_\bullet C_2$: $8$ vertices};
\end{scope}
\begin{scope}[xshift=6.6cm]
\node[vertex,label=left:{$0$}] (z) at (0,.5) {}; \node[vertex,label=right:{$1$}] (o) at (2.6,.5) {};
\foreach \b in {10,24,38,52}{\draw[midarrow] (z) to[bend left=\b] (o); \draw[midarrow] (o) to[bend left=\b] (z);}
\node at (1.3,-.6) {$C_4\otimes_\ee C_2$: $C_2$, $4$ arrows per step};
\end{scope}
\end{tikzpicture}
\caption{The two products of $C_4$ and $C_2$. The box product is a toroidal grid; the stubs indicate arrows that wrap around. The incidence product has one vertex for each value of $i+j$ mod $\gcd(4,2)=2$, and $\lcm(4,2)=4$ arrows from each. The box product has $8$ designated squares, and the incidence product has $8$ arrows, one for each square.}\label{fig:C4C2}
\end{figure}
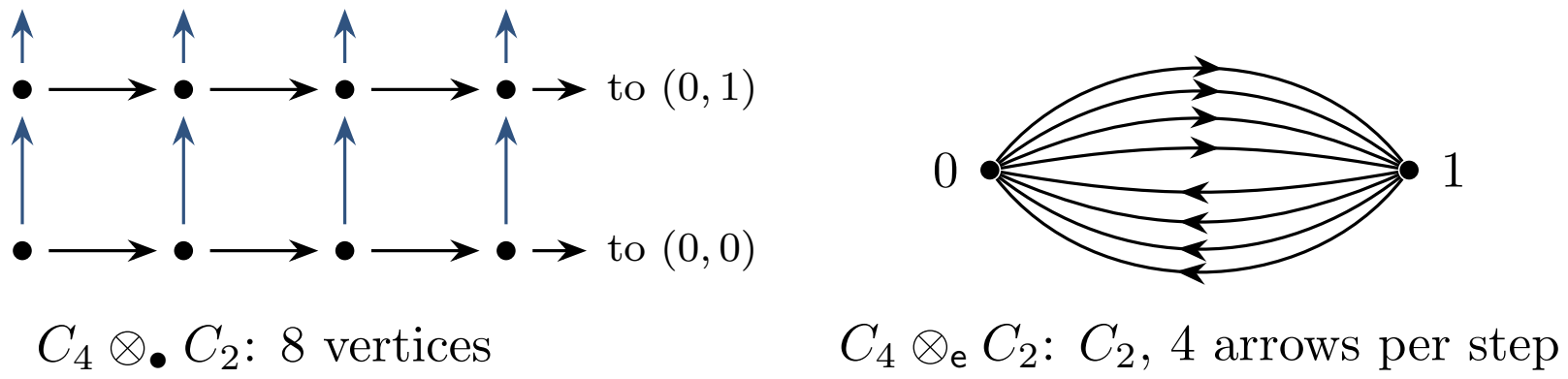
\section{Monoids and heights}\label{sec:monoids}

To count by height we need heights on products. If $G$ and $H$ have heights, that is, maps $h_G,h_H$ to a cycle $C_d$, a height on a product of $G$ and $H$ is the composite
\[
G\otimes_UH\xrightarrow{\ h_G\otimes_Uh_H\ }C_d\otimes_UC_d\xrightarrow{\ \mu\ }C_d
\]
with a multiplication $\mu$ of $C_d$. So we need $C_d$ to be a monoid for each product. For the box product the multiplication is addition, $(i,j)\mapsto i+j$ on vertices, which sends horizontal and vertical arrows to the arrow above $i+j$. For the incidence product the monoids have a short description, and $C_d$ is one of them.

A monoid object for $\otimes_\ee$ consists of a quiver $G$, a unit arrow $\ee\to G$, and an associative, unital multiplication $G\otimes_\ee G\to G$. In particular, the directed cycles carry monoid structures induced by addition of arrow indices. These structures reappear in Section~\ref{sec:heights}: a height is a map of quivers to a cycle, and heights on a product are obtained by multiplying in the cycle. The following description gives the general case.

\begin{proposition}\label{prop:monoids}
A monoid for $\otimes_\ee$ is the same as:
\begin{enumerate}[label=(\roman*)]
\item a monoid structure on the arrow set $G_1$, with identity the unit arrow $1$;
\item commuting left and right actions $a\cdot v$ and $v\cdot a$ of $G_1$ on the vertex set $G_0$;
\item two vertices $v_0,v_1$ that are central, i.e.\ $a\cdot v_i=v_i\cdot a$ for all $a\in G_1$.
\end{enumerate}
The quiver is then $s(a)=a\cdot v_0$ and $t(a)=a\cdot v_1$. The multiplication sends the arrow $(a,b)$ to $ab$, and the vertex classes of $(v,b)$ and $(a,w)$ to $v\cdot b$ and $a\cdot w$. The monoid object is commutative precisely when the arrow monoid is commutative and its left and right actions agree. In that case $v_0,v_1$ can be any two vertices.
\end{proposition}

\begin{proof}
On arrows, $(G\otimes_\ee G)_1=G_1\times G_1$, so the arrows form a monoid. On vertices, the multiplication is a pair of maps $v\cdot b$ and $a\cdot w$. These must respect the gluing rules, i.e.\ $s(a)\cdot b=a\cdot s(b)$ and $t(a)\cdot b=a\cdot t(b)$. The unit laws give $v\cdot1=v=1\cdot v$, and they force $s(a)=a\cdot v_0=v_0\cdot a$ and $t(a)=a\cdot v_1=v_1\cdot a$, where $v_0=s(1)$ and $v_1=t(1)$. Associativity, read on the three kinds of vertex of $G\otimes_\ee G\otimes_\ee G$, gives the action laws and the fact that the two actions commute. Conversely, $s(a)\cdot b=a\cdot(v_0\cdot b)=a\cdot s(b)=s(ab)$, and the target identity is analogous. Thus the multiplication is a well-defined map of quivers. The identity of $G_1$ gives the unit arrow, and the action laws and their compatibility give the unit and associativity identities on vertices.
\end{proof}

Examples: the bouquet $\oo_m$ with any monoid structure on its loops ($G_0$ a singleton); the Kronecker quiver $\Kr$ (two vertices, parallel arrows) with any monoid structure on its arrows ($G_0=\{v_0,v_1\}$ with trivial actions); and the Cayley graph of a monoid with a central element $\mathsf g$, with arrows $a\colon a\to a\mathsf g$ ($G_0=G_1$, $v_0=1$, $v_1=\mathsf g$). In particular $C_n$ is the Cayley graph of $\Z/n$, the bi-infinite line $C_0$ is that of $\Z$, and the ray $P_\infty$ is that of $\mathbb N$. The product $C_m\otimes_\ee C_n$ is a commutative monoid, with arrows $\Z/m\times\Z/n$ acting on the vertices $\Z/d$ through $(i,j)\mapsto i+j$.

\begin{proposition}\label{prop:no-long-paths}
In a finite monoid for $\otimes_\ee$, either no two arrows are composable, or there is a directed cycle. In particular $P_m$ is not a monoid for $m\ge2$.
\end{proposition}

\begin{proof}
Suppose $t(a)=s(a')$, i.e.\ $a\cdot v_1=a'\cdot v_0$. Using centrality and the action laws, for $i\ge1$ and $j\ge0$,
\[
t(a^ia'^j)=(a^i\cdot v_1)\cdot a'^j=\bigl((a^{i-1}a')\cdot v_0\bigr)\cdot a'^j=s(a^{i-1}a'^{j+1}).
\]
So $a^i,\ a^{i-1}a',\ \dots,\ a'^i$ is a directed walk with $i+1$ arrows, for every $i$. In a finite quiver, a long enough walk repeats a vertex.
\end{proof}

For paths, sending a vertex to the sum of its indices and each arrow to the corresponding step gives a map of quivers $P_m\otimes_\ee P_n\to P_{m+n-1}$. These maps are compatible with reassociation of triple products, and the maps involving $P_1=\ee$ are the unit isomorphisms.

\subsection{Heights and counting polynomials}\label{sec:heights}

\begin{definition}
Let $d\ge0$. A \emph{height mod $d$} on $G$ is a function $h\colon G_0\to\Z/d$ with $h(t_Ga)=h(s_Ga)+1$ for every arrow $a$. Here $\Z/0=\Z$, and $d=1$ means no information: every quiver has heights mod $1$.
\end{definition}

Paths have heights in $\Z$, and $C_n$ has heights mod $n$, given by their vertex indices. Along an undirected walk, count a traversal in the direction of an arrow as $+1$ and a reverse traversal as $-1$. A connected quiver admits a height mod $d$ precisely when the signed sum along every closed walk is zero in $\Z/d$: one can then choose a base vertex of height zero and define heights by walks from it. Taking $d$ to be the greatest common divisor of these signed sums gives a height from which all other admissible height moduli are obtained by reduction (up to an additive constant). If all the sums vanish, take $d=0$. If $G$ has heights mod $d$ and $H$ has heights mod $d'$, then
\[
h(v,b)=h_G(v)+h_H(s_Hb),\qquad h(a,w)=h_G(s_Ga)+h_H(w)
\]
is a height on $G\otimes_\ee H$ mod $\gcd(d,d')$. The two sides of each rule get the same value, and the arrow $(a,b)$ goes from $h_G(s_Ga)+h_H(s_Hb)$ up by one. On the box product, $h(v,w)=h_G(v)+h_H(w)$. For a common modulus, both formulas are composites with a multiplication on $C_d$. For $\otimes_\ee$, it is the monoid structure of $C_d$ as the Cayley graph of $\Z/d$ (Proposition~\ref{prop:monoids}), which sends the classes of $(v,b)$ and $(a,w)$ to $v+b$ and $a+w$ when an arrow of $C_d$ is identified with its source. For $\otimes_\bullet$, it is addition $C_d\otimes_\bullet C_d\to C_d$ (Figure~\ref{fig:addition}). In particular the product $C_m\otimes_\ee C_n$ has heights in $\Z/\gcd(m,n)$, which is the cycle length in Theorem~\ref{thm:paths-cycles}(c). For paths and cycles this is the sum $i+j$ of Section~\ref{sec:examples}. When the two height moduli differ, the counting identities are read after reducing both height gradings to $\Z/\gcd(d,d')$.

\begin{definition}
The \emph{vertex polynomial} and \emph{arrow polynomial} of a quiver with heights mod $d$ are
\[
\nu_G=\sum_{v\in G_0}x^{h(v)},\qquad \varepsilon_G=\sum_{a\in G_1}x^{h(s_Ga)},
\]
in $\Z[x]/(x^d-1)$ for $d>0$ and $\Z[x,x^{-1}]$ for $d=0$. Arrows are counted at the height of their source.
\end{definition}

For the heights given by the vertex indices, $\nu_{P_n}=[n+1]_x$, $\varepsilon_{P_n}=[n]_x$, and $\nu_{C_n}=\varepsilon_{C_n}=[n]_x$ with $x^n=1$.

\begin{proposition}\label{prop:mult}
For finite quivers with heights in a common $\Z/d$,
\[
\begin{aligned}
\nu_{G\otimes_\bullet H}&=\nu_G\nu_H,\\
\varepsilon_{G\otimes_\bullet H}&=\varepsilon_G\nu_H+\nu_G\varepsilon_H,\\
\varepsilon_{G\otimes_\ee H}&=\varepsilon_G\varepsilon_H.
\end{aligned}
\]
\end{proposition}

\begin{proof}
The arrow $(a,b)$ of $G\otimes_\ee H$ has source height $h(s_Ga)+h(s_Hb)$. In $G\otimes_\bullet H$ the vertex $(v,w)$ has height $h(v)+h(w)$, and the arrows $(a,w)$ and $(v,b)$ have source heights $h(s_Ga)+h(w)$ and $h(v)+h(s_Hb)$.
\end{proof}

The two products are mirror images. In the box product a vertex is a pair of vertices, so vertex counts multiply, and an arrow is an arrow of one factor at a vertex of the other, so the arrow count obeys the Leibniz rule $\varepsilon_{G\otimes_\bullet H}=\varepsilon_G\nu_H+\nu_G\varepsilon_H$ exactly. In the incidence product an arrow is a pair of arrows, so arrow counts multiply. Its vertices are glued, and the next section asks how far the vertex count is from a Leibniz rule.

With $x^n=1$ we have $x^k[n]_x=[n]_x$ for every $k$, so $f(x)[n]_x=f(1)[n]_x$. For paths and cycles, Theorem~\ref{thm:paths-cycles} becomes a polynomial identity: the arrow counts are $[m]_x[n]_x$, then $[m]_x[n]_x=m[n]_x$ with $x^n=1$, and $[m]_x[n]_x=\tfrac md[d]_x\,\tfrac nd[d]_x=\lcm(m,n)[d]_x$ with $x^d=1$, since $[d]_x^2=d[d]_x$. More generally, if $G$ has heights in $\Z$ or mod a multiple of $n$, then $\varepsilon_{G\otimes_\ee C_n}=|G_1|\,[n]_x$: the product has $|G_1|$ arrows of each source height mod $n$.

\section{The Leibniz defect}\label{sec:defect}

The vertex polynomial of the disjoint union of the arrows of $G$ is $(1+x)\varepsilon_G$: each arrow contributes its source at height $h(s_Ga)$ and its target one step higher. Gluing the endpoints that meet at a vertex $v$ turns $\indeg(v)+\outdeg(v)$ endpoints into one vertex, and isolated vertices are added separately. The \emph{endpoint defect}
\[
\defect_G=\nu_G-(1+x)\,\varepsilon_G=\sum_{v\in G_0}\bigl(1-\indeg(v)-\outdeg(v)\bigr)\,x^{h(v)}
\]
records the gluing. An isolated vertex contributes $+1$, an endpoint of a single arrow contributes $0$, and each further arrow-end at a vertex contributes $-1$. For instance $\defect_{P_n}=1-[n]_x$, $\defect_{C_n}=-x[n]_x$, and $\defect_\ee=0$.

The normalization is forced by the unit: $\ee\otimes_\ee\ee=\ee$ and $\varepsilon_\ee=1$. So if $\nu$ minus a polynomial multiple of $\varepsilon$ obeys a Leibniz rule, it must vanish on $\ee$, since the rule gives its value on $\ee$ as twice itself. With $\varepsilon_\ee=1$ and $\nu_\ee=1+x$, this forces the multiple to be $1+x$.

\subsection{The relation graph and the Leibniz rule}

The relation graph splits by height. Assign the vertices $(v,b)$ and $(a,w)$ the heights defined in Section~\ref{sec:heights}. Each relation joins vertices of equal height. Write $\Rel_r(G,H)$ for the induced multigraph at height $r$, and put
\[
\beta(G,H)=\sum_r\bigl(\text{number of independent cycles of }\Rel_r\bigr)\,x^r .
\]

\begin{theorem}\label{thm:leibniz}
For finite quivers with heights in a common $\Z/d$,
\[
\defect_{G\otimes_\ee H}=\defect_G\,\varepsilon_H+\varepsilon_G\,\defect_H+\beta(G,H).
\]
\end{theorem}

\begin{proof}
For any graph, the number of components is the number of vertices minus the number of edges plus the number of independent cycles. Apply this to each $\Rel_r$. Its components are the vertices of $G\otimes_\ee H$ at height $r$. Its vertices are counted by $\nu_G\varepsilon_H+\varepsilon_G\nu_H$, and its edges by $(1+x)\varepsilon_G\varepsilon_H$, one source edge at the source height and one target edge above it. So
\[
\nu_{G\otimes_\ee H}=\nu_G\,\varepsilon_H+\varepsilon_G\,\nu_H-(1+x)\,\varepsilon_G\varepsilon_H+\beta(G,H).
\]
Subtract $(1+x)\varepsilon_{G\otimes_\ee H}=(1+x)\varepsilon_G\varepsilon_H$ from both sides.
\end{proof}

\begin{figure}[ht]
\centering
\begin{tikzpicture}[x=1.6cm,y=1.7cm,m/.style={inner sep=3pt,font=\footnotesize}]
\node[m] (A) at (0,1) {$(0,b_0)$}; \node[m] (B) at (2,1) {$(a_0,0)$};
\node[m] (C) at (2,0) {$(1,b_1)$}; \node[m] (D) at (0,0) {$(a_1,1)$};
\draw (A)--node[above,font=\scriptsize]{$[a_0,b_0]_s$}(B);
\draw[dashed] (B)--node[right,font=\scriptsize]{$[a_0,b_1]_t$}(C);
\draw (C)--node[below,font=\scriptsize]{$[a_1,b_1]_s$}(D);
\draw[dashed] (D)--node[left,font=\scriptsize]{$[a_1,b_0]_t$}(A);
\end{tikzpicture}
\caption{The part $\Rel_0(C_2,C_2)$ of the relation graph at height $0$: four pairs joined by two source edges (solid) and two target edges (dashed). Its connected component represents one vertex of $C_2\otimes_\ee C_2$, and its cycle contributes $1$ to $\beta$ at height $0$. The other component contributes $x$.}\label{fig:rel}
\end{figure}
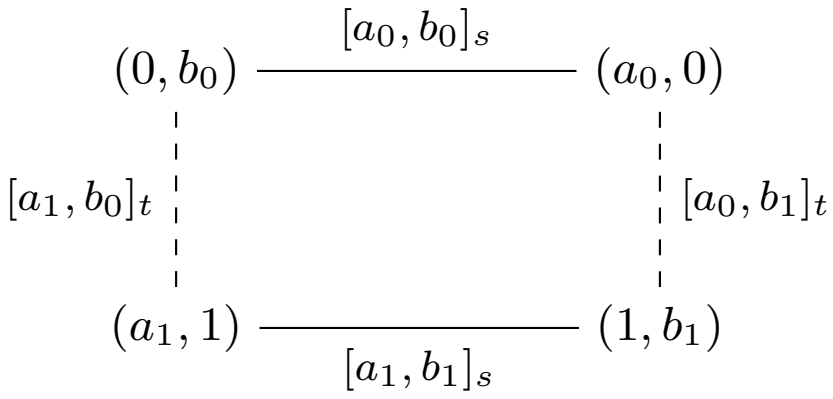

By the identification-chain calculation in Theorem~\ref{thm:paths-cycles}, every component of $\Rel(P_m,P_n)$ and $\Rel(P_m,C_n)$ is a path. Hence $\beta=0$ for these products. For example,
\[
\defect_{P_m\otimes_\ee P_n}=(1-[m]_x)[n]_x+[m]_x(1-[n]_x)=[m]_x+[n]_x-2[m]_x[n]_x .
\]
For $C_m\otimes_\ee C_n$, let $d=\gcd(m,n)$. With the standard heights, $\Rel(C_m,C_n)$ has one cycle at each height mod $d$ by Theorem~\ref{thm:paths-cycles}(c), so $\beta(C_m,C_n)=[d]_x$ in $\Z[x]/(x^d-1)$ (Figure~\ref{fig:rel}).

More generally, let $G$ be connected, with arrows and heights in $\Z$ or mod a multiple of $n$. Each $\Rel_r(G,C_n)$ is a copy of $G$ with every arrow subdivided, so $\beta(G,C_n)=(|G_1|-|G_0|+1)\,[n]_x$, the number of independent cycles of $G$ at every height. Using $\defect_{C_n}=-[n]_x$ and $f(x)[n]_x=f(1)[n]_x$, Theorem~\ref{thm:leibniz} gives $\defect_{G\otimes_\ee C_n}=(1-2|G_1|)[n]_x$ and $\nu_{G\otimes_\ee C_n}=[n]_x$: one vertex at each height, and $|G_1|$ arrows from each.

\begin{figure}[htbp]\centering
\begin{tikzpicture}[graph]
\node (top) at (0,1.1) {$(u,b_0)$}; \node (bottom) at (0,-1.1) {$(u,b_1)$};
\node (left) at (-1.9,0) {$(a_0,v)$}; \node (right) at (1.9,0) {$(a_1,v)$};
\draw (top)--(left)--(bottom)--(right)--(top);
\end{tikzpicture}
\caption{The source relations form an undirected cycle, even though both factors and their incidence product are trees. With the centers at height zero, this cycle contributes $\beta=1$. Reversing all arrows and putting the leaves at height zero gives $\beta=x$.}\label{fig:stars}
\end{figure}
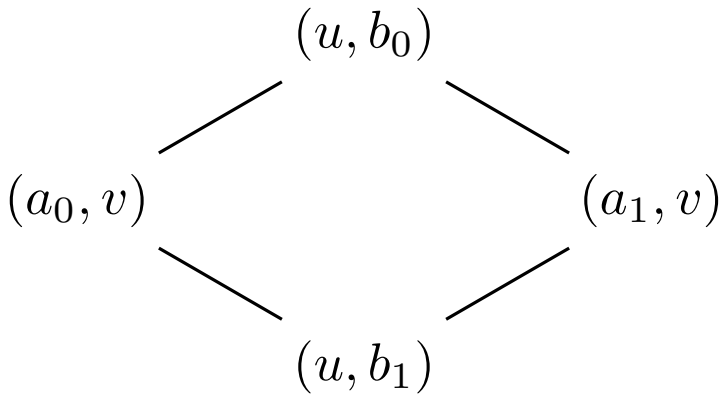

\begin{example}\label{ex:stars}
Let $G,H$ be outward two-stars, with centers $u,v$ and outgoing arrows $a_0,a_1$ and $b_0,b_1$. Three source relations suffice to join the four central representatives. The fourth closes the square in Figure~\ref{fig:stars}. The four target relations have disjoint endpoints, so the product is an outward four-star. With both centers at height zero, $\beta(G,H)=1$. Reversing the arrows and putting the leaves at height zero gives $\beta(G,H)=x$.
\end{example}

Here $G$, $H$ and $G\otimes_\ee H$ are all trees, and still $\beta(G,H)\ne0$. The cycle lives in the relation graph, among the endpoint relations, and not in any of the three quivers. This is why $\beta$ measures the gluing rather than the cycles of the factors.

\begin{remark}[dual numbers]
In the ring of dual numbers, put $\Psi(G)=\varepsilon_G+\hbar\defect_G$, where $\hbar^2=0$. Then
\[
\Psi(G\otimes_\ee H)=\Psi(G)\Psi(H)+\hbar\beta(G,H).
\]
The correction vanishes precisely when the relation graph is a forest. For the representables with their normalized heights, $\Psi(\ee)=1$ and $\Psi(\bullet)=\hbar$.
\end{remark}

\begin{remark}[$\beta$ is a $2$-cocycle]
For an invariant $\theta$ of quivers with heights, put
\[
(\operatorname{cob}\theta)(G,H)=\varepsilon_G\,\theta(H)-\theta(G\otimes_\ee H)+\theta(G)\,\varepsilon_H .
\]
For additive invariants, this is the Hochschild coboundary on the Grothendieck ring of finite quivers with heights in a fixed $\Z/d$ (the group completion of the semiring of isomorphism classes under disjoint union and incidence product), with coefficients in the height polynomial ring and both module actions induced by $\varepsilon$. The Leibniz rule is equivalent to $\operatorname{cob}\theta=0$. Theorem~\ref{thm:leibniz} says $\beta=\operatorname{cob}(-\defect)$. Since $\otimes_\ee$ is associative and $\varepsilon$ is multiplicative, a coboundary satisfies the cocycle identity
\[
\varepsilon_G\,\beta(G',G'')-\beta(G\otimes_\ee G',G'')+\beta(G,G'\otimes_\ee G'')-\beta(G,G')\,\varepsilon_{G''}=0 .
\]
So $\beta$ is a $2$-cocycle with a canonical primitive $-\defect$. Its other primitives differ from $-\defect$ by invariants that obey Leibniz exactly.
\end{remark}

\section{Exact derivations}\label{sec:derivations}

By the cocycle remark above, the primitives of $\beta$ differ from $-\defect$ by invariants that obey the Leibniz rule exactly. So the ambiguity in writing the gluing correction as a coboundary is exactly the space of exact derivations. This section determines those invariants, first for the incidence product and then, in Section~\ref{sec:box-derivations}, for the box product, where the arrow count is the basic example.

Fix $d\ge0$. An \emph{exact derivation} assigns to each finite quiver with heights mod $d$ an element $\theta(G)$ of $\Z[x]/(x^d-1)$ (Laurent polynomials when $d=0$), depending only on the isomorphism class, additive over disjoint unions, and satisfying
\[
\theta(G\otimes_\ee H)=\theta(G)\,\varepsilon_H+\varepsilon_G\,\theta(H).
\]
The \emph{ungraded} case is $d=1$, where $x=1$ and $\varepsilon_G=|G_1|$. The isolated-vertex count
\[
\Iso_G=\sum_{v\ \text{isolated}}x^{h(v)}
\]
is an exact derivation for every $d$ (see the proof of Theorem~\ref{thm:local}).

\subsection{The ungraded classification}

\begin{lemma}\label{lem:bouquet}
For every quiver $G$, $G\otimes_\ee\oo$ is the disjoint union, over the connected components $\Gamma$ of $G$, of the bouquets $\oo_{|\Gamma_1|}$, where $\oo_m$ is one vertex with $m$ loops ($\oo_0=\bullet$). For $m,n>0$, $\oo_m\otimes_\ee \oo_n=\oo_{mn}$.
\end{lemma}

\begin{proof}
Because $\oo$ has one vertex, the gluing rules identify $s_G(a)$ and $t_G(a)$ for every arrow $a$. So each component of $G$ collapses to a single vertex, and every arrow becomes a loop there. For two bouquets with positive loop counts, the underlying simple relation graph is complete bipartite, hence connected, which leaves one vertex.
\end{proof}

\begin{theorem}\label{thm:ungraded}
The ungraded exact derivations are exactly
\[
\theta(G)=\theta(\bullet)\cdot\#\{\text{isolated vertices of }G\}+\sum_{\substack{\Gamma\text{ component}\\ |\Gamma_1|>0}}\theta(\oo_{|\Gamma_1|}),\qquad \theta(\oo_m)=\sum_{\mathfrak p\mid m}\theta(\oo_{\mathfrak p})\,\frac m{\mathfrak p}\,\ord_{\mathfrak p}(m),
\]
where $\mathfrak p$ runs over primes, $\ord_{\mathfrak p}(m)$ is the exponent of $\mathfrak p$ in $m$, and the values $\theta(\bullet)$ and $\theta(\oo_{\mathfrak p})$ are arbitrary integers.
\end{theorem}

\begin{proof}
Since $\oo\otimes_\ee\oo=\oo$ and $|\oo_1|=1$, exactness gives $\theta(\oo)=2\theta(\oo)$, so $\theta(\oo)=0$. Hence $\theta(G\otimes_\ee\oo)=\theta(G)\cdot1+|G_1|\cdot0=\theta(G)$: by Lemma~\ref{lem:bouquet}, $\theta$ sees each component only through its number of arrows. Then $\oo_m\otimes_\ee \oo_n=\oo_{mn}$ gives $\theta(\oo_{mn})=n\,\theta(\oo_m)+m\,\theta(\oo_n)$, so $\theta(\oo_m)/m$ is additive over products. That is the stated formula, and every term is an integer because $\mathfrak p\mid m$ whenever $\ord_{\mathfrak p}(m)\ge1$. Conversely, such a $\theta$ satisfies the rule: for two components with arrows by the identity for $\theta(\oo_m)$ (their product is connected, Lemma~\ref{lem:connected}), for a component against an isolated vertex because $\bullet\otimes_\ee\Gamma$ is $|\Gamma_1|$ isolated vertices, and for two isolated vertices because $\bullet\otimes_\ee\bullet=\varnothing$.
\end{proof}

With $\theta(\oo_{\mathfrak p})=1$ for every prime, $m\mapsto\theta(\oo_m)$ is the arithmetic derivative: $\mathfrak p'=1$ and $(mn)'=m'n+mn'$. See \cite{HMT} for Leibniz-additive arithmetic functions.

\subsection{Local exact derivations}\label{sec:local-derivations}

A vertex-local invariant is obtained by weighting each vertex according to its in- and out-degree. For $\wt\colon\mathbb N\times\mathbb N\to\Z$ put
\[
\theta_{\wt}(G)=\sum_{v\in G_0}\wt\bigl(\indeg(v),\outdeg(v)\bigr)\,x^{h(v)} .
\]
For instance $\defect=\theta_{\wt}$ with $\wt(i,j)=1-i-j$, and $\Iso=\theta_{\wt}$ with $\wt$ the indicator of $(0,0)$.

\begin{theorem}\label{thm:local}
$\theta_{\wt}$ is an exact derivation on quivers with heights mod $d$ if and only if
\[
\wt(i,j)=\wt(0,0)\,[\,(i,j)=(0,0)\,]+\wt(0,1)\,(j-i),
\]
with $\wt(0,1)=0$ unless $d=1$. In every case $\theta_{\wt}=\wt(0,0)\,\Iso$ as an invariant.
\end{theorem}

\begin{proof}
\emph{Degrees in the product.} A vertex of $G\otimes_\ee H$ is a component of $\Rel(G,H)$. The arrow $(a,b)$ leaves the component containing $[a,b]_s$ and enters the one containing $[a,b]_t$. So the out-degree of a component is its number of source edges and its in-degree its number of target edges, and a component is isolated exactly when it is a single pair with no edges: some $(v,b)$ with $v$ isolated in $G$, or some $(a,w)$ with $w$ isolated in $H$. With the product heights this gives $\Iso_{G\otimes_\ee H}=\Iso_G\,\varepsilon_H+\varepsilon_G\,\Iso_H$.

\emph{Sufficiency.} Since $\sum_v\outdeg(v)x^{h(v)}=\varepsilon_G$ and $\sum_v\indeg(v)x^{h(v)}=x\varepsilon_G$, the weight $j-i$ gives $(1-x)\varepsilon_G$. This vanishes identically when $d=1$, and it is not exact when $d\ne1$, since its value $1-x\neq0$ on $\ee$ would have to be twice itself.

\emph{Necessity: reduction.} Setting $x=1$ is a ring map, so it preserves the Leibniz rule. After it, $\theta_{\wt}=\sum_v\wt(\indeg v,\outdeg v)$ and $\varepsilon=|G_1|$ no longer depend on heights. Every quiver that admits heights in $\Z$ also admits heights mod $d$, by reduction. So it suffices to test on such quivers.

\emph{Necessity: tensoring with a long path.} Let $G$ be connected with $m>0$ arrows and with heights in $\Z$, of minimum $0$ and maximum $h_{\max}\ge1$. Let $N>h_{\max}$, and consider $G\otimes_\ee P_N$ at a height $r$ with $h_{\max}\le r\le N-1$. For every vertex $v$, the index $j=r-h(v)$ lies in $[0,N-1]$. For every arrow $a$, both $r-h(s_Ga)$ and $r-h(t_Ga)$ lie in $[0,N-1]$. So $\Rel_r$ has one vertex for each vertex of $G$ and one for each arrow, and each arrow-vertex is joined to its two endpoints: $\Rel_r$ is $G$ with every arrow subdivided (Figure~\ref{fig:subdivided}).

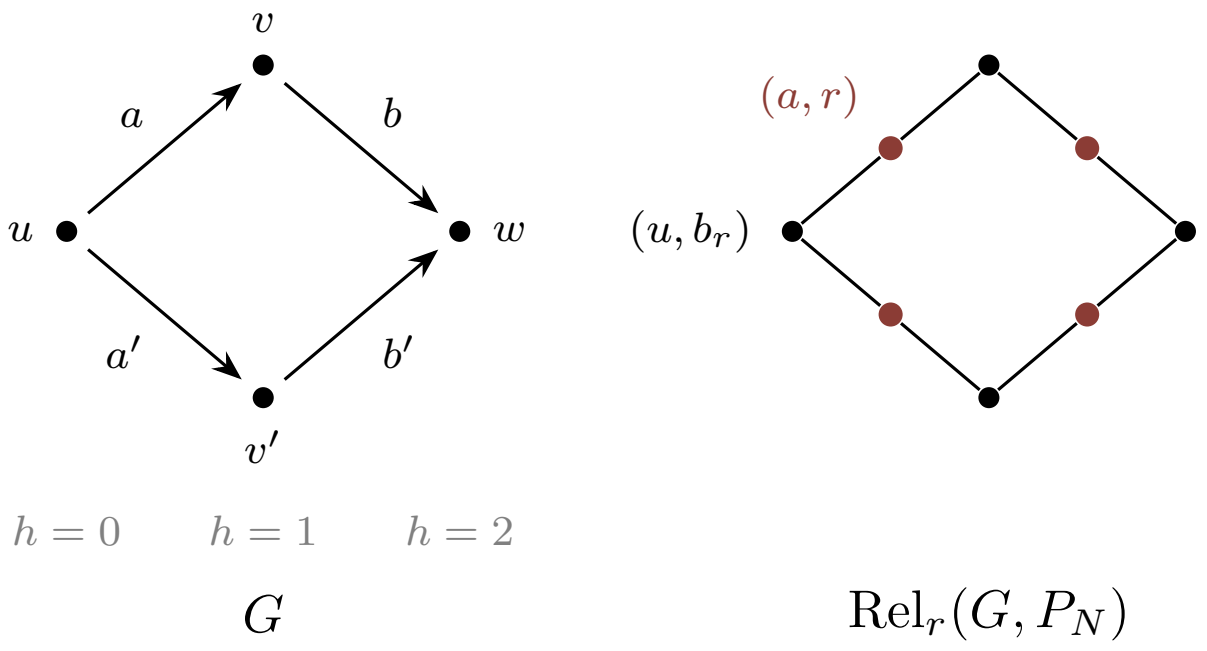
\begin{figure}[htbp]\centering
\begin{tikzpicture}[graph,x=1.3cm,y=1.1cm,vertex/.style={circle,fill,inner sep=1.4pt},mid/.style={circle,fill=chainA,inner sep=1.6pt}]
\begin{scope}
\node[vertex,label=left:{\scriptsize$u$}] (u) at (0,0) {}; \node[vertex,label=above:{\scriptsize$v$}] (v) at (1,1) {}; \node[vertex,label=below:{\scriptsize$v'$}] (v2) at (1,-1) {}; \node[vertex,label=right:{\scriptsize$w$}] (w) at (2,0) {};
\draw[->,shorten <=3pt,shorten >=3pt] (u)--node[above left,font=\scriptsize]{$a$}(v); \draw[->,shorten <=3pt,shorten >=3pt] (v)--node[above right,font=\scriptsize]{$b$}(w);
\draw[->,shorten <=3pt,shorten >=3pt] (u)--node[below left,font=\scriptsize]{$a'$}(v2); \draw[->,shorten <=3pt,shorten >=3pt] (v2)--node[below right,font=\scriptsize]{$b'$}(w);
\node[font=\scriptsize,gray] at (0,-1.8) {$h=0$}; \node[font=\scriptsize,gray] at (1,-1.8) {$h=1$}; \node[font=\scriptsize,gray] at (2,-1.8) {$h=2$};
\node at (1,-2.3) {$G$};
\end{scope}
\begin{scope}[xshift=4.8cm]
\node[vertex] (u) at (0,0) {}; \node[vertex] (v) at (1,1) {}; \node[vertex] (v2) at (1,-1) {}; \node[vertex] (w) at (2,0) {};
\node[mid] (ma) at (.5,.5) {}; \node[mid] (mb) at (1.5,.5) {}; \node[mid] (mc) at (.5,-.5) {}; \node[mid] (md) at (1.5,-.5) {};
\draw (u)--(ma)--(v)--(mb)--(w); \draw (u)--(mc)--(v2)--(md)--(w);
\node[font=\scriptsize,anchor=east] at (-.1,0) {$(u,b_{r})$};
\node[font=\scriptsize,chainA,anchor=south east] at (.45,.55) {$(a,r)$};
\node at (1,-2.3) {$\Rel_r(G,P_N)$};
\end{scope}
\end{tikzpicture}
\caption{The diamond $G$, with heights $0,1,2$, and the relation graph of $G$ and a long path at a height $r$ in the middle range. It is $G$ with each arrow subdivided: a vertex $(u,b_{r-h(u)})$ for each vertex $u$ of $G$, a vertex $(a,r-h(s_Ga))$ (red) for each arrow $a$, and a source edge and a target edge joining each arrow to its endpoints. The undirected cycle of $G$ survives the subdivision. The graph is connected, so $G\otimes_\ee P_N$ has a single vertex at height $r$.}\label{fig:subdivided}
\end{figure} It is connected, so the product has a single vertex at height $r$, of in- and out-degree $m$.

Below $h_{\max}$ nothing depends on $N$. In heights $r\ge N$, the constraints for the two types of vertices $(v,b_j)$ and $(a,j)$ are respectively $j\le N-1$ and $j\le N$. Both are preserved by $(r,N)\mapsto(r+1,N+1)$, as are the source and target identifications and hence the degrees. Passing from $N$ to $N+1$ therefore adds exactly one vertex of degree $(m,m)$, so $\theta(G\otimes_\ee P_{N+1})-\theta(G\otimes_\ee P_N)=\wt(m,m)$. Leibniz gives $\theta(G\otimes_\ee P_N)=N\,\theta(G)+m\,\theta(P_N)$, and $\theta(P_{N+1})-\theta(P_N)=\wt(1,1)$. Hence
\[
\theta(G)=\wt(m,m)-m\,\wt(1,1),
\]
which depends only on $m$.

\emph{Necessity: stars and parallel arrows.} Leibniz on $\ee\otimes_\ee\ee=\ee$ gives $\theta(\ee)=0$, so $\wt(1,0)=-\wt(0,1)$, and a path with $m$ arrows has $\theta=(m-1)\wt(1,1)$. By the previous step, the same value is taken by the outward $m$-star, the inward $m$-star, and two vertices joined by $m$ parallel arrows:
\[
\begin{aligned}
\wt(0,m)-m\,\wt(0,1)&=(m-1)\wt(1,1),\\
\wt(m,0)+m\,\wt(0,1)&=(m-1)\wt(1,1),\\
\wt(0,m)+\wt(m,0)&=(m-1)\wt(1,1).
\end{aligned}
\]
Adding the first two and comparing with the third gives $(m-1)\wt(1,1)=0$, so $\wt(1,1)=0$ (take $m=2$). Hence $\theta$ vanishes on every connected quiver with integer heights and an arrow. For the star with $i$ arrows into its centre and $j$ out, $i+j>0$, the in-leaves have degree $(0,1)$ and the out-leaves $(1,0)$. So $\wt(i,j)+(i-j)\wt(0,1)=0$, i.e.\ $\wt(i,j)=\wt(0,1)(j-i)$, while $\wt(0,0)$ is free.

\emph{Restoring heights.} With $\wt$ of this form, $\theta_{\wt}=\wt(0,0)\Iso+\wt(0,1)(1-x)\varepsilon$, and the sufficiency step shows that the second term is exact only if it vanishes.
\end{proof}

\begin{remark}
The vertex-local primitives of $\beta$ are $-\defect+k\Iso$ for $k\in\Z$. The unique one vanishing on isolated vertices is $\Iso-\defect$. For $d\ge2$, multiplying any ungraded exact derivation by $[d]_x$ gives a graded exact derivation, since $[d]_xf(x)=[d]_xf(1)$.
\end{remark}

\subsection{Exact derivations for the box product}\label{sec:box-derivations}

For the box product the roles of vertices and arrows are exchanged: $\nu$ is multiplicative and $\varepsilon$ obeys the Leibniz rule $\varepsilon_{G\otimes_\bullet H}=\varepsilon_G\nu_H+\nu_G\varepsilon_H$ exactly. So the mirror question asks which vertex-local invariants $\theta_{\wt}$ satisfy
\[
\theta(G\otimes_\bullet H)=\theta(G)\,\nu_H+\nu_G\,\theta(H).
\]
The answer is again rigid, and the arrow count plays the part that the isolated-vertex count played for the incidence product. Write $\operatorname{net}(i,j)=i-j$ for the in-degree minus the out-degree.

\begin{theorem}\label{thm:box-local}
$\theta_{\wt}$ obeys the Leibniz rule for the box product on quivers with heights mod $d$ if and only if, for rational constants $c_1,\dots,c_5$ making $\wt$ integer-valued,
\[
\wt(i,j)=\begin{cases}
c_1i+c_2j+\operatorname{net}(i,j)\,(c_3i+c_4j)+c_5\operatorname{net}(i,j)^3, & d=1,\\
c_1i+c_2j+c_3(i^2-j^2), & d=2,\\
c_1i+c_2j, & d\ge3\text{ or }d=0.
\end{cases}
\]
For $d\ge3$ and $d=0$ this says $\theta_{\wt}=(c_2+c_1x)\,\varepsilon$.
\end{theorem}

\begin{proof}
Let $R_d=\Z[x,x^{-1}]/(x^d-1)$ for $d\ge1$ and $R_0=\Z[x,x^{-1}]$. Record the degrees of a quiver $G$ in its \emph{degree polynomial}
\[
\bar n_G=\sum_{v\in G_0}x^{h(v)}\,\mathsf r^{\indeg(v)}\mathsf s^{\outdeg(v)}\in R_d[\mathsf r,\mathsf s].
\]
At a vertex $(v,w)$ of $G\otimes_\bullet H$ heights and degrees add, so $\bar n_{G\otimes_\bullet H}=\bar n_G\,\bar n_H$, and $\bar n_{G\sqcup H}=\bar n_G+\bar n_H$. Evaluating at $\mathsf r=\mathsf s=1$ gives $\bar n_G(1,1)=\nu_G$. Extend $\wt$ to the $R_d$-linear map $R_d[\mathsf r,\mathsf s]\to R_d$ with $\wt(\mathsf r^i\mathsf s^j)=\wt(i,j)$, so that $\theta_{\wt}(G)=\wt(\bar n_G)$. The Leibniz rule says
\begin{equation}\label{eq:box-leibniz}
\wt(fg)=\wt(f)\,g(1,1)+f(1,1)\,\wt(g)
\end{equation}
for $f=\bar n_G$ and $g=\bar n_H$.

Not every polynomial is a degree polynomial. Put
\[
\widehat{\operatorname{net}}(f)=\Bigl(\frac{\partial f}{\partial\mathsf r}-x\,\frac{\partial f}{\partial\mathsf s}\Bigr)\Big|_{\mathsf r=\mathsf s=1},\qquad\text{so that}\quad \widehat{\operatorname{net}}(\mathsf r^i\mathsf s^j)=i-jx .
\]
Then $\widehat{\operatorname{net}}(\bar n_G)=\sum_vx^{h(v)}\bigl(\indeg(v)-x\outdeg(v)\bigr)=0$, because each arrow is counted at its target and, one step lower, at its source. Conversely, the degree polynomials span the kernel of $\widehat{\operatorname{net}}$ over $R_d$. An arrow with source at height $0$ has degree polynomial $\mathsf s+x\mathsf r$, and a star with $i$ arrows into and $j$ arrows out of a center at height $0$ has $\mathsf r^i\mathsf s^j+i\,x^{-1}\mathsf s+j\,x\mathsf r$. Their difference
\[
\mathsf r^i\mathsf s^j+i\,x^{-1}\mathsf s+j\,x\mathsf r-i\,x^{-1}(\mathsf s+x\mathsf r)=\mathsf r^i\mathsf s^j-(i-jx)\,\mathsf r
\]
runs over a spanning set of the kernel, since $\widehat{\operatorname{net}}(\mathsf r)=1$, and shifting heights multiplies by powers of $x$. So the rule holds if and only if \eqref{eq:box-leibniz} holds for all $f,g$ in the kernel.

Put $\bar{\mathsf r}=\mathsf r-1$, $\bar{\mathsf s}=\mathsf s-1$ and $\mathfrak n=(\bar{\mathsf r},\bar{\mathsf s})$. Since $\widehat{\operatorname{net}}(\bar{\mathsf r})=1$, $\widehat{\operatorname{net}}(\bar{\mathsf s})=-x$ and $\widehat{\operatorname{net}}(\mathfrak n^2)=0$, the kernel is $R_d\oplus\mathfrak n_0$, where $\mathfrak n_0=R_d(x\bar{\mathsf r}+\bar{\mathsf s})\oplus\mathfrak n^2$ consists of the elements of the kernel that vanish at $\mathsf r=\mathsf s=1$. Writing $f=f(1,1)+f_0$ and $g=g(1,1)+g_0$ with $f_0,g_0\in\mathfrak n_0$, \eqref{eq:box-leibniz} for all $f,g$ in the kernel says exactly that $\wt(1)=0$ and $\wt(f_0g_0)=0$, that is, $\wt$ vanishes on $1$ and on
\[
\mathfrak n_0^2=R_d(x\bar{\mathsf r}+\bar{\mathsf s})^2+(x\bar{\mathsf r}+\bar{\mathsf s})\,\mathfrak n^2+\mathfrak n^4 .
\]
Write $\wt_{k,l}=\wt(\bar{\mathsf r}^k\bar{\mathsf s}^l)$, an integer. Expanding $\mathsf r^i\mathsf s^j=(1+\bar{\mathsf r})^i(1+\bar{\mathsf s})^j$, vanishing on $1$ and on $\mathfrak n^4$ says that
\[
\wt(i,j)=\sum_{1\le k+l\le3}\wt_{k,l}\binom ik\binom jl,
\]
a polynomial of degree at most three, and vanishing on the other two terms says that
\[
x^2\wt_{2,0}+2x\,\wt_{1,1}+\wt_{0,2}=0,\qquad x\,\wt_{3,0}+\wt_{2,1}=x\,\wt_{2,1}+\wt_{1,2}=x\,\wt_{1,2}+\wt_{0,3}=0 .
\]
These are equations in $R_d$ with integer unknowns, and $d$ enters only through which of $1,x,x^2$ are independent.

If $d\ge3$ or $d=0$, then $1,x,x^2$ are independent, so $\wt_{k,l}=0$ for $k+l\ge2$ and $\wt(i,j)=c_1i+c_2j$. Counting each arrow at its target and at its source gives $\theta_{\wt}=c_1\sum_v\indeg(v)\,x^{h(v)}+c_2\sum_v\outdeg(v)\,x^{h(v)}=(c_2+c_1x)\,\varepsilon$.

If $d=2$, then $x^2=1$ and $1,x$ are independent. The cubic coefficients vanish, $\wt_{1,1}=0$ and $\wt_{0,2}=-\wt_{2,0}$, so $\wt(i,j)=\wt_{1,0}\,i+\wt_{0,1}\,j+\wt_{2,0}\bigl(\binom i2-\binom j2\bigr)$, which has the form $c_1i+c_2j+c_3(i^2-j^2)$.

If $d=1$, then $x=1$, so $\wt_{2,0}+2\wt_{1,1}+\wt_{0,2}=0$ and $(\wt_{3,0},\wt_{2,1},\wt_{1,2},\wt_{0,3})=6c_5(1,-1,1,-1)$ for some $c_5$. With these relations,
\[
\wt_{2,0}\tbinom i2+\wt_{1,1}\,ij+\wt_{0,2}\tbinom j2=\tfrac12(i-j)(\wt_{2,0}\,i-\wt_{0,2}\,j)-\tfrac12(\wt_{2,0}\,i+\wt_{0,2}\,j)
\]
and
\[
6c_5\Bigl(\tbinom i3-\tbinom i2j+i\tbinom j2-\tbinom j3\Bigr)=c_5(i-j)^3-3c_5(i^2-j^2)+2c_5(i-j).
\]
Collecting terms gives the stated form, with $\operatorname{net}(i,j)=i-j$.

Conversely, in each case the stated $\wt$ has $\wt(0,0)=0$ and degree at most three, and its coefficients $\wt_{k,l}$ satisfy the displayed equations, so $\wt$ vanishes on $1$ and on $\mathfrak n_0^2$, and the rule holds.
\end{proof}

So for heights in $\Z$ or mod $d\ge3$, the only vertex-local exact derivations of the box product are the arrow count multiplied by a polynomial of degree at most one, and those of the incidence product are multiples of the isolated-vertex count (Theorem~\ref{thm:local}). In each case the exact derivation counts what the other product multiplies. The extra solutions for $d\le2$ come from $\operatorname{net}=\indeg-\outdeg$, whose weighted sum $\operatorname{net}_G=(x-1)\varepsilon_G$ vanishes when $x=1$ and is killed by $1+x$ when $x^2=1$.

\section{Linearization along heights}\label{sec:linearization}

The counting polynomials record dimensions. Replacing each count by a graded vector space keeps more: the arrows of a quiver can then act. A \emph{representation} $V$ of a quiver assigns a vector space $V_v$ to each vertex and a linear map $V_a\colon V_{s(a)}\to V_{t(a)}$ to each arrow.
For a map of quivers $f\colon G\to H$ between finite quivers, the \emph{pushforward} $\Sigma_fV$ has $(\Sigma_fV)_w=\bigoplus_{f(v)=w}V_v$, and over an arrow $b$ of $H$ it adds up the maps $V_a$ of the arrows $a$ with $f(a)=b$. It is exact, and $\Sigma_{f'}\Sigma_f\cong\Sigma_{f'f}$. The vertices of $G\otimes_\bullet H$ are pairs, so representations have an external product $(V\boxtimes W)_{(v,w)}=V_v\otimes W_w$, with horizontal arrows acting by $V_a\otimes1$ and vertical arrows by $1\otimes W_b$.

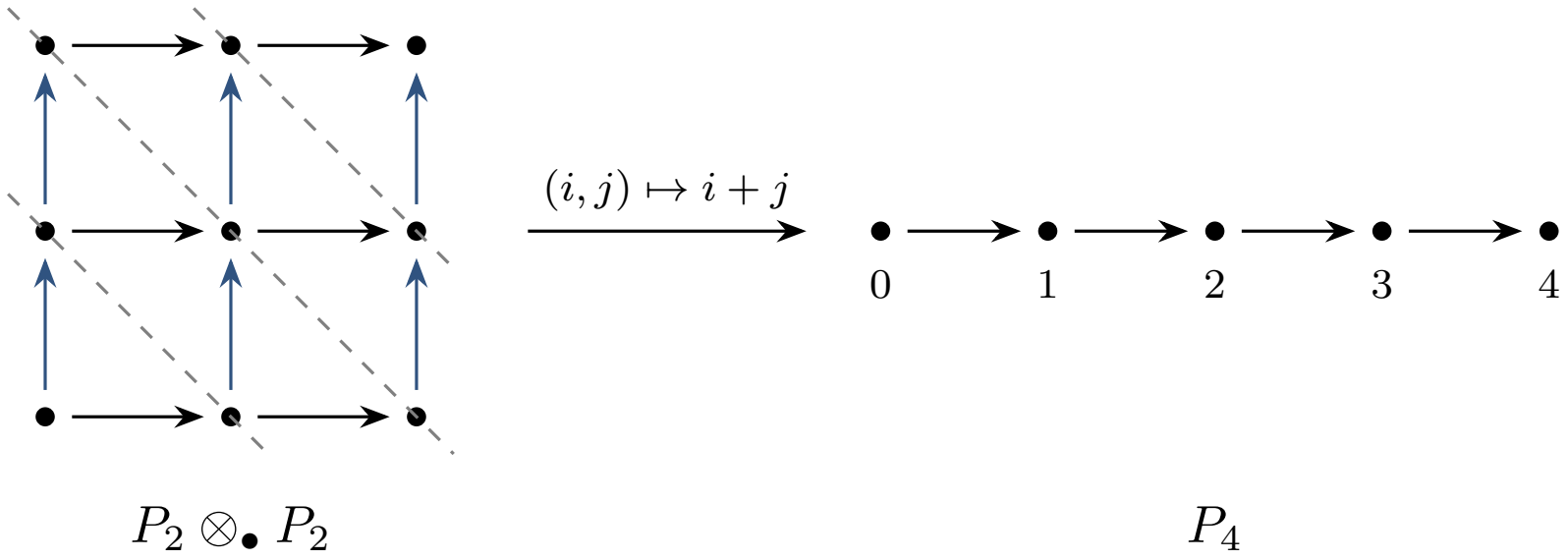
\begin{figure}[htbp]\centering
\begin{tikzpicture}[graph,x=1.25cm,y=1.25cm,vertex/.style={circle,fill,inner sep=1.3pt}]
\foreach \i in {0,1,2}{\foreach \j in {0,1,2}{\node[vertex] (g\i\j) at (\i,\j) {};}}
\foreach \i/\ii in {0/1,1/2}{\foreach \j in {0,1,2}{\draw[->,shorten <=3pt,shorten >=3pt] (g\i\j)--(g\ii\j);}}
\foreach \i in {0,1,2}{\foreach \j/\jj in {0/1,1/2}{\draw[->,chainB,shorten <=3pt,shorten >=3pt] (g\i\j)--(g\i\jj);}}
\foreach \r in {1,2,3}{\pgfmathsetmacro{\lo}{max(0,\r-2)}\pgfmathsetmacro{\hi}{min(2,\r)}
  \draw[gray,dashed] ({\lo-.2},{\hi+.2})--({\hi+.2},{\lo-.2});}
\node at (1,-.6) {$P_2\otimes_\bullet P_2$};
\draw[->] (2.6,1)--node[above,font=\scriptsize]{$(i,j)\mapsto i+j$}(4.1,1);
\foreach \r in {0,...,4}{\node[vertex] (h\r) at ({4.5+.9*\r},1) {};\node[below,font=\scriptsize] at ({4.5+.9*\r},.9) {$\r$};}
\foreach \r/\rr in {0/1,1/2,2/3,3/4}{\draw[->,shorten <=3pt,shorten >=3pt] (h\r)--(h\rr);}
\node at (6.3,-.6) {$P_4$};
\end{tikzpicture}
\caption{Addition of heights on a box product, drawn for two paths. Each dashed antidiagonal goes to one vertex; horizontal and vertical arrows both go to the arrow above it. Pushing $V\boxtimes W$ forward adds the spaces along each antidiagonal, and the operator of the result is the sum of the horizontal and vertical operators.}\label{fig:addition}
\end{figure}

Addition of heights is a map of quivers $C_d\otimes_\bullet C_d\to C_d$, $(i,j)\mapsto i+j$ (Section~\ref{sec:monoids}; Figure~\ref{fig:addition}). The \emph{convolution} of representations $V,W$ of $C_d$ is the pushforward of $V\boxtimes W$ along it:
\[
(V\otimes W)_r=\bigoplus_{i+j=r}V_i\otimes W_j,\qquad \partial_{V\otimes W}=\partial_V\otimes1+1\otimes\partial_W .
\]
The first term comes from the horizontal arrows and the second from the vertical arrows. Since addition is associative and commutative with neutral element $0$, convolution is associative and symmetric, with unit $\Bbbk_0$.

Pushing forward the representation with $\Bbbk$ at every vertex linearizes the counts of Section~\ref{sec:monoids}.

\begin{proposition}\label{prop:linearization}
Let $G,H$ be finite quivers with heights mod $d$, that is, with maps of quivers $h_G\colon G\to C_d$ and $h_H\colon H\to C_d$. Let $\one_G$ be $\Bbbk$ at every vertex, with identity maps.
\begin{enumerate}[label=(\alph*)]
\item $\Sigma_{h_G}\one_G\otimes\Sigma_{h_H}\one_H\cong\Sigma_{h_{G\otimes_\bullet H}}\one_{G\otimes_\bullet H}$. The space $\Sigma_{h_G}\one_G$ has graded dimension $\nu_G$, and its operator is the adjacency operator $e_v\mapsto\sum_{s(a)=v}e_{t(a)}$.
\item The space $\Bbbk G_1$ graded by source height satisfies $\Bbbk(G\otimes_\ee H)_1\cong\Bbbk G_1\otimes\Bbbk H_1$, and has graded dimension $\varepsilon_G$.
\end{enumerate}
\end{proposition}

\begin{proof}
(a) $\one_G\boxtimes\one_H=\one_{G\otimes_\bullet H}$, pushforward commutes with external products, and the height of $(v,w)$ is $h_G(v)+h_H(w)$. (b) $(G\otimes_\ee H)_1=G_1\times H_1$, and source heights add.
\end{proof}

So the box product of quivers becomes convolution of graded spaces with an operator, and the incidence product becomes the tensor product of graded arrow spaces. The vertices of the incidence product arise from endpoint identifications. Linearizing these identifications gives the cellular chain complex of the relation graph, whose first homology has graded dimension $\beta(G,H)$.
\begin{proposition}\label{prop:linear-gluing}
Let $\Bbbk$ be a field and $G,H$ finite quivers with heights in a common $\Z/d$. There is an exact sequence of graded vector spaces
\[
\begin{aligned}
0\longrightarrow H_1(\Rel(G,H);\Bbbk)\longrightarrow{}&
(\Bbbk G_1\otimes\Bbbk H_1)\oplus(\Bbbk G_1\otimes\Bbbk H_1)[1]\\
\xrightarrow{\partial_{\Rel}}{}& (\Bbbk G_0\otimes\Bbbk H_1)\oplus(\Bbbk G_1\otimes\Bbbk H_0)\\
\longrightarrow{}&\Bbbk(G\otimes_\ee H)_0\longrightarrow0.
\end{aligned}
\]
Here $\Bbbk A$ is the free vector space on a set $A$ with its height grading (source height for arrows), $\gdim$ denotes graded dimension, and $[1]$ raises the height by one. The boundary $\partial_{\Rel}$ sends the two copies of $a\otimes b$ to $s_Ga\otimes b-a\otimes s_Hb$ and $t_Ga\otimes b-a\otimes t_Hb$, respectively. In particular, $\gdim H_1(\Rel(G,H);\Bbbk)=\beta(G,H)$.
\end{proposition}
\begin{proof}
The middle map is the cellular boundary of the relation multigraph, oriented from the second class of vertices to the first. Its kernel is the first homology and its cokernel is the free vector space on the connected components, which index the vertices of the incidence product. The boundary preserves height with the indicated shift.
\end{proof}

\begin{figure}[htbp]\centering
\begin{tikzcd}[column sep=2.5em,row sep=2.2em]
&V_{s(a)}\otimes W_{s(b)}\arrow[dl,"V_a\otimes1"']\arrow[dr,"1\otimes W_b"]&\\
V_{t(a)}\otimes W_{s(b)}\arrow[rr,dashed,no head,"?"]&&V_{s(a)}\otimes W_{t(b)}
\end{tikzcd}
\caption{At the target corner of a designated square, the incidence product identifies two vertices whose vertexwise spaces are joined only by the maps $V_a$ and $W_b$ out of the source corner.}\label{fig:noext}
\end{figure}
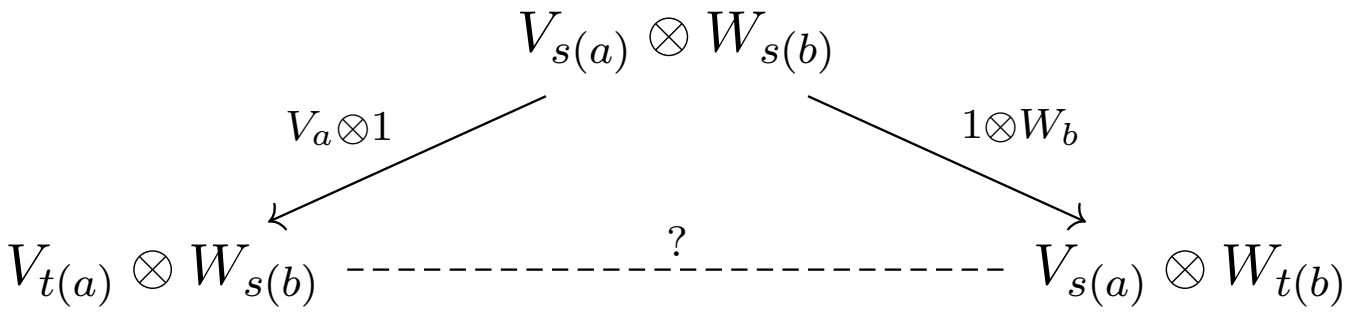

Both products come from a monoid structure on $C_d$. For representations, the construction we use is the vertexwise external product. The external product $V\boxtimes W$ needs a space at each vertex of the product, and a vertex of the box product is a pair of vertices, where $V_v\otimes W_w$ is available. A vertex of the incidence product is a class of mixed pairs $(v,b)$ and $(a,w)$. Placing $V_v\otimes W_{s(b)}$ at $(v,b)$ and $V_{s(a)}\otimes W_w$ at $(a,w)$ respects the source identification $(s_Ga,b)\sim(a,s_Hb)$, but the target identification $(t_Ga,b)\sim(a,t_Hb)$ asks to identify $V_{t(a)}\otimes W_{s(b)}$ with $V_{s(a)}\otimes W_{t(b)}$, which are related only through the maps $V_a$ and $W_b$ (Figure~\ref{fig:noext}).

So the vertexwise external product is defined on the box product, while on the incidence product its endpoint identifications would require additional operations on the representation spaces. Whether other constructions give a product of representations over the incidence product is a separate question that we do not pursue. For the convolution of representations we use the box product. The incidence product reappears in Part~III through its arrows, which index the designated squares on which the weighting is measured.

\part{Twisted convolution and categorical actions}
\thispagestyle{partopening}
\markboth{Part III. Twisted convolution and categorical actions}{Part III. Twisted convolution and categorical actions}

In Part~II the arrow count of the box product obeyed a Leibniz rule exactly, and Section~\ref{sec:linearization} turned it into the operator rule $\partial\otimes1+1\otimes\partial$ on representations. Part~III asks where such a rule comes from on the path algebra, for the multiplication of paths, and what it forces.

The model is the derivative $d/dt$ on $\Bbbk[t]$ over a field of characteristic zero. It lowers degree by one, and the pairing $\langle t^r,t^s\rangle=\delta_{rs}\,r!$ makes it adjoint to multiplication by $t$. Under this pairing the Leibniz rule $\frac{d}{dt}(xy)=\frac{dx}{dt}\,y+x\,\frac{dy}{dt}$ transposes to the rule $\partial\otimes1+1\otimes\partial$, by which an operator acts on a tensor product. So the derivative explains where the tensor product of spaces with an operator comes from.

Section~\ref{sec:skew} asks which quivers carry a derivation of this kind, and what it must look like. Three features of Part~III come out of that question. The vertices force the Leibniz rule to be twisted by an automorphism. Asking for finite-dimensional quotients forces the twist to involve a root of unity $q$ of some order $\ell$. Transposing the twisted rule then gives the tensor rule $\partial\otimes1+K\otimes\partial$, whose operator is the adjacency operator of a box product with its vertical arrows weighted by powers of $q$. Section~\ref{sec:reps} adds the vertices back by adding heights on the box product of cycles, and obtains the tensor category $\mathcal C$ of $\ell$-complexes.

The rest of Part~III follows what $\mathcal C$ can act on. Section~\ref{sec:poly} treats representations of cycles subject to polynomial relations, which define quotients of the path algebra that the derivation preserves. Section~\ref{sec:divided} isolates the one term of the tensor rule that does not survive at the root of unity, the mixed divided power $S_\ell(q)$. Sections~\ref{sec:associators}--\ref{sec:parameters} act on abelian categories built from a derivation on morphisms, and $S_\ell(q)$ becomes the correction to associativity.

\section{Derivations on path algebras}\label{sec:skew}

On $\Bbbk[t]$ the derivative has three properties: it lowers degree by one, it obeys the Leibniz rule, and it sends the generator $t$ to $1$. We look for a linear map $D$ on the path algebra of a quiver with the same three properties, with path length in place of degree. Each property has a consequence, and this section follows them in turn.

Let $Q$ be a finite nonempty quiver. Paths compose like maps: an arrow $a$ is $e_{t(a)}\,a\,e_{s(a)}$, so that left modules are representations. Write $\Bbbk Q_r$ for the span of the paths of length $r$, and $\mathfrak m=\bigoplus_{r\ge1}\Bbbk Q_r$ for the arrow ideal.

\subsection{The vertices force a twist}

\begin{lemma}\label{lem:untwisted}
Let $D$ be a derivation of $\Bbbk Q$, $D(xy)=D(x)y+xD(y)$, with $D(\Bbbk Q_r)\subseteq\Bbbk Q_{r-1}$. Then $D(a)=0$ for every arrow $a$ that is not a loop.
\end{lemma}

\begin{proof}
$D$ vanishes on $\Bbbk Q_0$, since nothing has length $-1$. So $D(a)=D(e_{t(a)}\,a\,e_{s(a)})=e_{t(a)}\,D(a)\,e_{s(a)}$, which lies in $e_{t(a)}\Bbbk Q_0\,e_{s(a)}=0$ when $t(a)\ne s(a)$.
\end{proof}

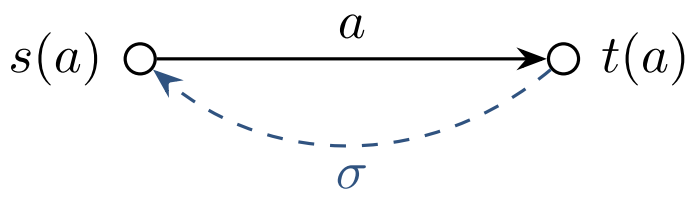
\begin{figure}[htbp]\centering
\begin{tikzpicture}[graph,x=2.8cm]
\node[dot,label=left:{$s(a)$}] (s) at (0,0) {};
\node[dot,label=right:{$t(a)$}] (t) at (1,0) {};
\draw[->] (s)--node[above]{$a$}(t);
\draw[->,dashed,chainB] (t) to[bend left=40] node[below]{$\sigma$}(s);
\end{tikzpicture}
\caption{For $D(a)$ to be a nonzero multiple of $e_{s(a)}$, the twist must carry the vertex $t(a)$ on the left of $a$ to the vertex $s(a)$ on its right.}\label{fig:twist}
\end{figure}

The obstruction is the idempotent $e_{t(a)}$. It passes through the Leibniz rule unchanged, and a combination of vertices cannot join two different vertices. To lower an arrow to a vertex, the rule must move that idempotent: the factor on the left must be transformed by an automorphism $\tau$ of $\Bbbk Q$,
\[
D(xy)=D(x)\,y+\tau(x)\,D(y).
\]
If $\tau(e_v)=e_{\sigma(v)}$ on vertices, the same computation gives $D(a)=e_{\sigma(t(a))}\,D(a)\,e_{s(a)}$. This can be nonzero exactly when $\sigma$ carries the target of $a$ back to its source (Figure~\ref{fig:twist}).

So fix an automorphism $\sigma$ of $Q$, acting on $\Bbbk Q$, and a scalar $z\in\Bbbk^\times$, and put $\tau=z^{\mathrm{len}}\sigma$, that is, $\tau(x)=z^r\sigma(x)$ for $x\in\Bbbk Q_r$. The factor $z^{\mathrm{len}}$ is the most general rescaling by length that is still an algebra automorphism: it must be multiplicative, and length is additive. The parameter $z$ is the one freedom left, and the next subsections show what fixes it.

\begin{definition}
A \emph{twisted derivation} on $\Bbbk Q$ is a linear map $D_z$ with
\[
D_z(xy)=D_z(x)\,y+\tau(x)\,D_z(y),\qquad D_z(\Bbbk Q_r)\subseteq\Bbbk Q_{r-1},\qquad D_z\sigma=\sigma D_z .
\]
\end{definition}

The commutation with $\sigma$ is imposed so that $D_z$ can be moved past the twist: since $D_z$ lowers length by one, it gives $D_z\tau=z\,\tau D_z$. Each move then costs a factor $z$, and iterating the rule produces $z$-binomial coefficients.

\begin{lemma}\label{lem:higher}
For $N\ge0$,
\[
D_z^N(xy)=\sum_{r=0}^N\binom Nr_{\!z}\,\tau^rD_z^{N-r}(x)\,D_z^r(y).
\]
\end{lemma}

\begin{proof}
Applying $D_z$ to the term with index $r$ gives a term with index $r$, with coefficient $z^r$ from moving $D_z$ past $\tau^r$, and a term with index $r+1$, with coefficient $1$. These are the steps of the $z$-Pascal recurrence $\binom{N+1}r_z=z^r\binom Nr_z+\binom N{r-1}_z$.
\end{proof}

\subsection{A generator forces cycles}

The third property of $d/dt$ is $\frac{d}{dt}(t)=1$, for a generator $t$ through which every monomial factors. On $\Bbbk Q$ we ask for $\mathsf t\in\Bbbk Q_1$ with $D_z(\mathsf t)=1$ such that every path factors through $\mathsf t$ on either side: $\mathfrak m=\Bbbk Q\,\mathsf t=\mathsf t\,\Bbbk Q$. Call such a $D_z$ \emph{normalized}.

\begin{theorem}\label{thm:cycle-criterion}
$D_z$ is normalized if and only if
\begin{enumerate}[label=(\roman*)]
\item every vertex has exactly one outgoing and one incoming arrow, so that $Q$ is a disjoint union of directed cycles;
\item $\sigma$ sends the target of every arrow to its source, so it rotates each cycle one step backwards;
\item $D_z$ is nonzero on every arrow.
\end{enumerate}
Then $D_z(a)=w_ae_{s(a)}$ with $w_a\ne0$, the generator is $\mathsf t=\sum_aw_a^{-1}a$, it is fixed by $\sigma$, and
\[
D_z(\mathsf t^re_j)=[r]_z\,\mathsf t^{r-1}e_j,\qquad [r]_z=1+z+\cdots+z^{r-1}.
\]
\end{theorem}

\begin{proof}
By the discussion above, $D_z(a)=w_ae_{s(a)}$ with $w_a=0$ unless $\sigma(t(a))=s(a)$.

\emph{Necessity.} In length one, $\Bbbk Q\,\mathsf t=\mathfrak m$ says that the arrows into $v$ span the line through $e_v\mathsf t$, so each vertex has at most one incoming arrow. Likewise $\mathsf t\,\Bbbk Q=\mathfrak m$ gives at most one outgoing arrow. Writing $\mathsf t=\sum_ac_aa$, the coefficient of $e_v$ in $D_z(\mathsf t)=1$ is $c_aw_a$ for the arrow $a$ leaving $v$. So that arrow exists, $w_a\ne0$, and $\sigma(t(a))=s(a)$. Counting arrows, every vertex also has an incoming arrow.

\emph{Sufficiency.} With $\mathsf t=\sum_aw_a^{-1}a$, $D_z(\mathsf t)=\sum_ae_{s(a)}=1$, and every arrow is $a=w_ae_{t(a)}\mathsf t=w_a\mathsf t\,e_{s(a)}$, so every path factors through $\mathsf t$ on both sides.

\emph{The formula.} Commuting with $\sigma$ gives $w_{\sigma(a)}=w_a$, so $\sigma(\mathsf t)=\mathsf t$ and $\tau(\mathsf t)=z\mathsf t$. The Leibniz rule gives $D_z(\mathsf t^r)=\mathsf t^{r-1}+z\,\mathsf t\,D_z(\mathsf t^{r-1})$, and induction gives $[r]_z$.
\end{proof}

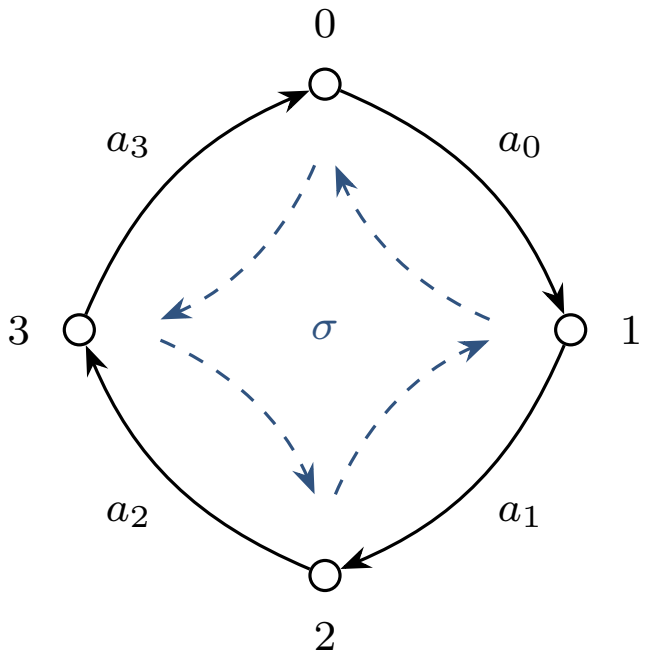
\begin{figure}[htbp]\centering
\begin{tikzpicture}[graph,scale=1.25]
\foreach \i in {0,1,2,3}{\node[dot] (v\i) at ({90-90*\i}:1.3) {};
  \node[font=\scriptsize] at ({90-90*\i}:1.62) {$\i$};}
\foreach \i/\j in {0/1,1/2,2/3,3/0}{\draw[->] (v\i) to[bend left=22] node[font=\scriptsize,auto]{$a_{\i}$} (v\j);}
\foreach \i/\j in {1/0,2/1,3/2,0/3}{\draw[->,dashed,chainB,shorten <=5pt,shorten >=5pt] ({90-90*\i}:1.0) to[bend left=22] ({90-90*\j}:1.0);}
\node[chainB,font=\scriptsize] at (0,0) {$\sigma$};
\end{tikzpicture}
\caption{The cycle $C_4$ with its normalized derivation $D_z(a_i)=e_i$. The twist $\sigma$ (dashed) rotates the cycle backwards, carrying the target of each arrow to its source.}\label{fig:cycle}
\end{figure}

Conversely, on any disjoint union of directed cycles, the backward rotation $\sigma$ and the values $D_z(a)=e_{s(a)}$ extend uniquely by the twisted Leibniz rule, because $\Bbbk Q$ is the tensor algebra of $\Bbbk Q_1$ over $\Bbbk Q_0$. The generator is then the sum $\alpha$ of the arrows. Figure~\ref{fig:cycle} shows the cycle $C_4$.

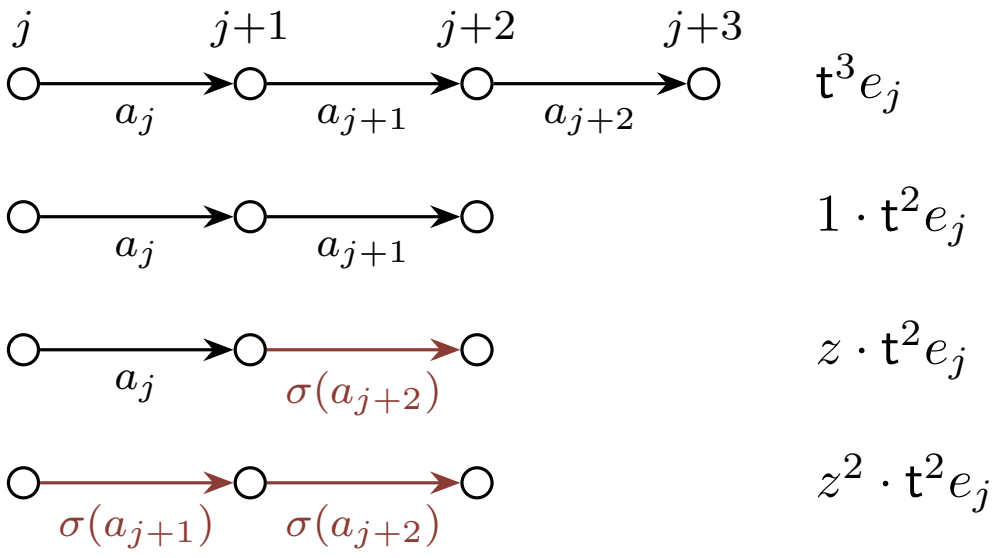
\begin{figure}[htbp]\centering
\begin{tikzpicture}[graph,x=1.5cm,y=.8cm]
\foreach \k/\lab in {0/j,1/j{+}1,2/j{+}2,3/j{+}3}{\node[font=\scriptsize] at (\k,.45) {$\lab$};}
\foreach \k in {0,1,2,3}{\node[dot] (o\k) at (\k,0) {};}
\foreach \k/\m/\lab in {0/1/{a_j},1/2/{a_{j+1}},2/3/{a_{j+2}}}{\draw[->] (o\k)--node[below,font=\scriptsize]{$\lab$}(o\m);}
\node[anchor=west,font=\small] at (3.4,0) {$\mathsf t^3e_j$};
\foreach \row/\w/\nb/\la/\lb in {1/1/2/{a_j}/{a_{j+1}},2/z/1/{a_j}/{\sigma(a_{j+2})},3/z^2/0/{\sigma(a_{j+1})}/{\sigma(a_{j+2})}}{
  \foreach \k in {0,1,2}{\node[dot] (p\row\k) at (\k,-1.1*\row) {};}
  \draw[->,\ifnum\nb>0 black\else chainA\fi] (p\row0)--node[below,font=\scriptsize]{$\la$}(p\row1);
  \draw[->,\ifnum\nb>1 black\else chainA\fi] (p\row1)--node[below,font=\scriptsize]{$\lb$}(p\row2);
  \node[anchor=west,font=\small] at (3.4,-1.1*\row) {$\w\cdot\mathsf t^2e_j$};}
\end{tikzpicture}
\caption{The three terms of $D_z(\mathsf t^3e_j)$. Deleting $a_{j+2}$, $a_{j+1}$ or $a_j$ leaves the arrows before it in place (black) and rotates the arrows after it back by $\sigma$ (red), with a factor $z$ for each. Since $\sigma(a_{j+1})=a_j$ and $\sigma(a_{j+2})=a_{j+1}$, every term is the path $a_{j+1}a_j$ from $j$ to $j+2$, up to the scalars $w_a$, that is, $\mathsf t^2e_j$, so $D_z(\mathsf t^3e_j)=(1+z+z^2)\,\mathsf t^2e_j$.}\label{fig:jackson}
\end{figure}

On a single loop, $\sigma$ is the identity and $D_z(\mathsf t^r)=[r]_z\mathsf t^{r-1}$ is Jackson's $z$-derivative. On a cycle there is one copy of it at each vertex. Figure~\ref{fig:jackson} shows where the $z$-integer comes from: the twisted Leibniz rule deletes one arrow of a path at a time, and the arrows traversed after the deleted one are rotated back one step, each at the cost of a factor $z$.

\subsection{Finite-dimensional quotients force a root of unity}

For $z=1$ in characteristic zero, $D_1(\mathsf t^Le_j)=L\,\mathsf t^{L-1}e_j\ne0$ for every $L$, so the derivation preserves no truncation $\mathfrak m^L$, and the only algebra it acts on is infinite-dimensional. The parameter $z$ decides which truncations survive.

\begin{proposition}\label{prop:stable-ideals}
Let $D_z$ be normalized on a union of cycles.
\begin{enumerate}[label=(\alph*)]
\item For $L\ge1$, $\mathfrak m^L$ is stable under $D_z$ if and only if $[L]_z=0$.
\item If $[\ell]_z=0$, then $\tau(\mathsf t^\ell)=\mathsf t^\ell$ and $D_z(\mathsf t^\ell)=0$, and the two-sided ideal generated by $p(\mathsf t^\ell)$ is stable under $\tau$ and $D_z$ for every polynomial $p$.
\end{enumerate}
\end{proposition}

\begin{proof}
(a) $\mathfrak m^L=\mathsf t^L\Bbbk Q$, and $D_z(\mathsf t^Le_j)=[L]_z\mathsf t^{L-1}e_j$ lies outside $\mathfrak m^L$ unless $[L]_z=0$. If $[L]_z=0$, the Leibniz rule gives $D_z(\mathsf t^Lx)=\tau(\mathsf t^L)D_z(x)\in\mathfrak m^L$.
(b) $D_z(\mathsf t^\ell)=[\ell]_z\mathsf t^{\ell-1}=0$, and $[\ell]_z=0$ forces $z^\ell=1$, so $\tau(\mathsf t^\ell)=z^\ell\mathsf t^\ell=\mathsf t^\ell$. The same then holds for $p(\mathsf t^\ell)$, and the Leibniz rule gives $D_z(x\,p(\mathsf t^\ell)\,y)=D_z(x)\,p(\mathsf t^\ell)\,y+\tau(x)\,p(\mathsf t^\ell)\,D_z(y)$.
\end{proof}

For $z\ne1$, $[L]_z=(1-z^L)/(1-z)$ vanishes exactly when $z^L=1$. So the derivation descends to a finite-dimensional quotient exactly when $z$ is a root of unity, and the smallest truncation is $\mathfrak m^\ell$, where $\ell$ is the order of $z$. From now on $z=q$ has order $\ell>1$. The algebra $\Bbbk C_d/\mathfrak m^\ell$ plays the part of $\Bbbk[t]$, and the quotients by $p(\mathsf t^\ell)$ of part~(b) are the algebras whose module categories are studied in Section~\ref{sec:poly}.

At the root of unity the derivation itself becomes nilpotent, for the same reason.

\begin{proposition}\label{prop:deriv-nil}
$D_q^\ell=0$ on every quiver. If $D_q$ is normalized, the nilpotency index is exactly $\ell$.
\end{proposition}

\begin{proof}
The interior coefficients $\binom\ell r_q$, $0<r<\ell$, vanish, since $\binom\ell r_q[r]_q![\ell-r]_q!=[\ell]_q!=0$ and the factorials on the left are nonzero. By Lemma~\ref{lem:higher}, $D_q^\ell$ is then a $\tau^\ell$-twisted derivation lowering length by $\ell$. It vanishes on vertices and arrows, and hence on everything. For a normalized derivation, $D_q^N(\mathsf t^Ne_j)=[N]_q!\,e_j\ne0$ for $N<\ell$.
\end{proof}

The vanishing of $\binom\ell r_q$ for $0<r<\ell$ is the single fact behind the rest of Part~III. Here it makes $D_q$ nilpotent. In the tensor rule it will make the condition $\partial^\ell=0$ stable under tensor products.

\subsection{Transposing the Leibniz rule}

On $\Bbbk[t]$, the pairing $\langle t^r,t^s\rangle=\delta_{rs}\,r!$ makes $d/dt$ adjoint to multiplication by $t$, because both send the pairing of $t^r$ with $t^{r-1}$ to $r!$. At the root of unity the factorial is replaced by the $q$-factorial $[r]_q!=[1]_q\cdots[r]_q$. On the cycle $C_d$ with $D_q(a)=e_{s(a)}$, define the \emph{factorial pairing}
\[
\langle\alpha^re_i,\alpha^se_j\rangle=\delta_{ij}\,\delta_{rs}\,[r]_q!\, .
\]
Since $[r]_q!=0$ exactly when $r\ge\ell$, its radical is $\mathfrak m^\ell$, the truncation found in Proposition~\ref{prop:stable-ideals}. On $\Bbbk C_d/\mathfrak m^\ell$ the pairing is nondegenerate, and
\[
\langle D_q\alpha^re_i,\alpha^se_j\rangle=[r]_q\,\delta_{ij}\delta_{r-1,s}\,[s]_q!=\delta_{ij}\delta_{r,s+1}\,[r]_q!=\langle\alpha^re_i,\alpha\cdot\alpha^se_j\rangle .
\]
So $D_q^{\top}=L_\alpha$, left multiplication by $\alpha$: the lowering operator and the raising operator are adjoint.

To see the tensor rule, forget the vertices and take the single loop, $B=\Bbbk[\alpha]/(\alpha^\ell)=\Bbbk C_1/\mathfrak m^\ell$. There $\sigma$ is the identity, $\tau=q^{\mathrm{len}}$ is the operator $K(\alpha^r)=q^r\alpha^r$, and with $\mu$ the multiplication the twisted Leibniz rule reads $D_q\mu=\mu(D_q\otimes1+K\otimes D_q)$.

\begin{proposition}\label{prop:transpose}
With the factorial pairing on $B$ and the product pairing on $B\otimes B$,
\[
\mu^\top L_\alpha=(L_\alpha\otimes1+K\otimes L_\alpha)\,\mu^\top,\qquad
\mu^\top(\alpha^N)=\sum_{r+s=N}\binom Nr_{\!q}\,\alpha^r\otimes\alpha^s .
\]
\end{proposition}

\begin{proof}
The pairing is nondegenerate on $B$, $K$ is diagonal in the orthogonal basis $\alpha^r$ and hence self-adjoint, and $D_q^\top=L_\alpha$. Transposing the Leibniz rule gives the first identity. For the second, $\langle\mu^\top\alpha^N,\alpha^r\otimes\alpha^s\rangle=\langle\alpha^N,\alpha^{r+s}\rangle=\delta_{N,r+s}[N]_q!$, and dividing by $\langle\alpha^r,\alpha^r\rangle\langle\alpha^s,\alpha^s\rangle=[r]_q![s]_q!$ gives the coefficient.
\end{proof}

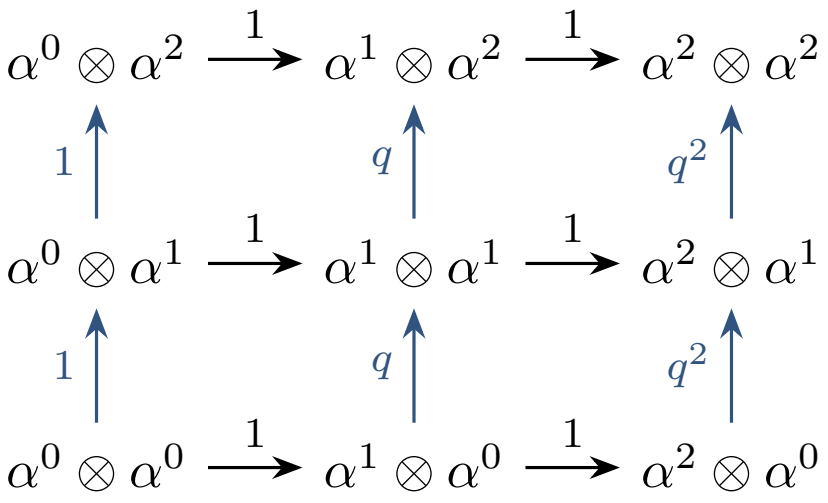
\begin{figure}[htbp]\centering
\begin{tikzpicture}[graph,x=2.1cm,y=1.35cm]
\foreach \r in {0,1,2}{\foreach \s in {0,1,2}{
  \node (n\r\s) at (\r,\s) {$\alpha^{\r}\otimes\alpha^{\s}$};}}
\foreach \r/\rr in {0/1,1/2}{\foreach \s in {0,1,2}{
  \draw[->] (n\r\s)--node[above,font=\scriptsize]{$1$}(n\rr\s);}}
\foreach \r/\w in {0/1,1/q,2/q^2}{\foreach \s/\ss in {0/1,1/2}{
  \draw[->,chainB] (n\r\s)--node[left,font=\scriptsize]{$\w$}(n\r\ss);}}
\end{tikzpicture}
\caption{The operator $L_\alpha\otimes1+K\otimes L_\alpha$ on $B\otimes B$ for $\ell=3$. Horizontal arrows raise the first factor with weight $1$. Vertical arrows raise the second, with the weight $q^r$ of $K$ on the first factor. Across each square the two directed paths have weights $q^{r+1}$ and $q^r$. The vector $\mu^\top(\alpha^N)$ is a combination of the vertices on the antidiagonal $r+s=N$.}\label{fig:grid}
\end{figure}

The operator $L_\alpha\otimes1+K\otimes L_\alpha$ is the tensor rule. It raises the first factor, or it passes the first factor with weight $K$ and raises the second, just as the Leibniz rule differentiates the first factor, or passes it with weight $\tau$ and differentiates the second. In the basis $\alpha^r\otimes\alpha^s$ it is the adjacency operator of the box product of two paths, with the vertical arrows in column $r$ weighted by $q^r$ (Figure~\ref{fig:grid}). So the weight on the box product is the twist of the derivation, carried over by transposition.

The single loop has one vertex, so transposition produces only the operator part of the tensor rule. On representations of a cycle the vertices are heights, and the vertex part of the tensor rule is addition of heights on the box product of cycles (Section~\ref{sec:heights}). The weight $q^r$ by length becomes the weight $q^i$ by height. Section~\ref{sec:reps} puts the two parts together. The representations of $C_n$ killed by paths of length $\ell$, which are the modules over the truncation $\Bbbk C_n/\mathfrak m^\ell$ found above, then form a tensor category, and the vanishing of $\binom\ell r_q$ is what makes them closed under the tensor rule.
\section{The tensor rule on the box product}\label{sec:reps}

Section~\ref{sec:skew} produced the operator part of the tensor rule on a quiver with one vertex. On representations of a cycle the vertices are heights, and the box product of two cycles adds heights. Section~\ref{sec:linearization} pushed the box product forward along that addition and obtained the untwisted tensor rule $\partial\otimes1+1\otimes\partial$. That rule loses the condition $\partial^N=0$ for the same reason $d/dt$ preserves no truncation of $\Bbbk[t]$. Weighting the box product repairs it, associativity forces the weights to be powers of a single scalar $q$, and the representations with $\partial^\ell=0$ then form a tensor category.

\subsection{Representations of cycles}

A representation of $C_d$ is a $\Z/d$-graded vector space with an operator $\partial_V$ of degree one, and a representation of $C_d$ is the same as a module over the path algebra $\Bbbk C_d$, with the sum $\alpha$ of the arrows acting by $\partial_V$. All representations in Part~III are finite-dimensional over a field $\Bbbk$. For an algebra $\Lambda$, write $\Lambda\text{-mod}$ for its finite-dimensional left modules. Write $\Bbbk_r$ for $\Bbbk$ at height $r$ with $\partial=0$, and for $N\ge1$ let the \emph{interval} $I_N$ have basis $\mathsf u_0,\dots,\mathsf u_{N-1}$, with $\mathsf u_i$ at height $i$, $\partial\mathsf u_i=\mathsf u_{i+1}$ for $i<N-1$, and $\partial\mathsf u_{N-1}=0$.

The convolution of Section~\ref{sec:linearization} is the pushforward of the box product along addition of heights,
\[
(V\otimes W)_r=\bigoplus_{i+j=r}V_i\otimes W_j,\qquad \partial_{V\otimes W}=\partial_V\otimes1+1\otimes\partial_W .
\]

\subsection{Weighting the box product}\label{sec:twist}

\begin{figure}[htbp]\centering
\begin{tikzpicture}[graph,x=2.3cm,y=1.3cm]
\begin{scope}
\node (a) at (0,0) {$\mathsf u_0\otimes\mathsf u_0$}; \node (b) at (1,0) {$\mathsf u_1\otimes\mathsf u_0$};
\node (c) at (0,1) {$\mathsf u_0\otimes\mathsf u_1$}; \node (d) at (1,1) {$\mathsf u_1\otimes\mathsf u_1$};
\draw[->] (a)--node[below,font=\scriptsize]{$1$}(b); \draw[->] (c)--node[above,font=\scriptsize]{$1$}(d);
\draw[->,chainB] (a)--node[left,font=\scriptsize]{$1$}(c); \draw[->,chainB] (b)--node[right,font=\scriptsize]{$1$}(d);
\node at (.5,-.75) {$\partial^2(\mathsf u_0\otimes\mathsf u_0)=2\,\mathsf u_1\otimes\mathsf u_1$};
\end{scope}
\begin{scope}[xshift=7.2cm]
\node (a) at (0,0) {$\mathsf u_0\otimes\mathsf u_0$}; \node (b) at (1,0) {$\mathsf u_1\otimes\mathsf u_0$};
\node (c) at (0,1) {$\mathsf u_0\otimes\mathsf u_1$}; \node (d) at (1,1) {$\mathsf u_1\otimes\mathsf u_1$};
\draw[->] (a)--node[below,font=\scriptsize]{$1$}(b); \draw[->] (c)--node[above,font=\scriptsize]{$1$}(d);
\draw[->,chainB] (a)--node[left,font=\scriptsize]{$1$}(c); \draw[->,chainB] (b)--node[right,font=\scriptsize]{$-1$}(d);
\node at (.5,-.75) {$\partial^2(\mathsf u_0\otimes\mathsf u_0)=0$};
\end{scope}
\end{tikzpicture}
\caption{The square $I_2\otimes I_2$. Left: with equal weights, the two paths from $\mathsf u_0\otimes\mathsf u_0$ to $\mathsf u_1\otimes\mathsf u_1$ add. Right: weighting the vertical arrow in column $1$ by $-1$ makes them cancel. This is the sign rule for chain complexes.}\label{fig:I2square}
\end{figure}
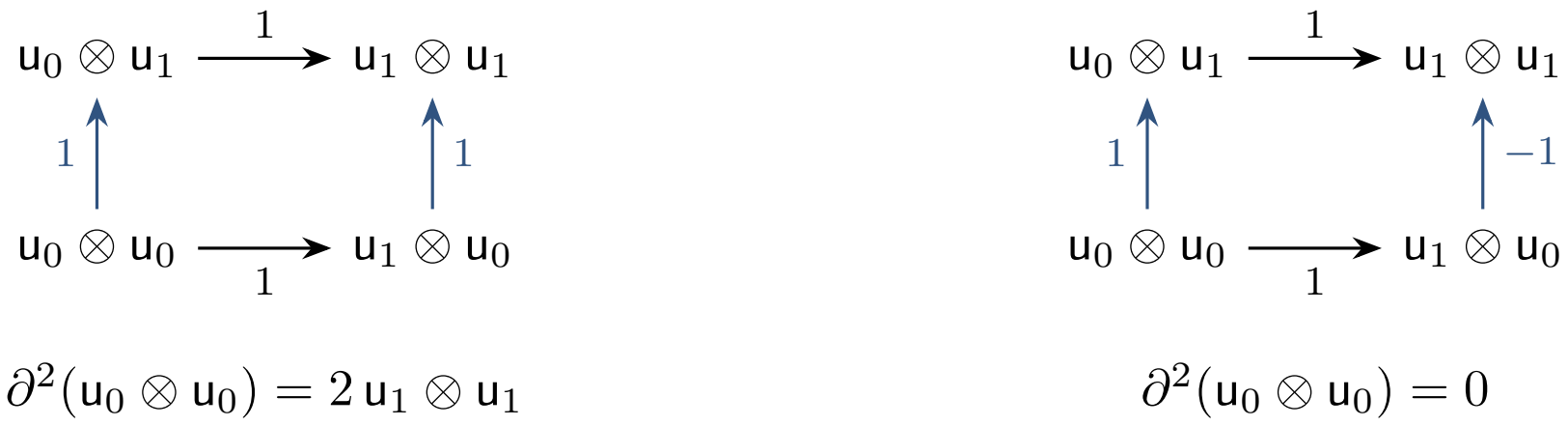

In characteristic zero, convolution preserves the condition $\partial^N=0$ for no $N\ge2$. Since the two terms of $\partial_{V\otimes W}$ commute,
\[
\partial_{V\otimes W}^N=\sum_{r=0}^N\binom Nr\,\partial_V^r\otimes\partial_W^{N-r},
\]
and on $I_N\otimes I_N$ the term with $r=1$ sends $\mathsf u_0\otimes\mathsf u_0$ to $N\,\mathsf u_1\otimes\mathsf u_{N-1}$. For $N=2$ the two paths across the square from $\mathsf u_0\otimes\mathsf u_0$ to $\mathsf u_1\otimes\mathsf u_1$ add up (Figure~\ref{fig:I2square}). This is the transpose of the failure in Section~\ref{sec:skew}: $d/dt$ preserves no truncation because $\frac{d}{dt}t^N=N\,t^{N-1}$.

Section~\ref{sec:skew} repaired the same failure by weighting with $q^{\mathrm{len}}$. On representations, length becomes height, so we weight the vertical arrows by a function of the column. Let $d\mid n$, and multiply the external product $V\boxtimes M$ of $V\in\Rep(C_n)$ and $M\in\Rep(C_d)$ by the rank-one representation of $C_n\otimes_\bullet C_d$ that is $1$ on horizontal arrows and an invertible scalar $\chi(i)$ on the vertical arrows of column $i$. The weights are not free. In $(U\otimes V)\otimes W$, with $U,V$ at heights $i_1,i_2$, the operator of $W$ is weighted by $\chi(i_1+i_2)$; in $U\otimes(V\otimes W)$ it is weighted by $\chi(i_1)\chi(i_2)$. The operators of $U$ and $V$ get the same weights in both. The canonical reassociation is the identity on underlying spaces, so it is a morphism exactly when the weights agree, and testing on $U=\Bbbk_{i_1}$, $V=\Bbbk_{i_2}$ and any $W$ with $\partial_W\ne0$ shows that $\chi$ must be multiplicative: $\chi(i)=q^i$ with $q=\chi(1)$. Since $i$ is read mod $n$, $q^n=1$. Let $\ell$ be the order of $q$, so $\ell\mid n$. Write $K_V$ for the operator that multiplies $V_i$ by $q^i$; then $K_V\partial_V=q\,\partial_VK_V$. The weighted pushforward is
\[
(V\otimes^qW)_r=\bigoplus_{i+j=r}V_i\otimes W_j,\qquad \partial_{V\otimes^qW}=\partial_V\otimes1+K_V\otimes\partial_W ,
\]
a monoidal structure on $\Rep(C_n)$ with unit $\Bbbk_0$. Its operator is the one found by transposition in Proposition~\ref{prop:transpose}, with the weight by length replaced by the weight by height. For $q=-1$ it is the sign rule for $\Z/n$-graded chain complexes.

\begin{figure}[htbp]\centering
\begin{tikzpicture}[graph]
\node (a) at (0,0) {$(i,j)$}; \node (b) at (3,0) {$(i+1,j)$};
\node (c) at (0,1.4) {$(i,j+1)$}; \node (d) at (3,1.4) {$(i+1,j+1)$};
\draw[->] (a)--node[below] {$1$}(b); \draw[->] (c)--node[above] {$1$}(d);
\draw[->,chainB] (a)--node[left] {$q^i$}(c); \draw[->,chainB] (b)--node[right] {$q^{i+1}$}(d);
\end{tikzpicture}
\caption{A designated square of the weighted box product. The two directed paths across it have weights $q^{i+1}$ and $q^i$, with ratio $q$.}\label{fig:weighted}
\end{figure}
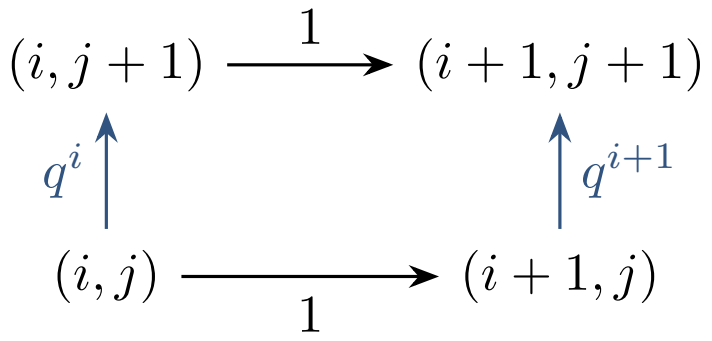

\begin{proposition}\label{prop:twist-square}
Across every designated square, the two directed paths have weights in the ratio $q$, and this ratio does not change when the weights are rescaled at the vertices. Exchanging the two factors inverts the ratio. So the weighting is isomorphic to its exchange exactly when $q^2=1$.
\end{proposition}

\begin{proof}
The horizontal-then-vertical path has weight $q^{i+1}$ and the vertical-then-horizontal path has weight $q^i$ (Figure~\ref{fig:weighted}). Rescaling at the vertices multiplies both paths by the same scalar. Exchanging the factors makes the horizontal arrows carry the weights, which inverts the ratio; so an isomorphism with the exchange forces $q=q^{-1}$. Conversely, if $q^2=1$, rescale the vertex $(i,j)$ of $C_n\otimes_\bullet C_n$ by $q^{ij}$, which is well defined because $q^n=1$. A weight on an arrow $u\to v$ is multiplied by the ratio of the scalars at $v$ and $u$, so the horizontal weights become $q^{(i+1)j-ij}=q^j$ and the vertical weights become $q^i\cdot q^{i(j+1)-ij}=q^{2i}=1$. These are the weights of the exchange.
\end{proof}

Within the weightings allowed by associativity, the ratio $q$ determines the weighting. Expanding a power of the operator sums over lattice paths through these squares, and the ratio decides which sums cancel.

\begin{proposition}\label{prop:ell-complexes}
For $V,W\in\Rep(C_n)$ and $N\ge0$, with $\partial_\to=\partial_V\otimes1$ and $\partial_\uparrow=K_V\otimes\partial_W$,
\begin{equation}\label{eq:qbinomial}
\partial_{V\otimes^qW}^N=\sum_{i=0}^N\binom Ni_{\!q}\,\partial_\to^{\,i}\,\partial_\uparrow^{\,N-i},\qquad\text{and}\qquad
\partial_{V\otimes^qW}^\ell=\partial_V^\ell\otimes1+1\otimes\partial_W^\ell .
\end{equation}
So the representations with $\partial^\ell=0$, the \emph{$\ell$-complexes}, are closed under $\otimes^q$ \cite[Prop.~1.8]{Kap}.
\end{proposition}

\begin{proof}
A horizontal step followed by a vertical step equals $q$ times the vertical step followed by the horizontal one: $\partial_\uparrow\partial_\to=q\,\partial_\to\partial_\uparrow$, because $\partial_V$ raises height by one. Moving every horizontal step to the front, a lattice path with $i$ horizontal and $N-i$ vertical steps picks up $q$ to the number of such exchanges, and the sum over paths is $\binom Ni_q$. At $N=\ell$ the interior coefficients vanish (Proposition~\ref{prop:deriv-nil}), and $\partial_\uparrow^\ell=K_V^\ell\otimes\partial_W^\ell=1\otimes\partial_W^\ell$.
\end{proof}

The exponent $\ell$ is the only one that works.

\begin{proposition}\label{prop:sharp}
Let $\operatorname{char}\Bbbk=0$. For a nonzero polynomial $p(y)$, let $\mathcal R_p\subseteq\Rep(C_n)$ consist of the $V$ with $p(\partial_V)=0$. If $\mathcal R_p$ is closed under $\otimes^q$, then $\mathcal R_p$ is $\{0\}$, $\{\partial=0\}$ or $\{\partial^\ell=0\}$, and each of these is closed. In particular, for $N\ge2$, $\{\partial^N=0\}$ is closed under $\otimes^q$ exactly when $N=\ell$.
\end{proposition}

\begin{proof}
\emph{Every object of $\mathcal R_p$ is nilpotent.} Suppose $V\in\mathcal R_p$ and $\partial_V$ is not nilpotent. After extending scalars to an algebraic closure, $\partial_V^\ell$ has an eigenvector $\mathsf v$ with eigenvalue $c\neq0$. By Proposition~\ref{prop:ell-complexes}, on $V^{\otimes^q r}$ the operator $\partial^\ell$ is the sum of the commuting operators $1\otimes\dots\otimes\partial_V^\ell\otimes\dots\otimes1$, so $\mathsf v\otimes\dots\otimes\mathsf v$ has eigenvalue $rc$. Closure forces these to be $\ell$-th powers of roots of $p$, a finite set, while the $rc$ are infinitely many in characteristic $0$.

\emph{Reduction to a power.} Write $p=y^Np_0$ with $p_0(0)\neq0$. For nilpotent $\partial$, $p_0(\partial)$ is invertible, so $\mathcal R_p=\{\partial^N=0\}$.

\emph{Which powers.} $\{\partial^\ell=0\}$ is closed by Proposition~\ref{prop:ell-complexes}, and the cases $N\le1$ are clear. For $N\ge2$, $N\ne\ell$, \eqref{eq:qbinomial} gives $\partial^N(\mathsf u_0\otimes\mathsf u_0)=\sum_{i=1}^{N-1}\binom Ni_q\,\mathsf u_i\otimes\mathsf u_{N-i}$ on $I_N\otimes^qI_N$, a combination of distinct basis vectors. If $\ell\nmid N$, the coefficient of $\mathsf u_1\otimes\mathsf u_{N-1}$ is $[N]_q\ne0$. If $N=u\ell$ with $u\ge2$, then $\partial^N=(\partial^\ell_{I_N}\otimes1+1\otimes\partial^\ell_{I_N})^u$ has the term $u\,\mathsf u_\ell\otimes\mathsf u_{(u-1)\ell}\ne0$.
\end{proof}

The $\ell$-complexes are the modules over $\Bbbk C_n/\mathfrak m^\ell$, the smallest truncation preserved by the derivation of Section~\ref{sec:skew}. From now on $\mathcal C$ denotes the category of finite-dimensional $\ell$-complexes with the product $\otimes^q$.

\subsection{Duals}

To have duals, the evaluation $V^*\otimes^qV\to\Bbbk_0$ must pair height $j$ with height $-j$, so heights must have negatives. This is the reason to work with cycles rather than paths: on a path or a ray, $\Bbbk_j\otimes^qV$ has nothing at height $0$ when $j>0$, and $\Bbbk_j$ has no dual. On a cycle, put $(V^*)_j=(V_{-j})^*$. The evaluation is a morphism exactly when, for $\mathsf v^*\in(V^*)_j$ and $\mathsf v\in V_i$ with $i+j=-1$,
\[
\langle\partial_{V^*}\mathsf v^*,\mathsf v\rangle+q^j\langle\mathsf v^*,\partial_V\mathsf v\rangle=0,\qquad\text{that is,}\qquad \partial_{V^*}\mathsf v^*=-q^j\partial_V^{\mathsf T}\mathsf v^* .
\]
The dual on the other side, with evaluation $V\otimes^q{}^*V\to\Bbbk_0$, has $\partial_{{}^*V}\mathsf v^*=-q^{j+1}\partial_V^{\mathsf T}\mathsf v^*$, and the coevaluations are then automatically morphisms. Since $(\partial^\ell)^*$ is a scalar multiple of $\partial^{\ell\,\mathsf T}$, the duals of $\ell$-complexes are $\ell$-complexes, and $\mathcal C$ is a finite tensor category with simple unit $\Bbbk_0$.

The two duals differ because exchanging the factors inverts the ratio $q$ (Proposition~\ref{prop:twist-square}). The same asymmetry rules out a braiding.

\begin{proposition}\label{prop:no-braiding}
If $q^2\ne1$, then $(\Rep C_n,\otimes^q)$ admits no braiding.
\end{proposition}

\begin{proof}
On one-dimensional representations a braiding $\Bbbk_i\otimes^q\Bbbk_j\to\Bbbk_j\otimes^q\Bbbk_i$ is a scalar $\langle i,j\rangle$, with $\langle0,j\rangle=\langle j,0\rangle=1$. By naturality along $0\to\Bbbk_1\to I_2\to\Bbbk_0\to0$, the braiding $I_2\otimes^q\Bbbk_j\to\Bbbk_j\otimes^qI_2$ is $1$ at height $j$ and $\langle1,j\rangle$ at height $j+1$. The operator goes from height $j$ to $j+1$ by $1$ on the left and by $q^j$ on the right, so $\langle1,j\rangle=q^j$. The same argument with the factors exchanged gives $\langle j,1\rangle=q^{-j}$. At $j=1$, $q=q^{-1}$.
\end{proof}

\subsection{Acting on a shorter cycle}

For $d\mid n$, the same weighted pushforward along $C_n\otimes_\bullet C_d\to C_d$ lets $\Rep(C_n)$ act on $\Rep(C_d)$:
\[
(V\triangleright^qM)_r=\bigoplus_iV_i\otimes M_{r-i},\qquad\delta_{V\triangleright^qM}=\partial_V\otimes1+K_V\otimes\delta_M ,
\]
where $\delta_M$ is the operator of $M$ and $r-i$ is read mod $d$. The weight on $\delta_M$ is again forced.

\begin{proposition}\label{prop:modulerule}
Suppose $\delta_{V\triangleright M}=\partial_V\otimes1+\chi_V\otimes\delta_M$ for an operator $\chi_V$ on each $V$, and that the canonical reassociation $(V\otimes^qW)\triangleright M=V\triangleright(W\triangleright M)$ is a morphism for all $V,W$ and all $M$. Then $\chi_V=K_V$.
\end{proposition}

\begin{proof}
The two operators are $\partial_V\otimes1\otimes1+K_V\otimes\partial_W\otimes1+\chi_{V\otimes W}\otimes\delta_M$ and $\partial_V\otimes1\otimes1+\chi_V\otimes\partial_W\otimes1+\chi_V\otimes\chi_W\otimes\delta_M$. For $M=\Bbbk_0$ the last terms vanish, and $W=I_2$ gives $\chi_V=K_V$. The last terms then agree, since $K_{V\otimes W}=K_V\otimes K_W$.
\end{proof}

The lattice-path expansion \eqref{eq:qbinomial} holds with $\delta_M$ in place of $\partial_W$, so for an $\ell$-complex $V$
\begin{equation}\label{eq:module-power}
\delta_{V\triangleright^qM}^\ell=1\otimes\delta_M^\ell .
\end{equation}
Acting by an $\ell$-complex leaves the $\ell$-th power of the operator of $M$ unchanged. So any relation on $\delta_M^\ell$ survives the action, and Section~\ref{sec:poly} shows that these are the only relations that do.

\section{Polynomial relations and exact module categories}\label{sec:poly}

By \eqref{eq:module-power}, acting by an $\ell$-complex leaves $\delta_M^\ell$ unchanged. So every relation $p(\delta_M^\ell)=0$ survives the action. In the path algebra, with $\alpha\in\Bbbk C_d$ the sum of the arrows acting by $\delta_M$, these relations define the quotients
\[
\Lambda_p=\Bbbk C_d/(p(\alpha^\ell)),
\]
and the derivation of Section~\ref{sec:skew} preserves each of them (Proposition~\ref{prop:stable-ideals}). The same element $\alpha^\ell$ is killed by the derivation and passes unchanged through the action. This section shows that no other relation on the operator survives, and then asks when the resulting module categories are exact.

\subsection{The relations that survive}

The interval $I_\ell$ is the test object. Acting by it spreads $M$ over $\ell$ consecutive heights, and the operator of $I_\ell\triangleright^qM$ mixes $\delta_M$ with the steps of $I_\ell$, except in the $\ell$-th power. Figure~\ref{fig:stringI} shows the result for one vector of $M$.

\begin{proposition}\label{prop:preserved}
Let $d\mid n$, let $g$ be a polynomial, and let $\mathcal M_g\subseteq\Rep(C_d)$ consist of the $M$ with $g(\delta_M)=0$. The following are equivalent.
\begin{enumerate}[label=(\alph*)]
\item $V\triangleright^qM\in\mathcal M_g$ for every $\ell$-complex $V$ and every $M\in\mathcal M_g$.
\item $I_\ell\triangleright^qM\in\mathcal M_g$ for every $M\in\mathcal M_g$.
\item $\mathcal M_g=\mathcal M_{p(y^\ell)}$ for a polynomial $p$, that is, $\mathcal M_g=\Lambda_p\text{-mod}$.
\end{enumerate}
\end{proposition}

\begin{proof}
(c)$\Rightarrow$(a) is \eqref{eq:module-power}, and (a)$\Rightarrow$(b) holds because $I_\ell$ is an $\ell$-complex. For (b)$\Rightarrow$(c), sort the monomials of $g$ by their exponent mod $\ell$: $g(y)=\sum_{b<\ell}y^bg_b(y^\ell)$. On $I_\ell\triangleright^qM$, \eqref{eq:qbinomial} and $\delta^\ell=1\otimes\delta_M^\ell$ give
\[
g(\delta)(\mathsf u_0\otimes\mathsf m)=\sum_{i<\ell}\mathsf u_i\otimes\sum_{b\ge i}\binom bi_{\!q}\,\delta_M^{\,b-i}g_b(\delta_M^\ell)\,\mathsf m .
\]
The coefficient of $\mathsf u_i$ contains $g_i(\delta_M^\ell)\mathsf m$ with coefficient $1$, plus terms with $b>i$. So $g(\delta)=0$ forces, from $i=\ell-1$ downwards, $g_b(\delta_M^\ell)=0$ for every $b$. By B\'ezout these together say $p(\delta_M^\ell)=0$ with $p=\gcd_bg_b$. Conversely $p(y^\ell)$ divides $g$.
\end{proof}

So the action splits $g$ into its parts by exponent mod $\ell$, and keeps only what the parts have in common. A relation can define a preserved subcategory without being of the form $p(y^\ell)$; for instance, on $C_d$ with $d\ge2$, $g=y^\ell(y+1)$ defines the same subcategory as $y^\ell$, because a scalar cannot raise heights. The proof also shows that the minimal polynomial of $\delta_{I_\ell\triangleright^qM}$ is the minimal polynomial of $\delta_M^\ell$, evaluated at $y^\ell$: acting by the interval remembers exactly $\delta_M^\ell$.

\begin{remark}\label{rem:taft}
For $\ell=n$, the $n$-complexes are the finite-dimensional modules over the Taft algebra $\Bbbk\langle K,\partial\rangle/(K^n=1,\ \partial^n=0,\ K\partial=q\partial K)$, with $K$ acting by $K_V$ and $\partial$ by $\partial_V$. The tensor rule is its coproduct $\Delta(K)=K\otimes K$, $\Delta(\partial)=\partial\otimes1+K\otimes\partial$. After exchanging the tensor factors this is the convention $gx=qxg$, $\Delta(x)=1\otimes x+x\otimes g$ of \cite{FGS}, with $g=K$ and $x=\partial$. The Hopf structure on the path algebra of a cycle is treated in \cite{Cib}.
\end{remark}

\subsection{Exactness}\label{sec:exact}

A module category $\mathcal M$ over a finite tensor category is \emph{exact} if $P\triangleright M$ is projective for every projective $P$ and every $M\in\mathcal M$ \cite{EO}. Exactness is the condition under which module categories are classified: for $n=\ell$, Etingof and Ostrik classify the indecomposable exact module categories over the Taft algebra \cite[Thm.~4.10]{EO}, and Mombelli treats pointed Hopf algebras \cite{Mom}. In those classifications the relation on $\alpha^\ell$ is a scalar, $p=y-c$. We determine which polynomials $p$ give exact module categories.

From now on $d\mid\ell$ and $p$ is a nonconstant monic polynomial that splits over $\Bbbk$. The indecomposable projectives of $\mathcal C$ are the intervals of length $\ell$ starting at each height, and the one starting at $j$ is $\Bbbk_j\otimes^qI_\ell$ with its operator rescaled. Acting by $\Bbbk_j$ is an autoequivalence of $\Lambda_p\text{-mod}$, since it shifts heights and rescales $\delta^\ell$ by $q^{j\ell}=1$. So $\Lambda_p\text{-mod}$ is exact if and only if $I_\ell\triangleright^qM$ is projective for every $\Lambda_p$-module $M$.

Since $d\mid\ell$, the closed path $\alpha^\ell e_j$ starts and ends at $j$, and $\alpha^\ell$ is central. Let
\[
\mathcal Z=\bigoplus_{j\in\Z/d}\Bbbk[\alpha^\ell]\,e_j\ \subseteq\ \Bbbk C_d
\]
be the commutative subalgebra of closed paths whose length is a multiple of $\ell$. A $\mathcal Z$-module is a graded space with one operator at each vertex, the action of $\alpha^\ell$. Every path is a closed path of length divisible by $\ell$ followed by a path of length less than $\ell$, so $\Bbbk C_d=\bigoplus_{r<\ell}\alpha^r\mathcal Z=\bigoplus_{r<\ell}\mathcal Z\alpha^r$ is free over $\mathcal Z$ on both sides.

\begin{lemma}\label{lem:induction}
For every $M\in\Rep(C_d)$,
\[
\Bbbk C_d\otimes_{\mathcal Z}M\ \xrightarrow{\ \sim\ }\ I_\ell\triangleright^qM,\qquad x\otimes\mathsf m\longmapsto x\cdot(\mathsf u_0\otimes\mathsf m),
\]
where $M$ is a $\mathcal Z$-module through $\delta_M^\ell$.
\end{lemma}

\begin{proof}
The map is balanced because $\alpha^\ell$ acts on $\mathsf u_0\otimes\mathsf m$ by $1\otimes\delta_M^\ell$. Both sides have dimension $\ell\dim M$, and by \eqref{eq:qbinomial}, $\alpha^r\cdot(\mathsf u_0\otimes\mathsf m)=\mathsf u_r\otimes\mathsf m+\sum_{i<r}\binom ri_q\,\mathsf u_i\otimes\delta_M^{\,r-i}\mathsf m$, which is unitriangular in the index of $\mathsf u$.
\end{proof}

\begin{figure}[htbp]\centering
\begin{tikzpicture}[graph,x=1.05cm,y=1cm]
\foreach \k in {0,...,3}{\node[dot] (a\k) at (\k,0) {};}
\foreach \k/\kk in {0/1,1/2,2/3}{\draw[->] (a\k)--node[above,font=\scriptsize]{$\alpha$}(a\kk);}
\draw[->,chainB] (a3) to[bend left=35] node[below,font=\scriptsize]{$c$}(a0);
\node[anchor=west,font=\small] at (7.6,0) {$\Lambda_{y-c}\,e_j$: length $\ell$, $\alpha^\ell=c$};
\foreach \k in {0,...,7}{\node[dot] (b\k) at (\k,-1.6) {};}
\foreach \k in {0,...,6}{\pgfmathtruncatemacro{\kk}{\k+1}\draw[->] (b\k)--(b\kk);}
\node[anchor=west,font=\small] at (7.6,-1.6) {$\Lambda_{y^2}\,e_j$: length $2\ell$};
\foreach \k in {0,...,3}{\node[dot] (s\k) at (\k,-2.9) {};}
\foreach \k/\kk in {0/1,1/2,2/3}{\draw[->] (s\k)--(s\kk);}
\node[anchor=west,font=\small] at (7.6,-2.9) {$I_\ell\triangleright^q S$: length $\ell$, $\alpha^\ell=0$};
\end{tikzpicture}
\caption{Strings for $\ell=4$; each dot is a basis vector. Top: the projective $\Lambda_{y-c}e_j$, of dimension $\ell$; when $c\ne0$ the string closes up. Middle: an indecomposable projective of $\Lambda_{y^2}$. Bottom: the interval acting on a simple module $S$ of $\Lambda_{y^2}$. It has dimension $\ell$, while the indecomposable projectives have dimension $2\ell$, so it is not projective.}\label{fig:stringI}
\end{figure}
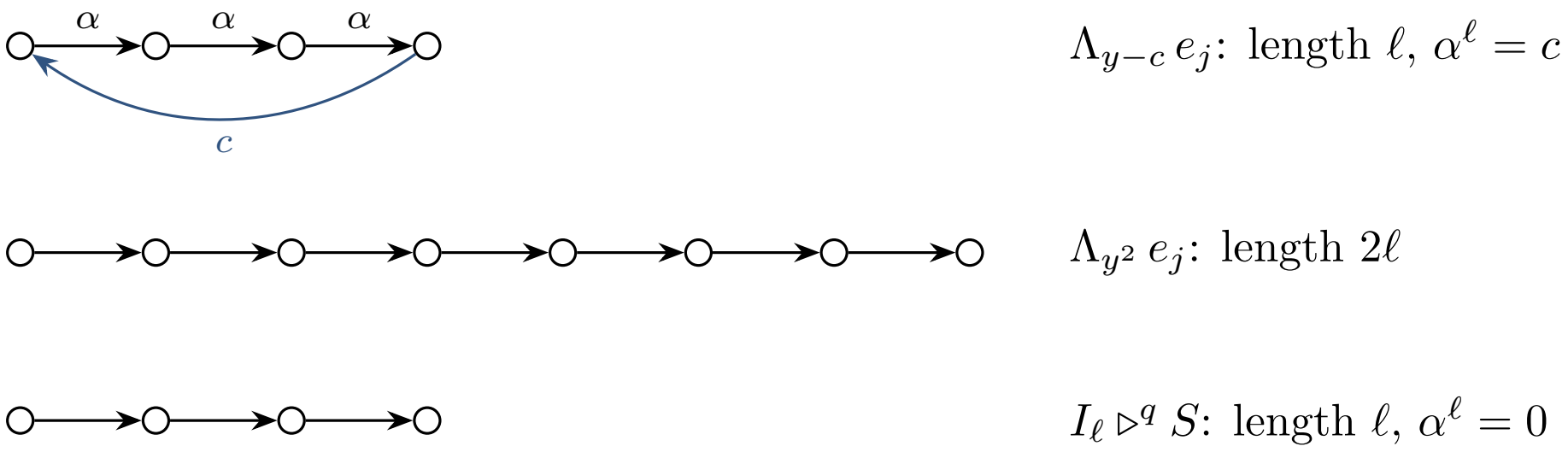

So acting by the interval forgets everything about $M$ except $\delta_M^\ell$ at each vertex, and then freely adds back the powers $\alpha^r$, $r<\ell$ (Figure~\ref{fig:stringI}). Projectivity of $I_\ell\triangleright^qM$ is therefore a question about $\mathcal Z$-modules, that is, about the operator $\delta^\ell$ alone, which on $\Lambda_p$-modules is a module over $\Bbbk[y]/(p)$.

\begin{theorem}\label{thm:exact}
Let $d\mid\ell$, and let $p$ be a nonconstant monic polynomial that splits over $\Bbbk$. The module category $\Lambda_p\text{-mod}$ over $\mathcal C$ is
\begin{enumerate}[label=(\alph*)]
\item exact if and only if $p$ has distinct roots, that is, $\Bbbk[y]/(p)$ is semisimple;
\item semisimple if and only if, in addition, $p(0)\ne0$.
\end{enumerate}
\end{theorem}

\begin{proof}
Since $\alpha^\ell$ is central, $\Lambda_p=\Bbbk C_d\otimes_{\mathcal Z}\mathcal Z/(p(\alpha^\ell))$, and $\mathcal Z/(p(\alpha^\ell))$ is a copy of $\Bbbk[y]/(p)$ at each vertex. So $\Lambda_p$ is free over $\mathcal Z/(p(\alpha^\ell))$.

(a) If $p$ has distinct roots, every module over $\mathcal Z/(p(\alpha^\ell))$ is a summand of a free one. Inducing, $I_\ell\triangleright^qM=\Bbbk C_d\otimes_{\mathcal Z}M$ is a summand of a free $\Lambda_p$-module. Conversely, suppose $(y-c)^2$ divides $p$, and take $M=\Lambda_{y-c}e_0$, on which $\delta_M^\ell=c$. A projective $\Lambda_p$-module is projective over $\mathcal Z/(p(\alpha^\ell))$, so its part where $\alpha^\ell$ has eigenvalue $c$ is free over the local ring $\Bbbk[y]/((y-c)^{m})$ with $m\ge2$, and $\alpha^\ell-c$ acts on it nonzero unless the part is zero. On $I_\ell\triangleright^qM\ne0$ it acts by $1\otimes(\delta_M^\ell-c)=0$. So $I_\ell\triangleright^qM$ is not projective.

(b) A semisimple module category is exact, so assume $p=\prod_c(y-c)$ with distinct roots; then $\Lambda_p=\prod_c\Lambda_{y-c}$. The factor $c=0$ is $\Bbbk C_d/\mathfrak m^\ell$, which has the nilpotent ideal $\mathfrak m\ne0$. For $c\ne0$, $\alpha$ is invertible in $\Lambda_{y-c}$, with inverse $c^{-1}\alpha^{\ell-1}$, so every arrow is invertible and restriction to vertex $0$ is a Morita equivalence onto the corner $e_0\Lambda_{y-c}e_0\cong\Bbbk[y]/(y^{\ell/d}-c)$, with $y\mapsto\alpha^de_0$. This is semisimple, because $\Bbbk$ contains a primitive $\ell$-th root of unity, so its characteristic does not divide $\ell/d$.
\end{proof}

So exactness of the action is semisimplicity of $\Bbbk[y]/(p)$, the algebra that records $\delta^\ell$, and the module category is semisimple when, in addition, $\alpha$ is invertible. For $p=y-c$ the module category is exact for every $c$, and semisimple exactly when $c\ne0$; for $p=y^m$ with $m\ge2$ it is not exact (Figure~\ref{fig:stringI}). The same argument with $c\ne0$ works for any length $N$ with $d\mid N$: every arrow of $\Bbbk C_d/(\alpha^N-c)$ is invertible, the paths $\alpha^ie_0$ from $0$ to $i$ give matrix units, and the algebra is $M_d\bigl(\Bbbk[y]/(y^{N/d}-c)\bigr)$, a product of $N/d$ matrix algebras of size $d$ if $\Bbbk$ is algebraically closed and $\operatorname{char}\Bbbk\nmid N/d$.

\begin{remark}
Kinser and Oswald ask whether the representation category of their quiver $\Gamma_T$ is semisimple when the scalars in their relations (4.35) are nonzero \cite[Question~4.41]{KO}. In their Case~2 each component is a $d$-cycle and the root of unity has order $ud$. Each application of their operator (4.39) advances by one arrow, so its $ud$-th power is a path of length $ud$. We read the relation $a^u=c$ in (4.35) as $(\alpha^de_i)^u=c\,e_i$ at each vertex $i$; this reading is an assumption. Under it, each component is $\Bbbk C_d/(\alpha^{ud}-c)$ with $c\ne0$, which is semisimple by the calculation above.
\end{remark}

To compare with the classification, take $n=\ell$ and put $\zeta_d=q^{\ell/d}$ and $\mathsf g_d=\sum_j\zeta_d^je_j$. Then $\Lambda_p$ is presented by $\mathsf g_d^d=1$, $\mathsf g_d\alpha=\zeta_d\alpha\mathsf g_d$ and $p(\alpha^\ell)=0$, and the Taft algebra coacts by
\[
\mathsf g_d\longmapsto K^{\ell/d}\otimes\mathsf g_d,\qquad \alpha\longmapsto\partial\otimes1+K\otimes\alpha .
\]
The second formula is the module rule, and it preserves $p(\alpha^\ell)=0$ because $(\partial\otimes1+K\otimes\alpha)^\ell=1\otimes\alpha^\ell$. For $p=y-c$ this is the algebra $\mathcal A(d,c)$ of \cite[\S8.1]{Mom}, and algebras with a generator whose $\ell$-th power is a scalar appear in the proof of \cite[Thm.~4.10]{EO}. Theorem~\ref{thm:exact} places them among all $p$: they are the case where $\Bbbk[y]/(p)$ is a single copy of $\Bbbk$.

The action on $\Lambda_p\text{-mod}$ has the identity as associator, because the canonical reassociation is a morphism (Proposition~\ref{prop:modulerule}). Sections~\ref{sec:associators}--\ref{sec:parameters} build actions in which it is not. The correction they need comes from the one term of the tensor rule that has not yet appeared: the mixed terms of $(\partial_\to+\partial_\uparrow)^\ell$, which cancel in \eqref{eq:qbinomial}.

\section{Mixed divided powers}\label{sec:divided}

The preceding sections used the vanishing of the interior coefficients $\binom\ell r_q$: in the ordinary power $(\partial_\to+\partial_\uparrow)^\ell$, all mixed terms cancel. Before specialization, the divided power $(\partial_\to+\partial_\uparrow)^\ell/[\ell]_z!$ still has mixed coefficients $1/([r]_z![\ell-r]_z!)$, and these have values at $z=q$. So the cancellation at the root of unity does not destroy the mixed information; it moves it into the divided powers. This section determines what survives at $q$ and shows that it measures exactly how the truncated exponential fails to respect the tensor rule.

For a formal parameter $z$ and operators with $\eta\xi=z\,\xi\eta$, the $z$-exponential $\sum_N u^N/[N]_z!$ is multiplicative: the exponential of $\xi+\eta$ is the exponential of $\xi$ times the exponential of $\eta$. The reason is the $z$-binomial theorem: dividing $(\xi+\eta)^N=\sum\binom Nr_z\xi^r\eta^{N-r}$ by $[N]_z!$ gives $\sum_{r+s=N}\xi^r\eta^s/([r]_z![s]_z!)$, which is the part of total degree $N$ in the product. At $z=q$ the factorials $[N]_q!$ vanish from $N=\ell$ on, so only the truncated exponential
\[
\operatorname{Exp}_\ell(u)=\sum_{r<\ell}\frac{u^r}{[r]_q!}
\]
survives, and it is no longer multiplicative.

The case $\ell=2$, $q=-1$, shows the mechanism. With $A=\partial_\to$ and $B=\partial_\uparrow$, $A^2=B^2=0$ and $BA=-AB$. Then $(1+A)(1+B)=1+A+B+AB$, while $\operatorname{Exp}_2(A+B)=1+A+B$, so
\[
(1+A)(1+B)=(1+AB)(1+A+B).
\]
The mixed paths $AB$ and $BA$ across a square cancel in $(A+B)^2$, but the ordered product of the two exponentials keeps $AB$. For general $\ell$, the surviving mixed terms are the divided power of degree $\ell$ with its two pure terms removed.

\subsection{Divided powers before specialization}

To divide by factorials and then set $z=q$, keep $z$ formal and invert only the $z$-integers below $\ell$, the ones that stay nonzero at $q$:
\[
R=\Bbbk\bigl[z,[1]_z^{-1},\dots,[\ell-1]_z^{-1}\bigr],\qquad
\Pi_z=R\langle\xi,\eta\rangle\big/\bigl(\eta\xi-z\,\xi\eta,\ \xi^\ell,\ \eta^\ell\bigr).
\]
The ordered monomials $\xi^r\eta^s$ with $r,s<\ell$ form a basis of $\Pi_z$, since $(\xi^r\eta^s)(\xi^u\eta^v)=z^{su}\xi^{r+u}\eta^{s+v}$ and the monomials with an exponent at least $\ell$ span an ideal. So $\Pi_z$ embeds in its extension to the field $\Bbbk(z)$, where every factorial is invertible.

\begin{definition}
The \emph{divided powers} of $\xi+\eta$ in $\Pi_z$ are
\[
S_N(z)=\sum_{\substack{r+s=N\\0\le r,s<\ell}}\frac{\xi^r\eta^s}{[r]_z!\,[s]_z!}.
\]
\end{definition}

Over $\Bbbk(z)$, $S_N(z)=(\xi+\eta)^N/[N]_z!$, since the terms with an exponent at least $\ell$ vanish in $\Pi_z$. Each coefficient $1/([r]_z![s]_z!)$ lies in $R$, so $S_N(z)$ is defined at $z=q$ even when $[N]_q!=0$. Multiplying the identities over $\Bbbk(z)$ and using the embedding gives the following.

\begin{proposition}\label{prop:divided}
In $\Pi_z$, $S_a(z)S_b(z)=\binom{a+b}a_{\!z}S_{a+b}(z)$ for all $a,b\ge0$, and $S_N(z)=(\xi+\eta)^N/[N]_z!$ for $N<\ell$.
\end{proposition}

\subsection{At the root of unity}

Evaluation $z\mapsto q$ is defined on $R$, and sends $\Pi_z$ to $\Pi_q=\Bbbk\langle\xi,\eta\rangle/(\eta\xi-q\xi\eta,\xi^\ell,\eta^\ell)$. In degree $\ell$ the pure terms $\xi^\ell$ and $\eta^\ell$ are zero, and
\[
S_\ell(q)=\sum_{r=1}^{\ell-1}\frac{\xi^r\eta^{\ell-r}}{[r]_q!\,[\ell-r]_q!}
\]
is the \emph{mixed divided power}. It is the part of $(\xi+\eta)^\ell/[\ell]_z!$ that has a value at $z=q$. For $\ell=2$ it is $\xi\eta$, the term $AB$ above.

\begin{proposition}\label{prop:excess}
In $\Pi_q$, for $0\le k\le\ell-1$,
\[
S_{\ell+k}(q)=S_\ell(q)\,\frac{(\xi+\eta)^k}{[k]_q!}=\frac{(\xi+\eta)^k}{[k]_q!}\,S_\ell(q).
\]
Moreover $S_\ell(q)^2=0$, and $S_\ell(q)$ commutes with $\xi+\eta$.
\end{proposition}

\begin{proof}
For $k<\ell$, $\binom{\ell+k}k_z=\prod_{i=1}^k(1-z^{\ell+i})/(1-z^i)$ is $1$ at $z=q$, because $q^\ell=1$. Proposition~\ref{prop:divided} with $(a,b)=(\ell,k)$ and $(k,\ell)$ gives the two expressions, and $k=1$ gives commutation with $\xi+\eta$. Finally $S_\ell S_\ell=\binom{2\ell}\ell_zS_{2\ell}$ and $S_{2\ell}=0$, since an ordered monomial of degree $2\ell$ has an exponent at least $\ell$.
\end{proof}

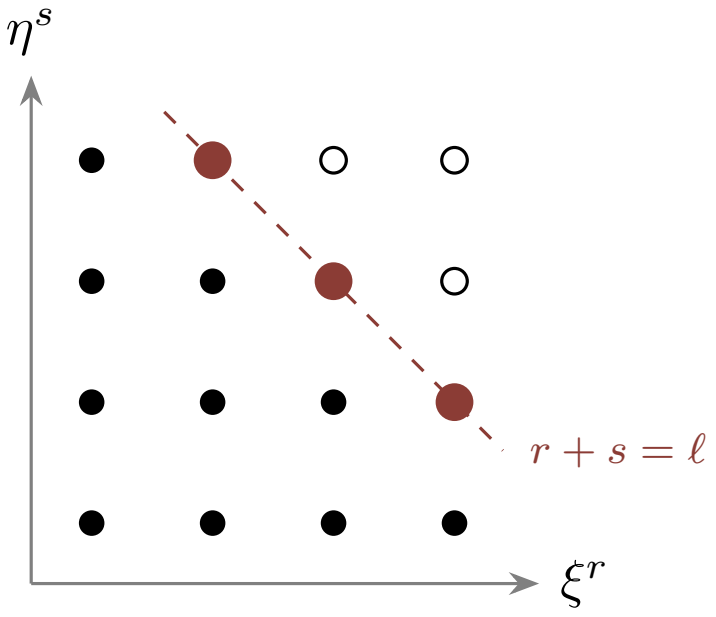
\begin{figure}[htbp]\centering
\begin{tikzpicture}[graph,x=.8cm,y=.8cm]
\foreach \r in {0,...,3}{\foreach \s in {0,...,3}{
  \pgfmathtruncatemacro{\t}{\r+\s}
  \ifnum\t<4 \node[circle,fill,inner sep=1.7pt] at (\r,\s) {};\fi
  \ifnum\t=4 \node[circle,fill=chainA,draw=chainA,inner sep=2.3pt] at (\r,\s) {};\fi
  \ifnum\t>4 \node[circle,draw,fill=white,inner sep=1.7pt] at (\r,\s) {};\fi}}
\draw[chainA,dashed] (.6,3.4)--(3.4,.6);
\draw[->,gray] (-.5,-.5)--(3.7,-.5) node[right,black] {$\xi^r$};
\draw[->,gray] (-.5,-.5)--(-.5,3.7) node[above,black] {$\eta^s$};
\node[chainA,font=\scriptsize,anchor=west] at (3.45,.6) {$r+s=\ell$};
\end{tikzpicture}
\caption{The weighted monomials $\xi^r\eta^s/([r]_q![s]_q!)$, $r,s<\ell$, of $\operatorname{Exp}_\ell(\xi)\operatorname{Exp}_\ell(\eta)$, drawn for $\ell=4$. The black points ($r+s<\ell$) sum to $\operatorname{Exp}_\ell(\xi+\eta)$. The red points on the antidiagonal sum to $S_\ell(q)$. The open points ($r+s>\ell$) sum to $S_\ell(q)$ times the lower terms of $\operatorname{Exp}_\ell(\xi+\eta)$.}\label{fig:lattice}
\end{figure}

So every divided power of degree at least $\ell$ factors through the single element $S_\ell(q)$, and this gives the comparison of exponentials (Figure~\ref{fig:lattice}).

\begin{theorem}\label{thm:exp-defect}
In $\Pi_q$,
\[
\operatorname{Exp}_\ell(\xi)\,\operatorname{Exp}_\ell(\eta)=\bigl(1+S_\ell(q)\bigr)\operatorname{Exp}_\ell(\xi+\eta)=\operatorname{Exp}_\ell(\xi+\eta)\bigl(1+S_\ell(q)\bigr).
\]
\end{theorem}

\begin{proof}
The left side is $\sum_{r,s<\ell}\xi^r\eta^s/([r]_q![s]_q!)=\sum_NS_N(q)$. The terms with $N<\ell$ give $\operatorname{Exp}_\ell(\xi+\eta)$ by Proposition~\ref{prop:divided}, and the terms with $N=\ell+k$ give $S_\ell(q)\operatorname{Exp}_\ell(\xi+\eta)$ by Proposition~\ref{prop:excess}. The factor may go on either side because $S_\ell(q)$ commutes with $\xi+\eta$.
\end{proof}

Since $S_\ell(q)^2=0$, the factor $1+S_\ell(q)$ is invertible with inverse $1-S_\ell(q)$. For $\ell=3$, $S_3(q)=(\xi^2\eta+\xi\eta^2)/(1+q)$.

\subsection{On tensor products}

For $\ell$-complexes $V,W$, the horizontal and vertical steps $\xi=\partial_V\otimes1$ and $\eta=K_V\otimes\partial_W$ on $V\otimes^qW$ satisfy the relations of $\Pi_q$ (Section~\ref{sec:twist}). So $\Pi_q$ acts, and
\[
S_\ell(q)_{V,W}=\sum_{r=1}^{\ell-1}\frac{\partial_V^rK_V^{\ell-r}\otimes\partial_W^{\ell-r}}{[r]_q!\,[\ell-r]_q!}\ \in\End_\Bbbk(V\otimes^qW).
\]
It raises height by $\ell$, commutes with $\partial_{V\otimes^qW}=\xi+\eta$, and is natural in $V$ and $W$, because morphisms of $\mathcal C$ commute with $\partial$ and preserve heights. For three factors, the two ways of splitting off mixed divided powers agree.

\begin{proposition}\label{prop:S-cocycle}
For $\ell$-complexes $V_1,V_2,V_3$, writing $S$ for $S_\ell(q)$,
\[
S_{V_1\otimes V_2,V_3}+S_{V_1,V_2}\otimes1=S_{V_1,V_2\otimes V_3}+1\otimes S_{V_2,V_3},
\]
\[
S_{V_1\otimes V_2,V_3}\,(S_{V_1,V_2}\otimes1)=S_{V_1,V_2\otimes V_3}\,(1\otimes S_{V_2,V_3}),
\]
and in each product the two factors commute.
\end{proposition}

\begin{proof}
Work in the algebra
\[
\Pi_q^{(3)}=\Bbbk\langle\xi_1,\xi_2,\xi_3\rangle\big/\bigl(\xi_j\xi_i-q\,\xi_i\xi_j\ (i<j),\ \xi_1^\ell,\ \xi_2^\ell,\ \xi_3^\ell\bigr),
\]
which is graded by total degree because its relations are homogeneous. By the $q$-binomial theorem $(\xi_1+\xi_2)^\ell=\xi_1^\ell+\xi_2^\ell=0$, and likewise for $\xi_2+\xi_3$, so the pairs $(\xi_1,\xi_2)$, $(\xi_1+\xi_2,\xi_3)$, $(\xi_2,\xi_3)$ and $(\xi_1,\xi_2+\xi_3)$ satisfy the relations of $\Pi_q$. Write $S_{12}$, $S_{(12)3}$, $S_{23}$ and $S_{1(23)}$ for their mixed divided powers. A mixed divided power of two of the $\xi_i$ has degree $\ell$ in them, so it commutes with the third because $q^\ell=1$, and with the sum of the two by Proposition~\ref{prop:excess}. Applying Theorem~\ref{thm:exp-defect} twice, grouping $\xi_1,\xi_2$ first or $\xi_2,\xi_3$ first,
\[
\begin{aligned}
\operatorname{Exp}_\ell(\xi_1)\operatorname{Exp}_\ell(\xi_2)\operatorname{Exp}_\ell(\xi_3)
&=(1+S_{(12)3})(1+S_{12})\operatorname{Exp}_\ell(\xi_1+\xi_2+\xi_3)\\
&=(1+S_{1(23)})(1+S_{23})\operatorname{Exp}_\ell(\xi_1+\xi_2+\xi_3).
\end{aligned}
\]
Cancel the invertible exponential. Both sides have parts only in degrees $0$, $\ell$ and $2\ell$, so $S_{(12)3}+S_{12}=S_{1(23)}+S_{23}$ and $S_{(12)3}S_{12}=S_{1(23)}S_{23}$ in $\Pi_q^{(3)}$. Now map $\Pi_q^{(3)}$ to operators on $V_1\otimes^qV_2\otimes^qV_3$ by $\xi_1\mapsto\partial_{V_1}\otimes1\otimes1$, $\xi_2\mapsto K_{V_1}\otimes\partial_{V_2}\otimes1$ and $\xi_3\mapsto K_{V_1}\otimes K_{V_2}\otimes\partial_{V_3}$. These satisfy the relations, and the four mixed divided powers go to $S_{V_1,V_2}\otimes1$, $S_{V_1\otimes V_2,V_3}$, $K_{V_1}^\ell\otimes S_{V_2,V_3}=1\otimes S_{V_2,V_3}$ and $S_{V_1,V_2\otimes V_3}$.
\end{proof}

When $n=\ell$, heights are read mod $\ell$, so $S_\ell(q)_{V,W}$ preserves heights and is an endomorphism of $V\otimes^qW$ in $\mathcal C$. The two identities are then exactly the coherence conditions for a monoidal structure on the identity functor.

\begin{corollary}\label{cor:twist}
Let $n=\ell$. For every $\lambda\in\Bbbk$, the maps $1-\lambda\,S_\ell(q)_{V,W}$ make the identity functor of $\mathcal C$ a monoidal functor. Different values of $\lambda$ give non-isomorphic monoidal structures.
\end{corollary}

\begin{proof}
The coherence condition compares $(1-\lambda S_{V_1\otimes V_2,V_3})(1-\lambda S_{V_1,V_2}\otimes1)$ with $(1-\lambda S_{V_1,V_2\otimes V_3})(1-\lambda\,1\otimes S_{V_2,V_3})$, which agree by Proposition~\ref{prop:S-cocycle}. The unit conditions hold because $S_{V,W}=0$ when $V$ or $W$ is $\Bbbk_0$. A monoidal isomorphism between the structures for $\lambda$ and $\lambda'$ is a natural automorphism of the identity, that is, a central unit of $\Bbbk C_\ell/\mathfrak m^\ell$. Central elements commute with the idempotents, so they are combinations of closed paths of length less than $\ell$, which are the idempotents, and commuting with the arrows makes them a scalar $c$. Compatibility reads $c^2(1-\lambda'S)=c(1-\lambda S)$; on $\Bbbk_0\otimes\Bbbk_0$ this gives $c=1$, and then $\lambda S=\lambda'S$. Finally $S\ne0$: on $I_\ell\otimes^qI_\ell$ it sends $\mathsf u_0\otimes\mathsf u_0$ to $\sum_r\mathsf u_r\otimes\mathsf u_{\ell-r}/([r]_q![\ell-r]_q!)\ne0$.
\end{proof}

These are twists already known. In terms of the Taft algebra of Remark~\ref{rem:taft}, $S_\ell(q)$ is the action of $\sum_r\partial^rK^{\ell-r}\otimes\partial^{\ell-r}/([r]_q![\ell-r]_q!)$, the bosonization of Mombelli's rank-one twist \cite[(3.8), (3.10)]{Mom13}, and for $\ell=2$ the element $\partial K\otimes\partial$ gives Davydov's twists of Sweedler's algebra \cite{Dav}. Faitg, Gainutdinov and Schweigert find the Davydov--Yetter cocycle $-\sum_i x^i\otimes x^{\ell-i}g^i/([i]_q![\ell-i]_q!)$ in their convention $gx=qxg$, $\Delta(x)=1\otimes x+x\otimes g$ \cite[Prop.~6.5]{FGS}; under the translation of Remark~\ref{rem:taft} it is $-S_\ell(q)$, and over $\mathbb C$ its class spans $H^2_{\mathrm{DY}}$. What is new here is where $S_\ell(q)$ comes from: it is the failure of the truncated exponential to be multiplicative.

For every $n$, $S_\ell(q)$ is not an infinitesimal coboundary. A natural endomorphism of the forgetful functor $\mathcal C\to\mathbf{Vect}_\Bbbk$ is the action of an element $c$ of the Hopf algebra whose modules form $\mathcal C$, and its coboundary is the action of $\Delta(c)-c\otimes1-1\otimes c$. Graded by the number of factors $\partial$, this has degree less than $\ell$, because $\partial^\ell=0$ and $\Delta$ preserves the degree, while $S_\ell(q)$ has degree exactly $\ell$.

For $n>\ell$, $S_\ell(q)_{V,W}$ raises heights by $\ell\not\equiv0$ mod $n$, so $\lambda S_\ell(q)$ is no longer a morphism. The constructions of Sections~\ref{sec:associators}--\ref{sec:action} replace the scalar $\lambda$ by a family of morphisms $\lambda_P\colon P\to T^\ell P$ on the category being acted on, whose shift by $\ell$ compensates the shift of $S_\ell(q)$. The resulting associativity correction is $1-S_\ell(q)\otimes\lambda$, and its coherence follows from Proposition~\ref{prop:S-cocycle}.

\section{Extensions of the identity and power relations}\label{sec:associators}

Section~\ref{sec:divided} ended with a scalar $\lambda$ that has to become a family of morphisms $\lambda_P\colon P\to T^\ell P$. For that to make sense, the category being acted on needs a shift $T$ to stand in for heights. In Section~\ref{sec:poly} the categories acted on consist of graded spaces $M$ with an operator $\delta_M$, and the action is the explicit formula $\delta_{V\triangleright^qM}=\partial_V\otimes1+K_V\otimes\delta_M$. An abelian category $\mathcal A$ comes with neither heights nor an operator. To find what it must carry instead, we look at what the smallest objects of $\mathcal C$ act by. Every $\ell$-complex has a filtration whose quotients are the simple objects $\Bbbk_a=\Bbbk_1^{\otimes^qa}$, and the simplest nonsplit extension is the interval
\[
0\longrightarrow\Bbbk_1\longrightarrow I_2\longrightarrow\Bbbk_0\longrightarrow0 .
\]
So an action provides an autoequivalence $T=\Bbbk_1\triangleright-$, which is the shift, and an extension $0\to T\to E\to\mathrm{Id}\to0$ with $E=I_2\triangleright-$. This section takes $T$ and $E$ as its data. We shall see that $E$ carries a derivation of the kind found in Section~\ref{sec:skew}, now on morphisms of $\mathcal A$, and that $\lambda$ stands in for the $\ell$-th power of the operator this derivation defines. Section~\ref{sec:action} then reconstructs the whole action from $T$, $E$ and $\lambda$.

Throughout, $q\in\Bbbk$ has order $\ell>1$, $\ell\mid n$, and $\mathcal C$ is the category of finite-dimensional $\ell$-complexes in $\Rep(C_n)$ with the product $\otimes^q$. No further assumption on $\Bbbk$ is needed in this section and the next.

\subsection{The interval acting on a representation of a cycle}

\begin{figure}[htbp]\centering
\begin{tikzpicture}[graph,x=2.5cm,y=1.45cm]
\node (b0) at (0,0) {$\mathsf u_0\otimes M_{r-1}$};
\node (b1) at (1,0) {$\mathsf u_0\otimes M_{r}$};
\node (b2) at (2,0) {$\mathsf u_0\otimes M_{r+1}$};
\node (t0) at (1,1) {$\mathsf u_1\otimes M_{r-1}$};
\node (t1) at (2,1) {$\mathsf u_1\otimes M_{r}$};
\node (t2) at (3,1) {$\mathsf u_1\otimes M_{r+1}$};
\node (bl) at (-.65,0) {$\cdots$}; \node (br) at (2.65,0) {$\cdots$};
\node (tl) at (.35,1) {$\cdots$}; \node (tr) at (3.65,1) {$\cdots$};
\draw[->] (bl)--(b0); \draw[->] (b2)--(br); \draw[->] (tl)--(t0); \draw[->] (t2)--(tr);
\draw[->] (b0)--node[below]{$\delta_M$}(b1);
\draw[->] (b1)--node[below]{$\delta_M$}(b2);
\draw[->] (t0)--node[above]{$q\delta_M$}(t1);
\draw[->] (t1)--node[above]{$q\delta_M$}(t2);
\draw[->,chainB] (b0)--node[above left,pos=.5,inner sep=1pt]{$1$}(t0);
\draw[->,chainB] (b1)--node[above left,pos=.5,inner sep=1pt]{$1$}(t1);
\draw[->,chainB] (b2)--node[above left,pos=.5,inner sep=1pt]{$1$}(t2);
\foreach \x/\h in {0/r-1,1/r,2/r+1,3/r+2}{\node[font=\scriptsize,gray] at (\x,-.55) {$\h$};}
\node[font=\scriptsize,gray,anchor=east] at (-.35,-.55) {height};
\end{tikzpicture}
\caption{The representation $I_2\triangleright^qM$, with each summand placed at its height. Each parallelogram is a designated square. Along the bottom and then up, the weight is $\delta_M$; up and then along the top, it is $q\delta_M$. The top row is the subrepresentation $TM$ and the bottom row is the quotient $M$.}\label{fig:strip}
\end{figure}
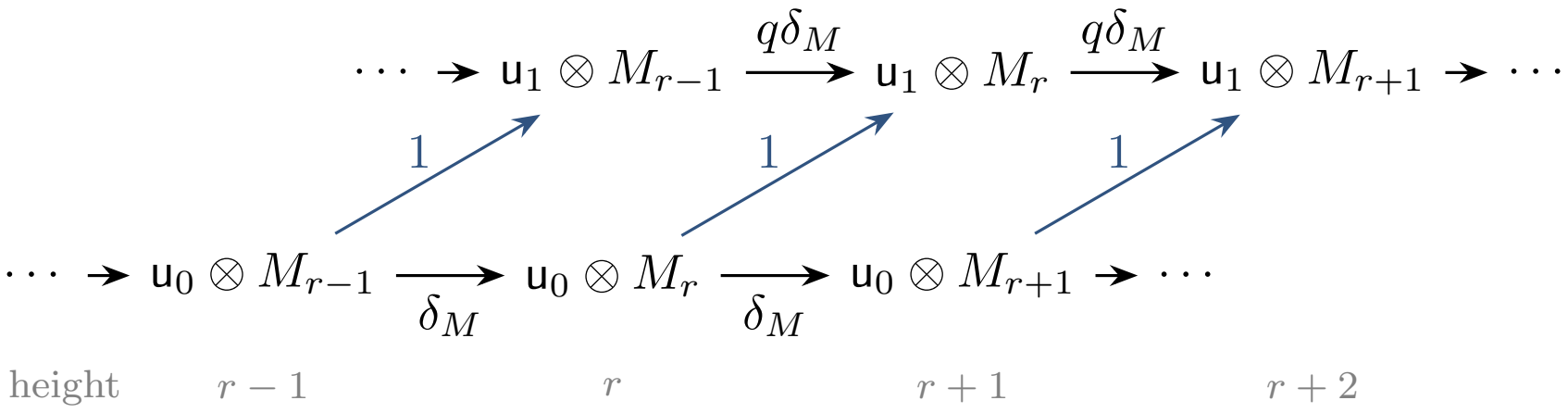

Let $d\mid n$ and $M\in\Rep(C_d)$. The representation $I_2\triangleright^qM$ is the sum of $\mathsf u_0\otimes M$ and $\mathsf u_1\otimes M$, with
\[
\delta(\mathsf u_0\otimes\mathsf m)=\mathsf u_1\otimes\mathsf m+\mathsf u_0\otimes\delta_M\mathsf m,\qquad
\delta(\mathsf u_1\otimes\mathsf m)=q\,\mathsf u_1\otimes\delta_M\mathsf m .
\]
Figure~\ref{fig:strip} draws it: it is the box product of the arrow $\mathsf u_0\to\mathsf u_1$ with $M$, weighted as in Figure~\ref{fig:weighted}.

The top row $\mathsf u_1\otimes M$ is a subrepresentation, isomorphic to $TM=\Bbbk_1\triangleright^qM$, which is $M$ with heights raised by one and operator $q\delta_M$. The bottom row is the quotient $M$. Writing $E(M)=TM\oplus M$ as graded spaces,
\[
\delta_{E(M)}=\begin{bmatrix}q\,\delta_M&1\\0&\delta_M\end{bmatrix}.
\]
For $d\mid\ell$ in the path algebra of $C_d$, with $\alpha$ acting by $\delta_M$, an element $x$ acts on $E(M)$ by $\begin{bmatrix}\tau(x)&D_q(x)\\0&x\end{bmatrix}$, where $\tau$ and $D_q$ are the automorphism and twisted derivation of Theorem~\ref{thm:cycle-criterion}, normalized by $D_q(\alpha)=1$. This is an algebra map because $D_q$ is a $\tau$-derivation, and it sends $\alpha$ to the matrix above because $\tau(\alpha)=q\alpha$.

Two more facts come from $\mathcal C$. First, $\Bbbk_1^{\otimes^qn}=\Bbbk_0$, so $T^n\cong\mathrm{Id}$. Second, the isomorphism $I_2\otimes^q\Bbbk_1\cong\Bbbk_1\otimes^qI_2$ sending $\mathsf u_0\otimes1\mapsto1\otimes\mathsf u_0$ and $\mathsf u_1\otimes1\mapsto q\,(1\otimes\mathsf u_1)$ acts as an isomorphism $\kappa\colon ET\cong TE$, which is $q$ on the subobject and $1$ on the quotient.

\subsection{Sections and their defect}

The list below abstracts these data. (D1) records $T$ and its period, and (D3) records $E$ together with $\kappa$. Over graded spaces, $\mathsf m\mapsto\mathsf u_0\otimes\mathsf m$ splits $E(M)\to M$ as a map of spaces. In $\mathcal A$, splittings by morphisms exist on projective objects, and (D2), (D4) choose them there.

Let $\mathcal A$ be a $\Bbbk$-linear abelian category, and fix the following.
\begin{enumerate}[label=(D\arabic*)]
\item An exact $\Bbbk$-linear autoequivalence $T$ of $\mathcal A$ with an isomorphism $\varpi\colon T^n\Rightarrow\mathrm{Id}$ satisfying $\varpi T=T\varpi$. We use $\varpi$ to read exponents of $T$ modulo $n$ and suppress it from the notation.
\item A full additive $T$-stable subcategory $\mathcal P$ of projectives, with chosen finite direct sums and copowers $U\otimes P$ ($U$ a finite-dimensional space), such that every object of $\mathcal A$ is a quotient of an object of $\mathcal P$.
\item A short exact sequence of exact $\Bbbk$-linear functors $0\to T\xrightarrow{\iota}E\xrightarrow{\rho}\mathrm{Id}\to0$, with an isomorphism $\kappa\colon ET\Rightarrow TE$ such that
\[
\kappa\,\iota_T=q\,T(\iota),\qquad T(\rho)\,\kappa=\rho_T,\qquad \varpi_E\,\kappa^{(n)}=E(\varpi),
\]
where $\kappa^{(n)}\colon ET^n\Rightarrow T^nE$ is the composite of $n$ copies of $\kappa$.
\item Sections $\gamma_P\colon P\to EP$ of $\rho_P$ for $P\in\mathcal P$, compatible with the chosen sums and copowers, and \emph{equivariant}: $\kappa_P\gamma_{TP}=T(\gamma_P)$.
\end{enumerate}
Section~\ref{sec:parameters} verifies these for modules over a truncated cycle algebra.

\begin{figure}[htbp]\centering
\begin{tikzcd}[column sep=large,row sep=3.2em]
0\arrow[r]&TP\arrow[r,"\iota_P"]\arrow[d,"T(f)"']&EP\arrow[r,"\rho_P"]\arrow[d,"E(f)"]&P\arrow[r]\arrow[l,bend right=35,dashed,"\gamma_P"']\arrow[d,"f"]&0\\
0\arrow[r]&TQ\arrow[r,"\iota_Q"']&EQ\arrow[r,"\rho_Q"']&Q\arrow[r]\arrow[l,bend left=50,dashed,"\gamma_Q" below]&0
\end{tikzcd}
\caption{The solid diagram commutes. The two paths from $P$ to $EQ$ through the dashed sections differ by a map that $\rho_Q$ kills, namely $\iota_QD(f)$.}\label{fig:defect}
\end{figure}
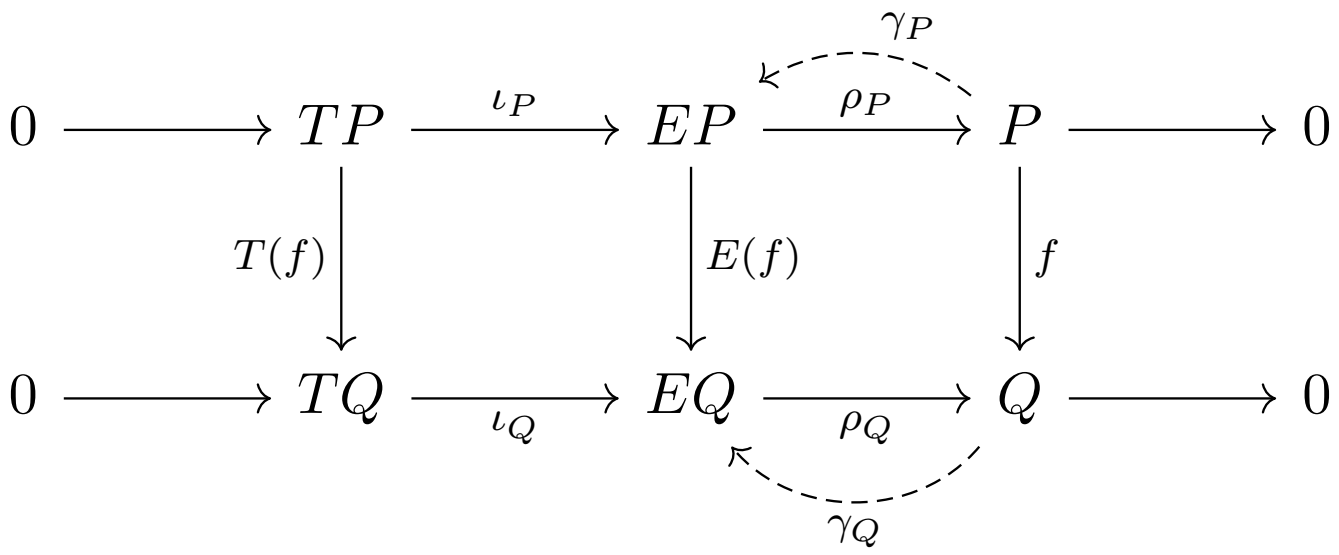

The sections need not be natural. For $f\colon P\to Q$ in $\mathcal P$, the map $E(f)\gamma_P-\gamma_Qf$ is killed by $\rho_Q$, so it factors uniquely through $\iota_Q$:
\[
E(f)\,\gamma_P-\gamma_Q\,f=\iota_Q\,D(f),\qquad D(f)\colon P\to TQ
\]
(Figure~\ref{fig:defect}). The same formula defines $D(f)$ for $f\colon P\to T^jQ$, since $T^jQ\in\mathcal P$. So $D$ raises the exponent of $T$ in the target by one.

In the model case $P=\Lambda$, the section $\gamma_\Lambda(x)=(D_q(x),x)$ is a module map by the twisted Leibniz rule. For right multiplication $f$ by $\mathsf c\in\Lambda$, the defect is $D(f)(x)=-\tau(x)D_q(\mathsf c)$. So, up to sign, the defect of the sections is the twisted derivation of Section~\ref{sec:skew}. The next lemma records its general properties.

\begin{lemma}\label{lem:D}
For composable $f\colon P\to Q$ and $g\colon Q\to Q'$ in $\mathcal P$,
\[
D(gf)=D(g)\,f+T(g)\,D(f),\qquad D(Tf)=q^{-1}\,T(Df),\qquad D(\varpi_P)=0 .
\]
\end{lemma}

\begin{proof}
For the first identity, write
\[
E(g)E(f)\gamma_P-\gamma_{Q'}gf=E(g)\bigl(E(f)\gamma_P-\gamma_Qf\bigr)+\bigl(E(g)\gamma_Q-\gamma_{Q'}g\bigr)f,
\]
use $E(g)\iota_Q=\iota_{Q'}T(g)$, and cancel the monomorphism $\iota_{Q'}$. For the second, apply $\kappa_Q$ to $\iota_{TQ}D(Tf)=E(Tf)\gamma_{TP}-\gamma_{TQ}T(f)$. By naturality of $\kappa$ and equivariance, the right side becomes $T(\iota_Q)T(Df)$, and by (D3) the left side becomes $q\,T(\iota_Q)D(Tf)$. For the third, iterating equivariance gives $\kappa^{(n)}_P\gamma_{T^nP}=T^n(\gamma_P)$, so $E(\varpi_P)\gamma_{T^nP}=\gamma_P\varpi_P$ by (D3) and naturality of $\varpi$.
\end{proof}

If the sections were natural, $D$ would vanish and $E$ would split as $T\oplus\mathrm{Id}$. In general $D$ measures how far the sections are from natural. The next step makes this measure a commutator.

\subsection{The adjoined operator}

The maps $\iota_P$ and $\gamma_P$ identify $EP$ with $TP\oplus P$, and then
\[
E(f)=\begin{bmatrix}T(f)&D(f)\\0&f\end{bmatrix}.
\]
If there were morphisms $X_P\colon P\to TP$ with $X_Qf-T(f)X_P=D(f)$, this matrix would be the diagonal matrix of $T(f)$ and $f$ conjugated by $\begin{bmatrix}1&X\\0&1\end{bmatrix}$:
\[
\begin{bmatrix}1&X_Q\\0&1\end{bmatrix}\begin{bmatrix}T(f)&0\\0&f\end{bmatrix}\begin{bmatrix}1&-X_P\\0&1\end{bmatrix}=\begin{bmatrix}T(f)&X_Qf-T(f)X_P\\0&f\end{bmatrix}.
\]
Over graded spaces the operator $\delta_M$ plays this part. In $\mathcal A$ we adjoin it.

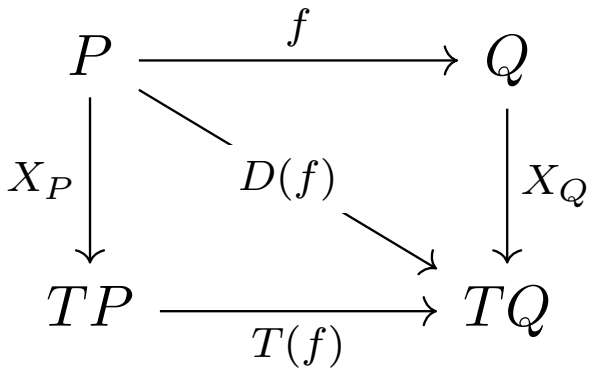
\begin{figure}[htbp]\centering
\begin{tikzcd}[column sep=huge,row sep=large]
P\arrow[r,"f"]\arrow[d,"X_P"']\arrow[dr,"D(f)" description]&Q\arrow[d,"X_Q"]\\
TP\arrow[r,"T(f)"']&TQ
\end{tikzcd}
\caption{The relation \eqref{eq:ore}: the square commutes up to the diagonal $D(f)$. When $D=0$, $X$ is a natural transformation $\mathrm{Id}\Rightarrow T$.}\label{fig:ore}
\end{figure}

Let $\mathcal P[X]$ be the category obtained from $\mathcal P$ by adjoining arrows $X_P\colon P\to TP$, compatible with the chosen sums and copowers, subject to
\begin{equation}\label{eq:ore}
X_Q\,f=T(f)\,X_P+D(f)\qquad(f\colon P\to Q)
\end{equation}
(Figure~\ref{fig:ore}). Compatibility with sums is consistent with \eqref{eq:ore}, because by (D4) $D$ vanishes on the structure maps of the chosen sums and copowers.

Every morphism $P\to Q$ of $\mathcal P[X]$ has a unique normal form $\sum_{r\ge0}g_rX_P^r$ with $g_r\colon T^rP\to Q$, where $X_P^r=X_{T^{r-1}P}\cdots X_P$. The relation \eqref{eq:ore} moves every $X$ to the right, which gives existence. For uniqueness, fix $P$ and send each object $Q$ to the space $\bigoplus_{r\ge0}\Hom(T^rP,Q)$, a morphism $f$ of $\mathcal P$ to composition with $f$, and $X_Q$ to the map that sends $g\colon T^rP\to Q$ to $D(g)\colon T^rP\to TQ$ in place $r$ plus $T(g)\colon T^{r+1}P\to TQ$ in place $r+1$. By Lemma~\ref{lem:D}, both $X_{Q'}f$ and $T(f)X_Q+D(f)$ send $g$ to $D(f)g+T(f)D(g)+T(f)T(g)$, so \eqref{eq:ore} holds. Since $D$ vanishes on the structure maps of the chosen sums and copowers, this is a functor on $\mathcal P[X]$. Since $D(1)=0$, $X_P^r$ sends $1_P$ to $1_{T^rP}$ in place $r$, so $\sum_rg_rX_P^r$ sends $1_P$ to $(g_r)_r$. Hence the normal form is unique, and $\mathcal P$ embeds faithfully in $\mathcal P[X]$. The functor $T$ extends by $T(X_P)=qX_{TP}$, which respects \eqref{eq:ore} by the second identity of Lemma~\ref{lem:D}.

\begin{lemma}\label{lem:ore-power}
In $\mathcal P[X]$, for $f\colon P\to Q$ and $N\ge0$,
\[
X_Q^N f=\sum_{r+s=N}\binom Nr_{\!q}D^r(T^sf)\,X_P^s .
\]
In particular $X_Q^\ell f=T^\ell(f)\,X_P^\ell+D^\ell(f)$.
\end{lemma}

\begin{proof}
Induction on $N$. Moving one more $X$ past $D^r(T^sf)$ by \eqref{eq:ore} gives $T(D^rT^sf)X^{s+1}+D^{r+1}(T^sf)X^s$, and $T(D^rT^sf)=q^rD^r(T^{s+1}f)$ by Lemma~\ref{lem:D}. The coefficients then satisfy $\binom{N+1}r_q=\binom N{r-1}_q+q^r\binom Nr_q$. At $N=\ell$ the interior coefficients vanish.
\end{proof}

So $D^\ell(f)=X_Q^\ell f-T^\ell(f)X_P^\ell$: $D^\ell$ is the $T^\ell$-twisted commutator with $X^\ell$.

\subsection{Power relations}

Section~\ref{sec:action} compares acting by $V$ and then by $W$ with acting by $V\otimes^qW$. The comparison involves $X^\ell$ (Figure~\ref{fig:lattice}), which is not a morphism of $\mathcal A$. A power relation is a morphism of $\mathcal A$ that is allowed to stand in for $X^\ell$. Since $X_Q^\ell f-T^\ell(f)X_P^\ell=D^\ell(f)$ (Lemma~\ref{lem:ore-power}), anything that stands in for $X^\ell$ must satisfy the same equation; this is (P1). Conditions (P2) and (P3) are the remaining compatibilities of $X^\ell$ with the shift and with the derivation. The model is Section~\ref{sec:poly}, where the interval $I_\ell$ acts on $M$ through $\delta_M^\ell$ (Lemma~\ref{lem:induction}) and $\Lambda_p\text{-mod}$ imposes $p(\delta^\ell)=0$.

\begin{definition}
A \emph{power relation} is a family $\lambda_P\colon P\to T^\ell P$, $P\in\mathcal P$, compatible with the chosen sums and copowers, such that
\begin{enumerate}[label=(P\arabic*)]
\item $D^\ell(f)=\lambda_Q\,f-T^\ell(f)\,\lambda_P$ for every $f\colon P\to Q$;
\item $T(\lambda_P)=\lambda_{TP}$;
\item $D(\lambda_P)=0$.
\end{enumerate}
\end{definition}

Condition (P1) says that $D^\ell$ is the twisted commutator with $\lambda$, just as it is the twisted commutator with $X^\ell$. Conditions (P2) and (P3) say that $\lambda$ commutes with the shift and is constant for the derivation, as $X^\ell$ is.

The simplest example recovers Section~\ref{sec:divided}. Let $\mathcal A=\mathbf{Vect}_\Bbbk$ with $T=\mathrm{Id}$, the split extension $E=\mathrm{Id}\oplus\mathrm{Id}$, $\kappa=\begin{bmatrix}q&0\\0&1\end{bmatrix}$ and the sections into the second summand. Then $D=0$, and a power relation is a scalar $\lambda\in\Bbbk$. The action constructed in Section~\ref{sec:action} sends $V$ to its underlying space, with associativity correction $1-\lambda\,S_\ell(q)$. For $n=\ell$ this is the twist of Corollary~\ref{cor:twist}. For $n>\ell$ it is still defined, because $T=\mathrm{Id}$ absorbs the shift by $\ell$. For the truncated cycle algebras of Section~\ref{sec:parameters}, right multiplication by $\alpha^\ell$ is a power relation, and there $D\ne0$.

\begin{theorem}\label{thm:ore-relation}
For a family $\lambda_P\colon P\to T^\ell P$ compatible with the chosen sums and copowers, conditions (P1)--(P3) hold if and only if the quotient of $\mathcal P[X]$ by the relations $X_P^\ell=\lambda_P$ has unique normal forms $\sum_{r<\ell}g_rX_P^r$. In that case $\mathcal P$ embeds faithfully in the quotient as the morphisms of order zero, and $T$ descends to the quotient.
\end{theorem}

\begin{proof}
Put $L_P=X_P^\ell-\lambda_P$. By Lemma~\ref{lem:ore-power},
\[
L_Qf-T^\ell(f)L_P=D^\ell(f)-\lambda_Qf+T^\ell(f)\lambda_P,
\]
and by \eqref{eq:ore},
\[
X_{T^\ell P}L_P-L_{TP}X_P=\bigl(\lambda_{TP}-T(\lambda_P)\bigr)X_P-D(\lambda_P).
\]
If (P1)--(P3) hold, both right sides vanish. Then $L$ can be moved past every generator, so the ideal generated by the $L_P$ consists of the morphisms $uL_P$. Since $L_P$ has leading term $X_P^\ell$, division by it leaves a unique remainder of order less than $\ell$. Conversely, both right sides have order at most one and lie in the ideal, so uniqueness of normal forms forces them to vanish, which is (P1)--(P3). Under (P2), $T(L_P)=q^\ell L_{TP}=L_{TP}$, so $T$ descends.
\end{proof}

The quotient of $\mathcal P[X]$ by $X^\ell=\lambda$ is the setting for the rest of the construction. The arrow $X$ has order $\ell$ up to $\lambda$ there, and $\mathcal P$ is still a faithful subcategory.

\section{Mixed associators and changes of sections}\label{sec:action}

In Section~\ref{sec:associators}, the interval acts on a morphism by the conjugate of $\operatorname{diag}(T(f),f)$ by $1+\partial\otimes X$. For a general $\ell$-complex $V$ the conjugating element is the truncated exponential of $\partial_V\otimes X$. This one definition gives the functors, the associativity isomorphisms and their coherence; the only computations are that the results lie in $\mathcal P$, and that the associativity isomorphism is $1-S_\ell(q)\otimes\lambda$.

\subsection{Action functors and associativity}

Fix a power relation $\lambda$, and work in the quotient of $\mathcal P[X]$ by $X^\ell=\lambda$. For $V\in\mathcal C$ let $\operatorname{Sh}_V$ be the functor
\[
\operatorname{Sh}_V(P)=\bigoplus_{a\in\Z/n}V_a\otimes T^aP,\qquad \operatorname{Sh}_V(f)=\bigoplus_a1\otimes T^a(f),
\]
and on the summand of height $a$ put
\[
\operatorname{Exp}_{V,P}=\sum_{r<\ell}\frac{\partial_V^r}{[r]_q!}\otimes X_{T^aP}^r ,
\]
an isomorphism, since $\operatorname{Exp}_{V,P}-1$ is nilpotent. Define $F_V$ on objects by $F_V(P)=\operatorname{Sh}_V(P)$, and on morphisms by
\begin{equation}\label{eq:FV-def}
F_V(f)=\operatorname{Exp}_{V,Q}\operatorname{Sh}_V(f)\operatorname{Exp}_{V,P}^{-1}.
\end{equation}
Since $F_V$ is conjugate to the functor $\operatorname{Sh}_V$, it is a functor, and $\operatorname{Exp}_V\colon\operatorname{Sh}_V\Rightarrow F_V$ is a natural isomorphism.

\begin{lemma}\label{lem:FV}
For $f\colon P\to Q$ in $\mathcal P$, $F_V(f)$ has order zero, with components
\[
\frac{\partial_V^r}{[r]_q!}\otimes D^r(T^af)\colon\ V_a\otimes T^aP\longrightarrow V_{a+r}\otimes T^{a+r}Q,\qquad 0\le r<\ell .
\]
So $F_V$ restricts to an additive functor $\mathcal P\to\mathcal P$, natural in $V$. Moreover $F_{\Bbbk_0}=\mathrm{Id}$, $F_{\Bbbk_1}=T$, and $F_{I_2}$ is $E$ in the splitting given by the sections.
\end{lemma}

\begin{proof}
Let $F'_V(f)$ denote the displayed map. On the summand of height $a$, Lemma~\ref{lem:ore-power} applied to $T^af$ gives
\[
\operatorname{Exp}_{V,Q}\operatorname{Sh}_V(f)=\sum_{r,s}\frac{\partial_V^{r+s}}{[r+s]_q!}\binom{r+s}r_{\!q}\otimes D^r(T^{a+s}f)\,X^s
=\sum_{r,s}\Bigl(\frac{\partial_V^r}{[r]_q!}\otimes D^r(T^{a+s}f)\Bigr)\Bigl(\frac{\partial_V^s}{[s]_q!}\otimes X^s\Bigr),
\]
which is $F'_V(f)\operatorname{Exp}_{V,P}$. The terms with $r+s\ge\ell$ vanish on both sides, since $\partial_V^\ell=0$. Naturality in $V$ holds because morphisms of $\mathcal C$ commute with $\partial$ and preserve heights. For $\Bbbk_0$ and $\Bbbk_1$ only $r=0$ occurs. For $I_2$ the components are $T(f)$, $f$ and $D(f)$, which is the matrix of $E(f)$ in Section~\ref{sec:associators}.
\end{proof}

\begin{figure}[htbp]\centering
\begin{tikzcd}[column sep=6em,row sep=large]
\operatorname{Sh}_V\operatorname{Sh}_W\arrow[r,Rightarrow,"\operatorname{Exp}_V\ast\operatorname{Exp}_W"]\arrow[d,equal]&F_VF_W\arrow[d,Rightarrow,"J_{V,W}"]\\
\operatorname{Sh}_{V\otimes^qW}\arrow[r,Rightarrow,"\operatorname{Exp}_{V\otimes^qW}"']&F_{V\otimes^qW}
\end{tikzcd}
\caption{The associativity isomorphism $J_{V,W}$ is the arrow that completes the square. The exponentials live in the quotient of $\mathcal P[X]$ by $X^\ell=\lambda$, and are not morphisms of $\mathcal P$. Proposition~\ref{prop:two-sided} shows that $J_{V,W}$ itself has order zero, so it lies in $\mathcal P$. It is natural because the other three arrows are.}\label{fig:J}
\end{figure}
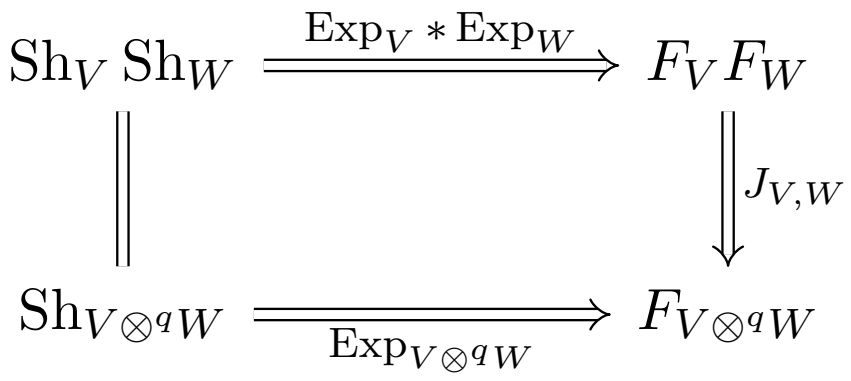

So the action reproduces $T$ and $E$, the data it was built from. Under the identification $\operatorname{Sh}_V\operatorname{Sh}_W=\operatorname{Sh}_{V\otimes^qW}$ given by the canonical sums and copowers and by $\varpi$, there are two natural isomorphisms out of $\operatorname{Sh}_V\operatorname{Sh}_W$: the horizontal composite $\operatorname{Exp}_V\ast\operatorname{Exp}_W\colon\operatorname{Sh}_V\operatorname{Sh}_W\Rightarrow F_VF_W$, and $\operatorname{Exp}_{V\otimes^qW}$. We define $J_{V,W}$ as the comparison of the two (Figure~\ref{fig:J}):
\[
J_{V,W}=\operatorname{Exp}_{V\otimes^qW}\circ(\operatorname{Exp}_V\ast\operatorname{Exp}_W)^{-1}\colon F_VF_W\Rightarrow F_{V\otimes^qW}.
\]

On the summand $V_a\otimes W_b\otimes T^{a+b}P$, the composite $\operatorname{Exp}_V\ast\operatorname{Exp}_W=\operatorname{Exp}_{V,F_WP}\operatorname{Sh}_V(\operatorname{Exp}_{W,P})$ is
\begin{equation}\label{eq:exp-product}
\operatorname{Exp}_V\ast\operatorname{Exp}_W=\sum_{r,s<\ell}\frac{\xi^r\eta^s}{[r]_q![s]_q!}\otimes X^{r+s},\qquad \xi=\partial_V\otimes1,\quad\eta=K_V\otimes\partial_W,
\end{equation}
where $K_V^s$ accounts for $T^a(X^s)=q^{as}X^s$. Figure~\ref{fig:lattice} sorts these terms by total order.

\begin{proposition}\label{prop:two-sided}
$\operatorname{Exp}_V\ast\operatorname{Exp}_W=(1+S\otimes\lambda)\operatorname{Exp}_{V\otimes^qW}$, where $S=S_\ell(q)_{V,W}$ and $S\otimes\lambda$ acts by $S\otimes\lambda_{T^iP}$ from the summand of height $i$ to that of height $i+\ell$. Consequently
\[
J_{V,W}=1-S_\ell(q)_{V,W}\otimes\lambda
\]
has order zero, and its inverse is $1+S_\ell(q)_{V,W}\otimes\lambda$.
\end{proposition}

\begin{proof}
Put $\hat\xi=\xi\otimes X$ and $\hat\eta=\eta\otimes X$. Since $\eta\xi=q\xi\eta$ and $\xi^\ell=\eta^\ell=0$, these satisfy the relations of $\Pi_q$, and \eqref{eq:exp-product} is $\operatorname{Exp}_\ell(\hat\xi)\operatorname{Exp}_\ell(\hat\eta)$. By Theorem~\ref{thm:exp-defect} this equals $(1+S_\ell(q)(\hat\xi,\hat\eta))\operatorname{Exp}_\ell(\hat\xi+\hat\eta)$. Here $\hat\xi+\hat\eta=\partial_{V\otimes^qW}\otimes X$, so the last factor is $\operatorname{Exp}_{V\otimes^qW}$, and $S_\ell(q)(\hat\xi,\hat\eta)=S\otimes X^\ell=S\otimes\lambda$ in the quotient. Finally $(S\otimes\lambda)^2=0$ because $S^2=0$ (Proposition~\ref{prop:excess}).
\end{proof}

For $\ell=2$ the associativity isomorphism is $J_{V,W}=1-\partial_VK_V\otimes\partial_W\otimes\lambda$.

\begin{theorem}\label{thm:associator}
The functors $F_V$ and the isomorphisms
\[
J_{V,W}=1-S_\ell(q)_{V,W}\otimes\lambda\colon F_VF_W\xRightarrow{\ \sim\ }F_{V\otimes^qW}
\]
define an additive action of $\mathcal C$ on $\mathcal P$, with the canonical unit constraint. The action extends to the abelian category $\mathcal A$ and is exact in each variable.
\end{theorem}

\begin{proof}
\emph{Naturality and unit.} $J_{V,W}$ is natural in $P$ by Figure~\ref{fig:J}, and natural in $V,W$ because the exponentials are. Since $\operatorname{Exp}_{\Bbbk_0}=1$, $J_{\Bbbk_0,W}=J_{V,\Bbbk_0}=1$.

\emph{Associativity.} For $V_1,V_2,V_3$ there are four natural isomorphisms out of $\operatorname{Sh}_{V_1}\operatorname{Sh}_{V_2}\operatorname{Sh}_{V_3}$:
\[
\begin{aligned}
\mathcal E_1&=\operatorname{Exp}_{V_1}\ast\operatorname{Exp}_{V_2}\ast\operatorname{Exp}_{V_3},&
\mathcal E_2&=\operatorname{Exp}_{V_1\otimes^qV_2}\ast\operatorname{Exp}_{V_3},\\
\mathcal E_3&=\operatorname{Exp}_{V_1}\ast\operatorname{Exp}_{V_2\otimes^qV_3},&
\mathcal E_4&=\operatorname{Exp}_{V_1\otimes^qV_2\otimes^qV_3}.
\end{aligned}
\]
By the definition of $J$ and the interchange law, each outer arrow in Figure~\ref{fig:pentagon} carries the exponential at its source to the exponential at its target. For instance,
\[
F_{V_1}J_{V_2,V_3}\circ\bigl(\operatorname{Exp}_{V_1}\ast(\operatorname{Exp}_{V_2}\ast\operatorname{Exp}_{V_3})\bigr)=\operatorname{Exp}_{V_1}\ast\bigl(J_{V_2,V_3}\circ(\operatorname{Exp}_{V_2}\ast\operatorname{Exp}_{V_3})\bigr)=\operatorname{Exp}_{V_1}\ast\operatorname{Exp}_{V_2\otimes^qV_3}.
\]
So both paths around the square, composed with the invertible $\mathcal E_1$, equal $\mathcal E_4$. Hence they are equal, and since all four arrows have order zero, the equality holds in $\mathcal P$.

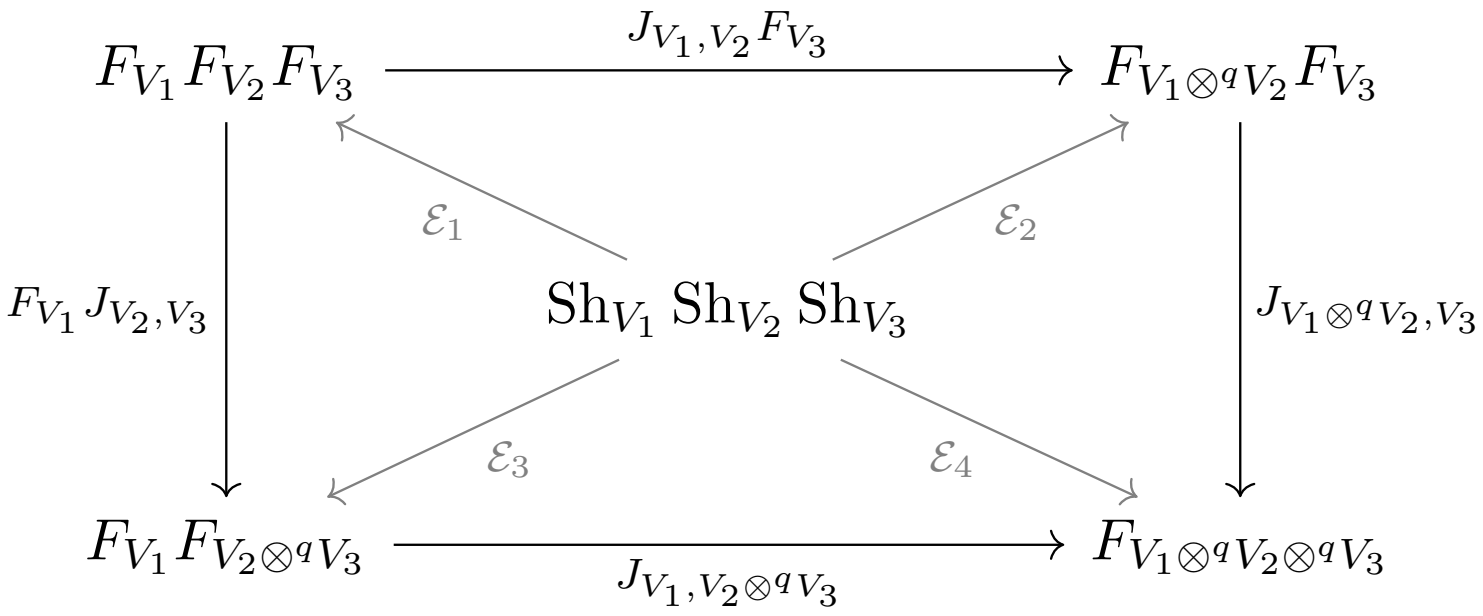
\begin{figure}[htbp]\centering
\begin{tikzcd}[column sep=2.2em,row sep=2.4em]
F_{V_1}F_{V_2}F_{V_3}\arrow[rr,"J_{V_1,V_2}F_{V_3}"]\arrow[dd,"F_{V_1}J_{V_2,V_3}"']&&F_{V_1\otimes^qV_2}F_{V_3}\arrow[dd,"J_{V_1\otimes^qV_2,V_3}"]\\
&\operatorname{Sh}_{V_1}\operatorname{Sh}_{V_2}\operatorname{Sh}_{V_3}\arrow[ul,gray,"\mathcal E_1"]\arrow[ur,gray,"\mathcal E_2"']\arrow[dl,gray,"\mathcal E_3"]\arrow[dr,gray,"\mathcal E_4"']&\\
F_{V_1}F_{V_2\otimes^qV_3}\arrow[rr,"J_{V_1,V_2\otimes^qV_3}"']&&F_{V_1\otimes^qV_2\otimes^qV_3}
\end{tikzcd}
\caption{The associativity square for a module category. The gray arrows are the four exponentials $\mathcal E_1,\dots,\mathcal E_4$ out of $\operatorname{Sh}_{V_1}\operatorname{Sh}_{V_2}\operatorname{Sh}_{V_3}$, in the quotient of $\mathcal P[X]$. Each outer arrow carries the exponential at its source to the one at its target, so every triangle commutes, and so does the outer square. The outer arrows have order zero, so the square commutes in $\mathcal P$.}\label{fig:pentagon}
\end{figure}

\emph{Extension to $\mathcal A$.} Every object of $\mathcal A$ has a resolution by objects of $\mathcal P$, so every additive functor $\mathcal P\to\mathcal A$ extends, uniquely up to unique isomorphism, to a right exact functor on $\mathcal A$. Natural transformations extend uniquely as well, and so do $J$ and its coherence. For exactness, a short exact sequence $0\to V'\to V\to V''\to0$ in $\mathcal C$ gives $0\to F_{V'}\to F_V\to F_{V''}\to0$, split exact at each object of $\mathcal P$. Applying it to a resolution of $M$ gives a long exact sequence of left derived functors. Since $F_{\Bbbk_a}=T^a$ is exact, induction on $\dim V$ gives $L_1F_V=0$. So $F_V$ is exact, and the same long exact sequence shows that $V\mapsto F_V(M)$ is exact. This exactness in each variable is a property of the action functors. It is distinct from exactness of a module category in the sense of Section~\ref{sec:exact}.
\end{proof}

The two identities of Proposition~\ref{prop:S-cocycle} are the homogeneous identities of degrees $\ell$ and $2\ell$ underlying the associativity of $J$. A particular action need not detect them separately: for $\lambda=0$, $J$ is the identity.

The functors $F_V$ and the constraint $J$ depend on the chosen sections through $D$ and $\lambda$. The next subsection describes how they change when the sections change.
\subsection{Changing the sections}

The data of the construction are $T$, the extension $E$, and the power relation $\lambda$. The sections $\gamma$ are a choice, made because $E$ does not split naturally. So the action should not depend on them. This subsection shows that changing the sections changes the action by an equivalence, at the cost of changing $\lambda$ by an explicit amount.

Any other additive equivariant choice is $\gamma'_P=\gamma_P+\iota_P\omega_P$ for a family $\omega_P\colon P\to TP$ compatible with sums and copowers. By $\kappa\iota_T=qT(\iota)$, equivariance of $\gamma'$ is the condition $T(\omega_P)=q\,\omega_{TP}$. Since $E(f)\iota_P\omega_P=\iota_QT(f)\omega_P$, the new derivation is
\[
D'(f)=D(f)+T(f)\,\omega_P-\omega_Q\,f .
\]
So $D$ changes by the twisted commutator with $\omega$, in the same way that (P1) writes $D^\ell$ as the twisted commutator with $\lambda$. In the category $\mathcal P[X]$ this says that the arrow $X'_P=X_P-\omega_P$ satisfies the relation \eqref{eq:ore} for $D'$:
\[
X'_Qf=T(f)X'_P+D'(f).
\]
Changing the sections is therefore a change of the adjoined arrow, $X\mapsto X-\omega$, inside one and the same category. Its powers are computed by the family
\[
\omega^{[0]}_P=1_P,\qquad \omega^{[r+1]}_P=D\bigl(\omega^{[r]}_P\bigr)-\omega_{T^rP}\,\omega^{[r]}_P\colon P\to T^{r+1}P .
\]

\begin{proposition}\label{prop:sections}
\begin{enumerate}[label=(\alph*)]
\item $(X-\omega)^N=\sum_{r=0}^N\binom Nr_{\!q}\,\omega^{[N-r]}X^r$. In particular $(X-\omega)^\ell=X^\ell+\omega^{[\ell]}$, and $\lambda'=\lambda+\omega^{[\ell]}$ is a power relation for $D'$ defining the same quotient category.
\item The maps $\Theta_V=\sum_{s<\ell}\frac{\partial_V^s}{[s]_q!}\otimes\omega^{[s]}$ form natural isomorphisms $F_V\Rightarrow F'_V$ in $\mathcal P$, natural in $V$, with $\Theta_{\Bbbk_0}=1$ and
\[
J'_{V,W}\circ(\Theta_V\ast\Theta_W)=\Theta_{V\otimes^qW}\circ J_{V,W}.
\]
So the identity functor of $\mathcal P$, with $\Theta$, is an equivalence between the two actions, and it extends to $\mathcal A$.
\end{enumerate}
\end{proposition}

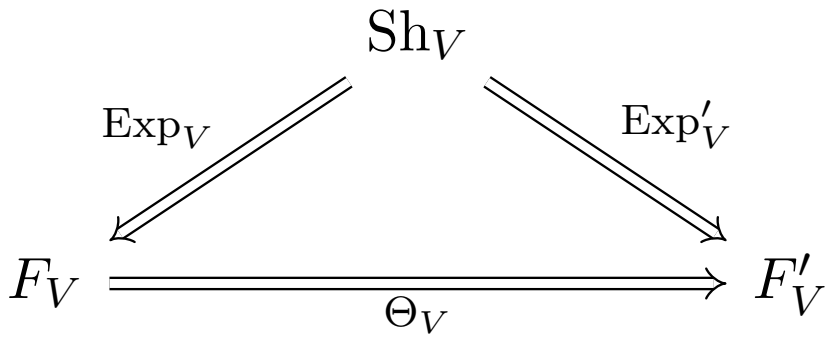
\begin{figure}[htbp]\centering
\begin{tikzcd}[column sep=4em,row sep=2.6em]
&\operatorname{Sh}_V\arrow[dl,Rightarrow,"\operatorname{Exp}_V"']\arrow[dr,Rightarrow,"\operatorname{Exp}'_V"]&\\
F_V\arrow[rr,Rightarrow,"\Theta_V"']&&F'_V
\end{tikzcd}
\caption{Both actions are conjugates of the same shift $\operatorname{Sh}_V$, by the exponentials of $X$ and of $X'=X-\omega$. The equivalence $\Theta_V$ is the arrow that completes the triangle. The exponentials live in the larger category; $\Theta_V$ has order zero and so lies in $\mathcal P$.}\label{fig:Theta}
\end{figure}

\begin{proof}
(a) Equivariance and the shift rule give $T(\omega^{[i]})=q^i\omega^{[i]}$ by induction, so by \eqref{eq:ore}
\[
(X-\omega)\,\omega^{[i]}X^r=q^i\omega^{[i]}X^{r+1}+\omega^{[i+1]}X^r ,
\]
and the coefficients obey the $q$-Pascal recurrence. At $N=\ell$ the interior coefficients vanish. Then $(X')^\ell-\lambda'=X^\ell-\lambda$, so the two relations generate the same ideal, and normal forms in $X'$ are unique because $X\mapsto X-\omega$ is triangular with leading coefficient $1$. Theorem~\ref{thm:ore-relation} gives (P1)--(P3) for $\lambda'$.

(b) Let $\operatorname{Exp}'_V$ be the exponential built from $X'$. Expanding $(X')^N$ by (a) and dividing by $[N]_q!$,
\[
\operatorname{Exp}'_V=\sum_{r,s}\Bigl(\frac{\partial_V^s}{[s]_q!}\otimes\omega^{[s]}\Bigr)\Bigl(\frac{\partial_V^r}{[r]_q!}\otimes X^r\Bigr)=\Theta_V\operatorname{Exp}_V ,
\]
the terms with $r+s\ge\ell$ vanishing because $\partial_V^\ell=0$. So $\Theta_V=\operatorname{Exp}'_V\operatorname{Exp}_V^{-1}$ is a composite of the natural isomorphisms $\operatorname{Exp}_V^{-1}\colon F_V\Rightarrow\operatorname{Sh}_V$ and $\operatorname{Exp}'_V\colon\operatorname{Sh}_V\Rightarrow F'_V$, and it has order zero (Figure~\ref{fig:Theta}). By the interchange law, $\Theta_V\ast\Theta_W=(\operatorname{Exp}'_V\ast\operatorname{Exp}'_W)(\operatorname{Exp}_V\ast\operatorname{Exp}_W)^{-1}$. By the definition of $J$ and $J'$, both sides of the displayed identity equal $\operatorname{Exp}'_{V\otimes^qW}\circ(\operatorname{Exp}_V\ast\operatorname{Exp}_W)^{-1}$. Since $\partial_{\Bbbk_0}=0$, $\Theta_{\Bbbk_0}=1$.
\end{proof}

So the action depends on the sections only up to equivalence, and the parameter it carries is the power relation $\lambda$, modulo the changes $\omega^{[\ell]}$. When the new sections give the same derivation, $D'=D$, the family $\omega$ commutes with all morphisms up to the shift, and only $\lambda$ moves. Section~\ref{sec:parameters} computes the resulting quotient for the truncated cycle algebras.

\section{Actions on truncated cycle algebras}\label{sec:parameters}

Sections~\ref{sec:associators} and~\ref{sec:action} build an action of $\mathcal C$ from $T$, $E$ and a power relation $\lambda$, and show that only the class of $\lambda$ modulo section changes matters. This section runs the construction on the truncated cycle algebras
\[
\Lambda=\Lambda_{y^m}=\Bbbk C_d/\mathfrak m^{m\ell},\qquad d\mid\ell,\ m\ge1 .
\]
For $m\ge2$ these are the non-exact module categories of Theorem~\ref{thm:exact}. There, Section~\ref{sec:poly} gives only the action with identity associator. Here we find an $m$-dimensional space of power relations, of which section changes remove exactly one direction. The case $\ell=2$ can be compared with the deformations of Faitg, Gainutdinov, Schweigert and Willprecht \cite{FGSW}.

\subsection{The data}

The derivation $D_q$ of Theorem~\ref{thm:cycle-criterion}, with generator $\alpha$, descends to $\Lambda$ because $\ell\mid m\ell$ (Proposition~\ref{prop:stable-ideals}), and $D_q^\ell=0$. Let $\mathcal A=\Lambda\text{-mod}$, and let $T$ twist the action by $\tau=q^{\mathrm{len}}\sigma$; then $T^n=\mathrm{Id}$ and $\varpi=\mathrm{id}$. The extension is the one found in Section~\ref{sec:associators}, where it arose as the interval acting:
\[
E(M)=M\oplus M,\qquad x\cdot(u,v)=\bigl(\tau(x)u+D_q(x)v,\ xv\bigr),
\]
with $\iota(u)=(u,0)$, $\rho(u,v)=v$ and $\kappa(u,v)=(qu,v)$. This is a module because $D_q$ is a $\tau$-derivation, and $\kappa$ is a module map because $D_q\tau=q\,\tau D_q$.

For the projectives we use the free modules, written as formal sums $\bigoplus_{j\in\Z/n}U_j\otimes T^j\Lambda$ with finite-dimensional coefficient spaces $U_j$, all module maps between them, the canonical sum and copower maps, and $T$ shifting the labels. On $T^j\Lambda$ the section is
\[
\gamma_{T^j\Lambda}(x)=\bigl(q^{-j}D_q(x),\ x\bigr).
\]
The section is the derivation itself. It is a module map by the twisted Leibniz rule, $\kappa$ multiplies its first coordinate by $q$, which gives equivariance, and $q^n=1$ gives compatibility with the period. So (D1)--(D4) hold.

A map $T^i\Lambda\to T^j\Lambda$ has the form $x\mapsto\tau^{j-i}(x)\,\mathsf c$ for a unique $\mathsf c\in\Lambda$, its \emph{coefficient}. By the Leibniz rule its section defect has coefficient $-q^{-j}D_q(\mathsf c)$. So the derivation $D$ on morphisms is $D_q$ on coefficients, up to a scalar, and $D^\ell=0$. A power relation $\lambda$ and a section change $\omega$ on $\Lambda$ are given by their coefficients $\mathsf b$ and $\mathsf w$.

\subsection{The parameters}

\begin{proposition}\label{prop:parameters}
\begin{enumerate}[label=(\alph*)]
\item The power relations are exactly $\mathsf b\in\operatorname{span}\{\alpha^{k\ell}:0\le k<m\}$, an $m$-dimensional space.
\item The section changes with $D'=D$ are exactly $\mathsf w=c\,\alpha^{m\ell-1}$, $c\in\Bbbk$, and they change $\mathsf b$ to $\mathsf b-c\,[\ell-1]_q!\,\alpha^{(m-1)\ell}$.
\end{enumerate}
So the power relations modulo section changes preserving $D$ form an affine space of dimension $m-1$.
\end{proposition}

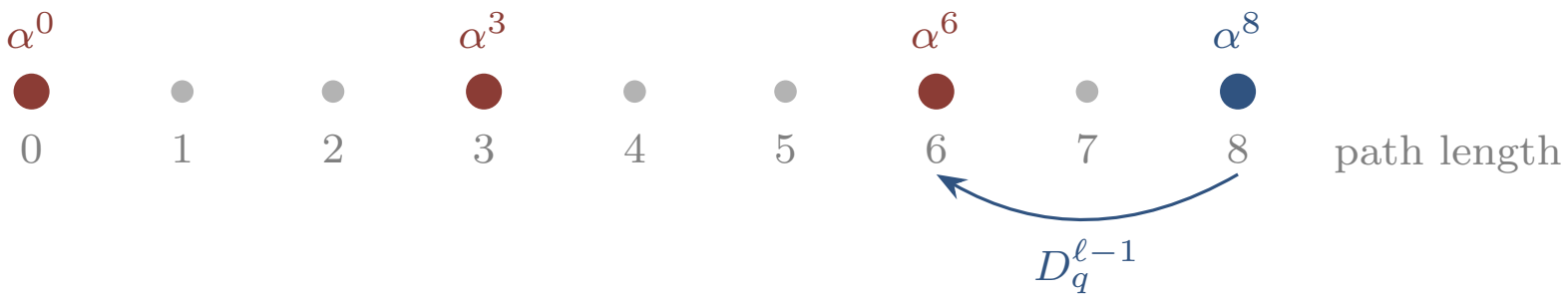
\begin{figure}[htbp]\centering
\begin{tikzpicture}[graph,x=1cm]
\foreach \k in {0,...,8}{\node[circle,fill=gray!60,inner sep=1.5pt] (p\k) at (\k,0) {};
  \node[below,font=\scriptsize,gray] at (\k,-.15) {$\k$};}
\foreach \k/\b in {0/b_0,3/b_1,6/b_2}{\node[circle,fill=chainA,inner sep=2.4pt] at (\k,0) {};
  \node[above,font=\scriptsize,chainA] at (\k,.15) {$\alpha^{\k}$};}
\node[circle,fill=chainB,inner sep=2.4pt] (w) at (8,0) {};
\node[above,font=\scriptsize,chainB] at (8,.15) {$\alpha^{8}$};
\draw[->,chainB] (8,-.55) to[bend left=30] node[below,font=\scriptsize]{$D_q^{\ell-1}$} (6,-.55);
\node[below,font=\scriptsize,gray,anchor=north west] at (8.5,-.15) {path length};
\end{tikzpicture}
\caption{Path lengths in $\Bbbk C_d/\mathfrak m^{m\ell}$ for $\ell=3$, $m=3$. The power relations are spanned by $\alpha^0,\alpha^3,\alpha^6$ (red); for $d>1$ each $\alpha^r$ is the sum of the paths of length $r$, one starting at each vertex. The only section changes preserving $D$ are multiples of $\alpha^8$ (blue). It changes the power relation by a multiple of $D_q^{\ell-1}(\alpha^8)\propto\alpha^6$, which removes the top coefficient.}\label{fig:params}
\end{figure}

The power relations are spanned by the sums $\alpha^{k\ell}$ of closed paths of length a multiple of $\ell$, the same elements whose polynomials define the quotients $\Lambda_p$. Section changes that preserve $D$ can only reach the top of $\Lambda$, and the derivation carries the top down to the highest power relation (Figure~\ref{fig:params}).

\begin{proof}
Every map between free modules is a matrix whose entries are shift isomorphisms $x\mapsto\tau^{j-i}(x)$ composed with endomorphisms of $\Lambda$. So it suffices to check the conditions on endomorphisms $\mathsf c$ of $\Lambda$ and on the shift $\Lambda\to T\Lambda$ with coefficient $1$.

(a) Since $D^\ell=0$, (P1) on endomorphisms says that $\mathsf b$ is central. On the shift, (P1) and (P2) give $\tau(\mathsf b)=\mathsf b$, and (P3) is $D_q(\mathsf b)=0$. A central element commutes with the vertex idempotents, so it is a combination of closed paths, and commuting with $\alpha$ makes it a combination of the $\alpha^{kd}$ with $kd<m\ell$. Since $\tau(\alpha^{kd})=q^{kd}\alpha^{kd}$, it is fixed exactly when $\ell\mid kd$, and then $D_q(\alpha^{kd})=[kd]_q\alpha^{kd-1}=0$.

(b) $D'=D$ means $T(f)\omega=\omega f$ for all $f$: on endomorphisms $\mathsf w\mathsf c=\tau(\mathsf c)\mathsf w$, and on the shift $\tau(\mathsf w)=q^{-1}\mathsf w$. Write $\mathsf w=\sum w_{r,j}\alpha^re_j$. Commuting past the idempotents in this twisted way forces $r\equiv-1\pmod d$. If $r+1<m\ell$, commuting past $\alpha$ gives $w_{r,j+1}=q\,w_{r,j}$ and $\tau(\mathsf w)=q^{-1}\mathsf w$ gives $q^rw_{r,j+1}=q^{-1}w_{r,j}$. Going around the cycle forces $q^d=1$, so $d=\ell$, and then $r\equiv-1$ and $r\equiv-2\pmod\ell$, which is impossible. So only $r=m\ell-1$ remains, where the coefficients are constant in $j$.

For $\mathsf w=c\,\alpha^{m\ell-1}$, $\omega^{[1]}=-\mathsf w$, and for $1\le r<\ell$ the product of $\omega^{[r]}$ with $\mathsf w$ has length at least $2m\ell-\ell\ge m\ell$ and vanishes, so $\omega^{[r+1]}=-q^{-r}D_q(\omega^{[r]})$. Hence
\[
\omega^{[\ell]}=(-1)^\ell q^{-\binom\ell2}\,c\,D_q^{\ell-1}(\alpha^{m\ell-1})=(-1)^\ell q^{-\binom\ell2}\,c\prod_{i=1}^{\ell-1}[m\ell-i]_q\;\alpha^{(m-1)\ell}.
\]
Since $q^{m\ell}=1$, $[m\ell-i]_q=-q^{-i}[i]_q$, so the product is $(-1)^{\ell-1}q^{-\binom\ell2}[\ell-1]_q!$, and with $q^{\ell(\ell-1)}=1$ this gives $\omega^{[\ell]}=-c\,[\ell-1]_q!\,\alpha^{(m-1)\ell}$. By Proposition~\ref{prop:sections}(a), $\mathsf b'=\mathsf b+\omega^{[\ell]}$.
\end{proof}

\begin{example}\label{ex:params}
Let $\ell=2$, $q=-1$ and $m=2$, so $\Lambda=\Bbbk C_d/\mathfrak m^4$ with $d\in\{1,2\}$. The power relations are $\mathsf b=b_0+b_1\alpha^2$, and the section change $\mathsf w=c\,\alpha^3$ gives $\omega^{[2]}=-c\,\alpha^2$. So $b_1$ can be removed, and the classes are parametrized by $b_0$.
\end{example}

For $m=1$, where the module category is exact, the quotient is a point. Each further factor $y$ in $p=y^m$ adds one parameter.

\subsection{The hypotheses on a power relation are needed}

In the truncated cycles $D^\ell=0$, and a power relation is then a natural family. A section change can make $D^\ell$ nonzero, and then (P1) cannot be replaced by naturality of $\lambda$.

\begin{example}
Let $\ell=2$, $n=4$, $q=-1$, $\Lambda=\Bbbk[x]/(x^N)$ with $N\ge6$, and let $T$ twist by $\tau(x)=\mathrm i x$, where $\mathrm i^2=-1$. Use the split extension $E=T\oplus\mathrm{Id}$, $\kappa=\begin{bmatrix}q&0\\0&1\end{bmatrix}$ and the sections into the second summand, so that $D=0$ and $\lambda=0$ is a power relation. On $\Lambda$ take $\omega$ with coefficient $x^2$, and on its twists $\omega_{T^j\Lambda}=q^{-j}T^j(\omega_\Lambda)$; since $\tau(x^2)=-x^2$, this is equivariant. The new derivation $D'$ sends a map $\Lambda\to T^j\Lambda$ with coefficient $\mathsf c$ to the coefficient $(-1)^j(\mathsf c-\tau(\mathsf c))x^2$. On right multiplication by $x$, $D'$ gives the coefficient $(1-\mathrm i)x^3$, and $D'^{\,2}$ gives the coefficient $-2x^5\ne0$. The new power relation $\lambda'=\omega^{[2]}$ has coefficient $x^4$, and (P1) holds: $\tau^2(x)\,x^4-x^4\,x=-2x^5$. Here $\lambda'$ is not natural, since $T^2(x)=-x$.
\end{example}

\subsection{Comparison with mixed-associator cohomology}

Take $n=\ell=d=2$ over $\mathbb C$. Faitg, Gainutdinov, Schweigert and Willprecht \cite[\S5.4]{FGSW} study the comodule algebras
\[
A_{a,m}=\mathbb C\langle g_0,x_0\mid g_0^{2a}=1,\ x_0^{2m}=0,\ g_0x_0=-x_0g_0\rangle
\]
over Sweedler's algebra. The central coinvariant element $g_0^2$ splits $A_{a,m}$ into $a$ factors on which $g_0^2=\varsigma$ with $\varsigma^a=1$. In each factor choose $\varsigma_0^2=\varsigma$ and put $\mathsf g_2=g_0/\varsigma_0$ and $\alpha=x_0\mathsf g_2/\varsigma_0$. Then $\mathsf g_2^2=1$, $\mathsf g_2\alpha=-\alpha\mathsf g_2$ and $\alpha^{2m}=0$, and the idempotents $(1\pm\mathsf g_2)/2$ identify the factor with $\mathbb C C_2/\mathfrak m^{2m}$. Their convention is $\Delta(x)=1\otimes x+x\otimes g$; identifying $g=K$ and $x=\partial K$ is a Hopf isomorphism, since $\Delta(\partial K)=\partial K\otimes K+1\otimes\partial K$. Their coaction $g_0\mapsto g\otimes g_0$, $x_0\mapsto1\otimes x_0+x\otimes g_0$ then becomes $\mathsf g_2\mapsto K\otimes\mathsf g_2$ and $\alpha\mapsto\partial\otimes1+K\otimes\alpha$, the module rule of Section~\ref{sec:poly}. So each factor is our truncated two-cycle with our coaction.

Their Proposition~5.9 computes the mixed-associator cohomology in degree two as $a(m-1)$-dimensional, that is, $m-1$ per factor, and \S5.4 constructs finite deformations from these classes. Proposition~\ref{prop:parameters} gives $m-1$ per truncated two-cycle, for every $\ell$ and every $d\mid\ell$. The two constructions are different: ours builds the action from sections on projectives, theirs deforms the associator of the tensor-rule action. The dimensions agree. Identifying the two parameter spaces requires comparing the two actions on the same module category, which we leave open.

\section*{Conclusion}
Three mechanisms recur in the paper. In each, a compatibility equation fails, the failure is measured, and the measurement is kept as structure. They are not instances of one obstruction theory, but they follow the same method.

The first is endpoint gluing. The vertex count of the incidence product fails the Leibniz rule by the cycles of endpoint relations, which form the homology of the relation graph. The invariants that obey the rule exactly are few for both closed products: multiples of the isolated-vertex count for the incidence product, and multiples of the arrow count for the box product, apart from heights mod $1$ and $2$.

The second is cancellation at a root of unity. A twisted derivation on a path algebra with a normalized generator forces cycles and a root of unity, and its Leibniz rule, transposed on the single loop and graded by heights, is the weighted box product of cycles. The mixed lattice paths across its designated squares cancel at order $\ell$. That cancellation makes the $\ell$-complexes a tensor category, and decides which polynomial module categories are exact.

The third is the failure of the truncated exponential to be multiplicative. The divided powers keep the cancelled mixed terms as $S_\ell(q)$, which gives the twists of Taft algebras and, paired with a power relation, the associativity correction $1-S_\ell(q)\otimes\lambda$ of the actions built from extensions of the identity.

Several questions remain. Graded exact derivations have not been classified without the locality hypothesis, for either product. The stencil construction suggests studying monoidal products on other presheaf categories through their promonoidal descriptions, and comparing them with the classifications of biclosed structures on reflexive graphs and digraphs \cite{KK,GK}. Weightings of $C_n\otimes_\bullet C_n$ by invertible scalars, up to rescaling at the vertices, are determined by their $n^2$ square ratios, which are a function on the arrows of the incidence product $C_n\otimes_\ee C_n$ with product $1$, together with the holonomies around one horizontal and one vertical cycle; it remains to determine which of these weightings define monoidal structures beyond the family of Section~\ref{sec:twist}. For the actions, it remains to determine which of the constructed actions are equivalent under arbitrary module functors, and how the space of power relations modulo section changes relates to the mixed-associator deformation cohomology of \cite{FGSW}. The second question requires comparing, on one module category, the action built from sections on projectives with the action given by the tensor rule.

\end{document}